\documentclass[final,3p,11pt,numbers,nopreprintline]{elsarticle}
\usepackage{amsmath,amsthm}
\usepackage{graphicx}
\usepackage{tikz}
\usepackage{fontspec}
\usepackage{unicode-math}
\usepackage[pdfversion=1.7,hidelinks]{hyperref}
\hypersetup{pdftitle={Shellability and the feasibility of local spectral bounds},pdfauthor={San Zhang}}
\newtheoremstyle{articleplain}{4pt plus 2pt minus 1pt}{4pt plus 2pt minus 1pt}{\itshape}{}{\bfseries}{.}{.5em}{}
\theoremstyle{articleplain}
\newtheorem{theorem}{Theorem}[section]
\newtheorem{maintheorem}{Theorem}

\newtheorem{lemma}[theorem]{Lemma}
\newtheorem{proposition}[theorem]{Proposition}
\newtheorem{corollary}[theorem]{Corollary}
\numberwithin{equation}{section}

\newcommand{\lk}{\operatorname{lk}}
\newcommand{\diag}{\operatorname{diag}}

\newcommand{\imagealt}[2]{\leavevmode#2}

\providecommand{\auxeq}[2]{\refstepcounter{equation}#1\textup{(\theequation)}~\ensuremath{#2}}
\journal{Advances in Mathematics}
\makeatletter
\newenvironment{placedtable}
  {\par\addvspace{.6\baselineskip}\noindent\begin{minipage}{\linewidth}\def\@captype{table}\centering}
  {\end{minipage}\par\addvspace{.6\baselineskip}}
\newenvironment{placedfigure}
  {\par\addvspace{.6\baselineskip}\noindent\begin{minipage}{\linewidth}\def\@captype{figure}\centering}
  {\end{minipage}\par\addvspace{.6\baselineskip}}
\makeatother
\newcommand{\setdiffform}[2]{\vcenter{\hbox{\setbox0=\hbox{$#1\backslash$}%
  \edef\setdiffsize{{\the\wd0}{\the\dimexpr\ht0+\dp0\relax}}%
  \expandafter\resizebox\expandafter*\setdiffsize{$#1\Umathchar 2 \symoperators "2216\relax$}}}}
\AtBeginDocument{\renewcommand{\setminus}{\mathbin{\mathpalette\setdiffform\relax}}}
\begin{document}
\typeout{ELSEVIER text width \the\textwidth, height \the\textheight; paper \the\paperwidth\space by \the\paperheight}
\begin{frontmatter}
\title{Shellability and the feasibility of local spectral bounds}
\author{Enqiang Zhu}
\affiliation{orp={},~ organization={Institute of Computing Science and Technology, Guangzhou University}~}
\begin{abstract}

Vinzant asked which simplicial complexes admit positive facet weights imposing a common upper bound on the second eigenvalues of their link walks. We prove that a finite pure complex of positive dimension supports every positive bound, with weights allowed to vary with the bound, exactly when its facets admit a shelling. The converse recovers a shelling by locating cuts in rank-two links. For a prescribed algebraic bound we give a finite decision criterion which also detects attainment. Separating two possible ranges for the optimum is NP-complete in every fixed dimension at least two. At each fixed bound strictly between zero and one, the complexes realizing every admissible stationary vertex distribution are precisely the matroid independence complexes. On an individual graph the space of feasible distributions can have the geometric realization of any nonempty finite connected simplicial complex as a retract.

\end{abstract}

\end{frontmatter}
\setlength{\abovedisplayskip}{5.5pt plus 2pt minus 2pt}
\setlength{\belowdisplayskip}{5.5pt plus 2pt minus 2pt}
\setlength{\belowdisplayshortskip}{4pt plus 2pt minus 1pt}

\section{Introduction}\label{sec:intro}

Can one assign positive weights to the triangles of a triangulated surface so that every vertex-link walk has small second eigenvalue? At each vertex the opposite edges form a cycle or path, with transitions from each link vertex proportional to the incident triangle masses. Each mass enters three vertex walks and the walk on the whole surface. A small second eigenvalue prevents sets of stationary mass at most one half from trapping the walk. In higher dimensions one tests all links of codimension at least two. At bound zero the supports are exactly the matroid independence complexes \cite[Corollary~5.9]{Vinzant}. Vinzant asks \cite[Question~5.15, p.~289]{Vinzant}:

\begin{quote}
\emph{“What simplicial complexes support $\lambda$-local spectral expanders for other $\lambda$?”}
\end{quote}
Consider a three-edge path with successive masses $a,b,c>0$. The bipartite walk has eigenvalues $\pm1,\pm\lambda_2$, so the determinant gives
\begin{equation}\label{eq:threeedge}
 \lambda_2^2=\frac{a^2c^2}{a(a+b)(b+c)c}=\frac{a}{a+b}\frac{c}{b+c}.
\end{equation}
Every positive weighting has $\lambda_2>0$, yet $1,M,1$ gives $\lambda_2=1/(1+M)\to0$. Splitting a leaf while preserving its total edge weight leaves these eigenvalues unchanged on functions constant across the new leaves. Weighted mean-zero leaf contrasts supply only zero eigenvalues.

Throughout, $J$ is finite, pure and positive-dimensional. Write $\beta(J)$ for the infimum over positive facet weights of the largest second eigenvalue among positive-dimensional links, including $\lk_J\varnothing=J$.

\begin{maintheorem}\label{thm:shellability}
A complex $J$ supports every $t>0$, with facet weights allowed to depend on $t$, if and only if it is shellable.
\end{maintheorem}

Rapid decay along a shelling makes all second eigenvalues small. When an order fails to shell, rescaling the vertex weights exposes a cut in a one-dimensional link.

At a prescribed bound, attainment matters (\S\ref{subsec:decision}). Even separating two ranges of $\beta(J)$ is hard.

\begin{maintheorem}\label{thm:promisegap}
Fix $d\ge2$. Given the facets of a finite pure $d$-complex $J$ and a binary rational $0<t<1/2$, distinguish the yes case $\beta(J)\le t/2$ from the no case $\beta(J)\ge2t$, with the promise that one holds. This problem is NP-complete under polynomial-time many-one reductions.
\end{maintheorem}

A stationary vertex distribution is \emph{admissible} if positive facet weights realize it. Theorems~\ref{thm:marginalflags} and~\ref{thm:robustmarginals} treat prescribed distributions as $t\downarrow0$ and at fixed $0<t<1$, respectively. At fixed $t$ exactly the matroid supports realize every admissible distribution. On graphs, splitting the normalized edge masses equally between their endpoints gives a convex set of admissible distributions. How does a spectral bound change its topology? Let $\mathcal W_t(J)$ be the normalized positive facet laws of cost $\le t$, with the simplex topology.

\begin{maintheorem}\label{thm:lawuniversality}
Let $\Pi_t(G)$ be the stationary vertex distributions of laws in $\mathcal W_t(G)$ and let $\pi(w)$ denote the distribution of $w$. For every nonempty finite connected simplicial complex $K$ and $0<t<1$ there are a finite connected graph $G$ and a continuous $R:\Pi_t(G)\to |K|$ such that for each $0<s\le t$ some continuous $i_s:|K|\to\mathcal W_t(G)$ has second eigenvalue strictly below $s$ throughout and $R\circ\pi\circ i_s=\mathrm{id}$. The graph can be chosen with $\bigcap_{s>0}\Pi_s(G)=\varnothing$.
\end{maintheorem}

For instance, a graph's feasible distributions can retract onto a real projective plane. Mass ratios at vertices with identical neighbors recover points of the retract.

Table~\ref{tab:principal} compares the quantifiers. Small corank reduces link tests to a few vertices (Section \ref{sec:smallcorank}). Matchings, separators and forbidden omissions yield tests from incidence alone (Sections \ref{subsec:structural}--\ref{sec:forbidden}).

\begin{placedtable}
\caption{Feasibility under three choices of quantifiers.}\label{tab:principal}
\smallskip\small
\begin{tabular}{@{}p{.075\linewidth}p{.25\linewidth}p{.46\linewidth}p{.12\linewidth}@{}}
\hline
Theorem & Given & Conclusion & Proof\\ \hline
\ref{thm:shellability} & Pure finite $J$, $\dim J>0$ & Shellability $\iff$ a positive law of cost $\le t$ exists for each $t>0$. & Section \ref{sec:orders}\\
\ref{thm:promisegap} & Fixed $d\ge2$, facets, binary rational $0<t<1/2$ & Promised distinction $\beta\le t/2$ versus $\beta\ge2t$ is NP-complete. & Section \ref{subsec:complexity}\\
\ref{thm:lawuniversality} & Nonempty finite connected $K$, $0<t<1$ & Some $\Pi_t(G)$ retracts onto $|K|$, with sections lifted to edge laws of cost $<s$ for every $0<s\le t$. & Section \ref{subsec:retraction}\\ \hline
\end{tabular}
\end{placedtable}

The companion paper \cite{ZhangGaps} proves that for connected tested links with at most $B$ facets at each vertex the optimal common gap guaranteed by incidence alone has order $B^{-2}$. It also treats surfaces and subdivisions. The shellability equivalence is proved here.

For given weights, Garland's method controls cohomology \cite{Garland}. On connected walks spectral descent transfers a vertex-link bound $b<1$ to the ambient bound $b/(1-b)$ \cite{OppenheimDescent}, with matrix refinements in \cite{MatrixTrickle}. Ramanujan complexes yield explicit expanding laws \cite{LSV}. On matroids, link estimates give rapid mixing and approximate basis counting \cite{AOV,ALOV,BrandenHuh}, and fractional log-concavity incorporates external fields \cite{AASV}. Our weights vary across facets. Changing one mass affects several stationary distributions, precluding a direct application of symmetry averaging for a prescribed uniform measure \cite{BoydSymmetry}.

\section{Preliminaries and notation}\label{sec:prelim}
\subsection{Faces, stars and weights}
A finite simplicial complex $J$ on $V$ is a family of subsets of $V$ closed under subsets and containing $\varnothing$. Unless specified, $V$ is the union of its faces. In a pure complex of rank $r$, every maximal face (\emph{facet}) has size $r$. The dimension is $d=r-1$ and the corank is $|V|-r$. A \emph{ridge} has size $r-1$. The $1$-skeleton is the graph of vertices and two-element faces. The \emph{omission} of $F$ is $V\setminus F$. The deletion $J-A$ is induced on $V\setminus A$, with $J-v=J-\{v\}$.

The \emph{closed star} and the \emph{link} of a face $\sigma$ are the subcomplexes
\[
 \operatorname{St}_J(\sigma)=\{\tau\in J:\tau\cup\sigma\in J\},\qquad
 \lk_J\sigma=\{\tau\in\operatorname{St}_J(\sigma):\tau\cap\sigma=\varnothing\}.
\]
A triangulation of a surface, possibly with boundary, is a finite simplicial complex whose realization is homeomorphic to the surface. A triangulated disk triangulates the closed disk. The closed star of $v$ consists of the triangles through $v$ and their faces. The opposite edges form $\lk_J v$, a cycle at an interior vertex or a path at a boundary vertex. Each triangle thus belongs to exactly three closed vertex stars, including at the boundary.

The facets of $\lk_J\sigma$ are $F\setminus\sigma$ for facets $F$ with $\sigma\subseteq F$. Their size is the \emph{residual rank} $k=r-|\sigma|$. We test the \emph{full link} on all its vertices whenever $k\ge2$, including $J$ itself. A \emph{bottom link} has rank two. We call the vertices of a link its slots. After restriction to some facets, an active slot is one that belongs to a retained facet. \emph{Local connectivity} means every tested link has connected graph.

Assign each facet a mass $w_F>0$. Common rescaling preserves all walks, so a \emph{facet law} may be normalized by $\sum_Fw_F=1$. Write $w(\tau)=\sum_{F:\,\tau\subseteq F}w_F$. Juxtaposition adjoins distinct new vertices, as in $\sigma ij=\sigma\cup\{i,j\}$. A rank-$k$ link has weighted adjacency, degree and transition matrices
\[
 \begin{aligned} A_{ij}&=w(\sigma ij)\quad(i\ne j), & A_{ii}&=0,\\
 D_{ii}&=d_i=(k-1)w(\sigma i), & P_\sigma&=D^{-1}A.\end{aligned}
\]
Here $D$ is diagonal and nonedges have weight zero. From $i$ choose $F$ containing $\sigma i$ with probability $w_F/w(\sigma i)$, then a uniform vertex in $F\setminus(\sigma i)$. On a surface the empty-face walk counts both triangle masses at an interior edge and the sole mass at a boundary edge.

\subsection{Spectral tests}
The walk is reversible for $\pi_i=d_i/\sum_jd_j$. Its symmetric conjugate $S_\sigma=D^{-1/2}AD^{-1/2}$ has eigenvalues $1=\lambda_1\ge\lambda_2\ge\cdots\ge-1$ counted with multiplicity and ordered by value. The spectral gap used here is $1-\lambda_2$, even for a bipartite link with eigenvalue $-1$. A disconnected link has $\lambda_2=1$. For a connected link put $\bar f=\sum_i\pi_i f_i$. Then
\[
 1-\lambda_2(P_\sigma)=
 \min_{f\ {\rm nonconstant}}
 \frac{\sum_{i<j}A_{ij}(f_i-f_j)^2}{\sum_i d_i(f_i-\bar f)^2}.
\]
The numerator is $f^\mathsf T(D-A)f$, and centering projects off constants in the degree inner product. For $t<1$, the matrix $tD-A$ is congruent to $tI-S_\sigma$. Hence $tD-A$ has exactly one negative eigenvalue iff $\lambda_2(P_\sigma)\le t$, since $\lambda_1=1$. For symmetric matrices $\succeq0$ denotes positive semidefiniteness and $\succ0$ positive definiteness.

Write $\theta_k(w)$ for the largest $\lambda_2(P_\sigma)$ at residual rank $k$. The cost is $\Lambda_J(w)=\max_{2\le k\le r}\theta_k(w)$, with infimum $\beta(J)=\inf_{w>0}\Lambda_J(w)$. A law \emph{passes} $t$ when its cost is at most $t$, and passes strictly when its cost is less than $t$. The complex \emph{supports} $t$ if some positive law passes $t$. Its support is the ray above $\beta(J)$, including $\beta(J)$ exactly when the infimum is attained. Write $f_J(R)$ for the infimum subject to $R^{-1}\le w_F/w_G\le R$ for ridge-adjacent facets. We abbreviate $\beta(J)$ to $\beta$ when unambiguous.

Suppose any two facets of a rank-$k$ link share at least $s$ vertices. Each row of $L=(I+(k-1)P_\sigma)/k$ is a mixture of uniform measures on the link facets. Any two facet measures differ by at most $1-s/k$ in total variation. By convexity the same bound holds for any two rows. Hence $\max Lf-\min Lf\le(1-s/k)(\max f-\min f)$. Taking a nonconstant eigenfunction of $P_\sigma$ gives $\lambda_2(P_\sigma)\le1-s/(k-1)$ for every choice of positive facet weights.

\emph{Limits of facet weights.} Pass to a subsequence on which all facet mass ratios converge in $[0,\infty]$. Facets lie in the same level when their ratio has finite positive limit. Order representative masses $a_j$ by $a_{j+1}/a_j\to0$. In a fixed link let $V_j$ be the vertices first appearing at level $j$, and $S_j$ the symmetric walk on its level-$j$ facets of weights $\lim w_F/a_j$. Omit empty levels. Then
\begin{equation}\label{eq:weightlayers}
 S_\sigma\ \longrightarrow\ \bigoplus_{j:V_j\ne\varnothing} S_j[V_j,V_j].
\end{equation}
At a vertex first appearing at level $j$, the degree divided by $a_j$ tends to the degree in the level-$j$ walk. Across levels $i<j$ an edge mass is $O(a_j)$, hence its normalized entry is $O(\sqrt{a_j/a_i})$. Within $V_j$ only level-$j$ masses survive, with degrees taken before restriction. The first nonempty block has eigenvalue one. A limiting bound $t<1$ therefore tests its second eigenvalue and the largest eigenvalue of each later block. Conversely, multiply prescribed positive level-$j$ coefficients by $\epsilon^j$ and let $\epsilon\downarrow0$ to realize the limits up to scale in each level.

For a three-state walk with rows $(0,1,0),(p,0,1-p),(0,1-q,q)$, the two eigenvalues left after factoring out $z-1$ satisfy
\begin{equation}\label{eq:threecell}
 z^2+(1-q)z-pq=0 .
\end{equation}
The larger root $T(p,q)$ is nondecreasing in each of $p,q\in[0,1]$ by the quadratic formula. For a triangle of base weight $m$, equal sides of weight $u$ and a pendant edge of weight $l$ at the apex, reflection exchanges the two base vertices. On functions constant on that pair the walk has the three rows above, with $p=l/(l+2u)$ and $q=m/(m+u)$. The antisymmetric eigenvalue is $-q$.

\subsection{Attachment orders and topology}
A \emph{shelling} of a pure complex orders its facets $F_1,\ldots,F_m$ so that for $j>1$ the intersection of the simplex on $F_j$ with the preceding subcomplex is generated by a nonempty set of the ridges of $F_j$. Equivalently, all maximal old faces in $F_j$ have size $r-1$. A cone adds one common vertex to every facet. The join of complexes on disjoint vertex sets consists of unions of one face from each. For a matroid independence complex, if $I,I'$ are faces and $|I|<|I'|$, then some element of $I'\setminus I$ extends $I$ to a face. This exchange condition characterizes matroid independence complexes, whose facets are the bases.

Homology is reduced simplicial homology over the indicated field. By Reisner's criterion \cite{Reisner}, Cohen--Macaulayness means $\widetilde H_j(\lk_J\sigma)=0$ for $j<d-|\sigma|$. A tree decomposition assigns vertex sets (bags) to the nodes of a tree. Each graph edge lies in a bag, and the bags containing each vertex form a nonempty subtree. Treewidth is the least possible maximum bag size minus one.

For $d\ge2$, give real cochains the inner products weighted by $w(\tau)$. Let $\phi$ be a harmonic $(d-1)$-cochain, annihilated by the coboundary and the adjoint of the previous coboundary. For each $(d-2)$-face $\sigma$ set $f_\sigma(v)=[\sigma v:\sigma]\phi(\sigma v)$, where brackets denote oriented incidence signs. The adjoint equation gives $f_\sigma$ degree mean zero. On an oriented facet $F=[v_0,\ldots,v_d]$ write $a_i=(-1)^i\phi(F\setminus\{v_i\})$ using induced vertex order. The coboundary equation on $F$ gives $\sum_i a_i=0$. Summing over pairs of omitted vertices, $F$ contributes $-2w_F\sum_{i<j}a_i a_j=w_F\sum_i a_i^2$ to the adjacency form and $dw_F\sum_i a_i^2$ to the degree form. Consequently
\begin{equation}\label{eq:weightedgarland}
 \sum_\sigma f_\sigma^\mathsf T A_\sigma f_\sigma
       =\frac1d\sum_\sigma f_\sigma^\mathsf T D_\sigma f_\sigma .
\end{equation}
A nonzero class in $H^{d-1}(J;\mathbb R)$ has a nonzero harmonic representative, hence some $f_\sigma\ne0$. The identity and the mean-zero Rayleigh bound give $\lambda_2(P_\sigma)\ge1/d$ in some bottom link. The calculation applies to links and lower-dimensional skeleta with induced face masses.
\subsection{Index of notation}\label{sec:symbols}

\noindent\begin{tabular}{@{}p{.18\linewidth}p{.61\linewidth}p{.15\linewidth}@{}}
\hline
Symbol & Complexes and walks & Location\\ \hline
$J,F,\sigma$ & Complex, facet, face indexing a link. & Section \ref{sec:prelim}\\
$d,r,k$ & Dimension, facet size $r=d+1$, residual rank $k=r-|\sigma|$. & Section \ref{sec:prelim}\\
$\operatorname{St}_J(\sigma),\,\lk_J\sigma$ & Closed star and link of $\sigma$, with $\lk_J\varnothing=J$. & Section \ref{sec:prelim}\\
$w_F,\,w(\sigma)$ & Positive facet mass and total mass of the facets containing $\sigma$. & Section \ref{sec:prelim}\\
$A,D,P_\sigma$ & Link adjacency, degree diagonal, and walk $D^{-1}A$. & Section \ref{sec:prelim}\\
$\theta_k,\,\Lambda_J$ & Largest second eigenvalue among rank-$k$ links and among all tested links, respectively. &Section \ref{sec:prelim}\\
\hline
\end{tabular}

\noindent\begin{tabular}{@{}p{.18\linewidth}p{.61\linewidth}p{.15\linewidth}@{}}
\hline
Symbol & Bounds and constructions & Location\\ \hline
$\beta(J),\,\beta_b$ & Infimal cost over positive laws, or over laws with prescribed moment $b$. & Section \ref{sec:marginalflags}\\
$\mathcal W_t,\,\Pi_t$ & Positive facet laws of cost $\le t$ and corresponding stationary vertex distributions. & Theorem.~\ref{thm:lawuniversality}\\
$J_G,\,\alpha_n$ & Corank-two complex encoded by forbidden graph $G$; $\alpha_n=\beta(J_{C_n})$. & Theorem~\ref{thm:longcycles}\\
$S_\sigma,\,\Sigma$ & Symmetric link matrix and shared vertex set of a separator. & Section~\ref{sec:prelim}, Proposition\ref{prop:separatorloads}\\
$\tau_m$ & Path threshold $[2\cos(\pi/(m+2))]^{-1}$ for a forest complement. & Proposition~\ref{thm:forestcore}\\
\hline
\end{tabular}

\section{Shellings and orders of magnitude}\label{sec:orders}

\begin{theorem}\label{thm:fieldmenu}
Let $J$ be finite, pure of dimension $d\ge1$, and locally connected. Order its facets by decreasing mass, breaking ties arbitrarily. Suppose masses of ridge-adjacent facets differ by a factor $\ge R>1$. A nonshelling order gives $\Lambda_J(w)>1-2/R$. A shelling with $R\ge2$ gives $\Lambda_J(w)\le a/[1-(d-1)a]$ for $a=2\sqrt{R-1}/R$ and $(d-1)a<1$.

Without assuming local connectivity, fix $0<t<1$ and label the vertices $1,\ldots,n$. Write $(wx)_F=w_F\prod_{i\in F}x_i$. If $E$ counts adjacent pairs and $Q>(2/(1-t))^2$, then $J$ is shellable iff one law passes $t$ under every field $x_i=Q^{ji}$, $0\le j\le E$. Alternatively, $1+m(n-1)\binom n2$ fields taking at most three values suffice for $m$ facets. A shelling supplies one law for any prescribed compact set of fields.
\end{theorem}
\begin{proof}
At each vertex of a bottom link, mark the incident edge of greatest mass. The ratio hypothesis makes this edge unique. An edge introduces two vertices exactly when both endpoints mark that edge. Thus every nonempty prefix is connected precisely when the first edge is the only doubly marked edge. A shelling restricts to each link: an old face through the fixed face lies in an old ridge containing both. Conversely, assume every bottom-link order has connected nonempty prefixes. Induct on residual rank. Every proper tested link inherits the hypothesis, so its induced order is a shelling. If a facet $F$ has a maximal nonempty old face $H$ smaller than a ridge, the residual facet $F\setminus H$ arrives disjointly after an earlier facet in the link at $H$, a contradiction. Thus every nonempty attachment is a union of ridges. At rank at least three any two ridges of $F$ meet, so an attachment cannot join two earlier components. A later disjoint arrival would increase the component count permanently, contradicting final connectivity.

If shelling fails, choose the lighter of two doubly marked edges, of mass $W$. The two endpoints of the lighter edge form a cut of mass $c<2W/(R-1)$ by geometric summation at each endpoint. The marked edges are disjoint, so each side contains an internal edge of mass at least $W$ and has crossing mass $c$. The degree volumes $v_1,v_2$ are therefore at least $2W+c$. The centered cut indicator has normalized Laplacian quotient $c(1/v_1+1/v_2)$, giving $1-\lambda_2\le2c/(2W+c)<2/R$.

For a shelling, set aside the doubly marked edge of the bottom link. Orient every other edge toward an endpoint where the edge is unmarked. For unit $f$, put $u=\sum_{i\to j}P_{ji}f_j^2\le1/R$, since the marked probability exceeds $1-1/R$ at each head. The reverse sum $\sum_{i\to j}P_{ij}f_i^2$ is at most $1-u$. Cauchy--Schwarz bounds the oriented contribution by $2\sqrt{u(1-u)}\le a$. The retained edge has positive index one, so $\theta_2\le a$.

For descent \cite{OppenheimDescent}, sample distinct ordered vertices $X,Y,Z$ uniformly in a random weighted facet. Conditional on $X=x$, the pair $(Y,Z)$ is a stationary step in the link of $x$. If each vertex link passes $b<1$, a centered unit eigenfunction $Pf=\lambda f$ gives $\lambda=\mathbb E f(Y)f(Z)\le b+(1-b)\mathbb E[((Pf)(X))^2]=b+(1-b)\lambda^2$. Connectivity gives $\lambda<1$, hence $\lambda\le b/(1-b)$. Iterate while the asserted bound is below one.

Shelling masses $\epsilon^k$ remain uniformly separated on compact positive field sets as $\epsilon\downarrow0$. A nonshellable connected-link support passing $t$ requires an adjacent ratio in $(1/T,T)$, $T=2/(1-t)$. For a facet pair exchanging $i,i'$, the log mass ratio changes by $(i-i')\log Q$ per step, so the pair witnesses at most one integer $j$. A disconnected link fails under every field.

Set $L=4m/(1-t)$, $B_0=2$, $s_j=LB_j^m$, $B_{j+1}=Ls_j^2$ for $0\le j<m$. Besides the identity, test $s=s_j$ on a pair and one elsewhere, or $s$ at $z$, one on a disjoint pair and $1/s$ elsewhere. Some $(B_j,B_{j+1}]$ contains no successive mass ratio in decreasing order \cite{Matus}. Split at gaps $>B=B_{j+1}$; within classes ratios are $\le D=B_j^m$.

If the first bottom-link class (minimum $p$) is not complete multipartite, an active $z$ misses both ends of some $uv$. Give $z$ field $s$ and $u,v$ field one. The cut around $uv$ has both volumes $\ge2p$ by $uv$ and an edge at $z$. Crossing masses are $\le ps/B$ at $z$, $\le pD/s$ elsewhere, so the gap is $\le m(s/B+D/s)<1-t$. For a later $uv$ with two new ends, give both field $s$. With class maximum $W$, the cut costs $\le mWs$ and the two volumes are $\ge2Ws^2/D,2BW$, again impossible. Order facets by class, breaking ties lexicographically. In the first nonempty class of a bottom link, the edges at the least active vertex reach every other part. Every remaining edge of that class meets one of these vertices, and every later-class edge touches an earlier class.
\end{proof}

The alternating square $R,1,R,1$ costs $(R-1)/(R+1)$. For graphs shelled by mass the supremum is $1$ for $1<R\le2$, otherwise $2\sqrt{R-1}/R$. Grow trees from both ends of a unit edge, assigning children of each $w$ the masses $wR^{-j}$, $1\le j\le B$. Write $s=\sum_{j=1}^B R^{-j}$. For $R<2$ choose $s\ge1$; the unit cut separates volumes growing unboundedly with depth. For $R\ge2$ interior levels have inward and outward probabilities $1/(1+s),s/(1+s)$. Adjacent normalized level indicators couple by $\sqrt{s}/(1+s)$. Sums over $\ell$ consecutive interior levels on opposite sides span a space with quotient $2(1-1/\ell)\sqrt{s}/(1+s)$. Let $\ell$, then $B$, grow.

For $x_i=e^{hc_i}$ with distinct $c_i$, adjacent facet masses separate as $h\to\infty$. Theorem~\ref{thm:fieldmenu} gives $\max(0,\Lambda_J(wx))\to0$ for a shelling priority and $1$ otherwise. Some priority shells precisely for linearly shellable $J$ \cite{Sentinelli}. In a complete multipartite bottom graph only the first vertex and the first neighbor of that vertex can mark each other. The unit adjacency is $\mathbf1\mathbf1^\mathsf T$ minus the all-ones blocks on the parts. For unit facet weights on a matroid, a positive vertex field acts by diagonal congruence, up to a positive scalar, on each bottom adjacency matrix. The single positive direction is preserved, so descent gives cost $\le0$ \cite{ALOV,Vinzant}. For a nonmatroid, the proof of Theorem~\ref{thm:robustmarginals} gives an exposed edge of the facet polytope with endpoints indexed by $F,G$ and $|F\setminus G|\ge2$. Perturb the exposing functional generically to put those facets first: the second cannot attach along a ridge. Thus a single law passes every field at a fixed $0<t<1$ exactly on matroid supports.

\begin{proof}[Proof of Theorem~\ref{thm:shellability}]
Form the multigraph on the vertex labels in which every pair of ridge-adjacent facets contributes one edge between the two exchanged labels. Fix an order of the labels and let $p$ be the largest number of incident edges to earlier labels, with multiplicity. Fix $0<s<1$, $T=2/(1-s)$ and $Q=T^2$. Choose $x_i=Q^{k_i}$ successively with $0\le k_i\le p$ integral. Each earlier edge forbids at most one choice: the open log interval for ratio $(1/T,T)$ has length $\log Q$. Thus the tilt is $T$-separated.

For a shelling give its $j$th facet mass $R^{-j}$ and let $R$ increase in Theorem~\ref{thm:fieldmenu}. For a nonshellable support with connected links, the two doubly marked edges give a tilted bottom-link root $>s$. In the offending bottom link, cancel the field factors on the fixed face. Then $A'=XAX$, $X=\diag(x_i)$, and $XDX\preceq Q^pD'$, since $x_i/x_j\le Q^p$ on every edge. On the codimension-one subspace where $Xf$ is $D$-centered, the Rayleigh bound gives $f^\mathsf TA'f\le\max(0,\lambda_2(P)) f^\mathsf TXDXf$. Min--max yields $\lambda_2(P')\le Q^p\max(0,\lambda_2(P))$. Every law therefore costs more than $s[(1-s)/2]^{2p}$, also for disconnected links. For $p\ge1$ maximize at $s=1/(2p+1)$. If each label lies in at most $B$ facets, $p=B(B-1)$ suffices because each has at most $B-1$ replacements along the remaining nonempty ridge.

\end{proof}

If the law takes at most $h$ values and each bottom link has at most $n_0$ vertices, use $L=8\binom{n_0}2$, exponent $h$ and $0\le j<h$ in the three-valued field construction of Theorem~\ref{thm:fieldmenu}: there are at most $h-1$ successive ratios and $\binom{n_0}2$ crossings per cut. All fields have ratio $\le s_{h-1}^2$, so $\Lambda_J(w)\le(2s_{h-1}^2)^{-1}$ forces shellability. For two masses in corank two the sharp cutoff is Corollary~\ref{cor:forbiddencycles}(iv).

\subsection{Recovering a point from a feasible graph walk}\label{subsec:retraction}
\begin{proof}[Proof of Theorem~\ref{thm:lawuniversality}]
When $K$ is a single point, give the path edges successive masses $1,M,1$. Equation~\eqref{eq:threeedge} gives $\lambda_2=1/(1+M)<s$ for $M>s^{-1}-1$. The retraction is constant, and the graph criterion following Theorem~\ref{thm:marginalflags} excludes a fixed marginal because the complement is connected. Otherwise realize $K$ in the simplex $\Delta$ on its $m$ vertices. Put $c(y)=\max_{F\notin K}\min_{i\in F}y_i$ (empty maximum zero). Normalizing $(y_i-c(y))_+$ retracts the open $1/m$-neighborhood of $|K|$ in $\Delta$ onto $|K|$, in sup norm: there $c(y)<1/m\le\max y_i$, the surviving support is a face, and $c=0$ on $|K|$. Denote this retraction by $r$.

Use the Euclidean metric on the vertex simplex for the variance and mesh estimates. Choose an iterated barycentric subdivision $T$ of mesh $h$; each step multiplies the mesh by at most $d/(d+1)$ by averaging nested faces, $d=\dim K$. Replace each $u\in V(T)$ by a path $u^+,u^0,u^-$, joining triples completely over every edge. Let $f$ collapse each triple to $u$. For any feasible stationary law $\pi$, $y=\mathbb E_\pi f$ satisfies
\[
 \mathbb E_\pi\|f-y\|^2\le
 \frac{\mathbb E_{\pi P}\|f(x)-f(x')\|^2}{2(1-t)}\le\frac{h^2}{2(1-t)}
\]
by the coordinatewise Rayleigh bound. Some $f(x)\in |K|$ lies within $h/\sqrt{2(1-t)}$ of $y$ by the variance bound. Choose $h<\delta/2$ with $h/\sqrt{2(1-t)}<\delta=1/(4m)$.

For $z\in|K|$ with coordinates $\ell_u$ on $T$, put $a_u=\max_v\ell_v\epsilon^{\operatorname{dist}(u,v)}$. Use vertex factors $(b_{u^+},b_{u^0},b_{u^-})=a_u(1+\ell_u,1,1)$ and normalize the edge products $b_i b_j$. On the carrier of $z$ the induced graph is complete multipartite, its only missing pairs being the two ends of each triple. Its normalized principal matrix thus has positive index one by diagonal congruence. For $B_i=\sum_{j\sim i}b_j$, a neighbor in the triple gives $B_i\ge b_i/2$; off the carrier a step toward a maximizing $v$ gives $B_i\ge b_i/\epsilon$. Each remaining matrix entry $\sqrt{b_i b_j/(B_i B_j)}$ is at most $\sqrt{2\epsilon}$. The discarded rows and columns contribute norm at most $\Delta(G)\sqrt{2\epsilon}$ by row sums, so min--max gives cost $<s$ uniformly. An edge at a largest coordinate weighs at least $(d+1)^{-2}$, while each edge meeting the exterior weighs at most $2\epsilon$. Thus $\|y-z\|_\infty\le h+O_G(\epsilon)<\delta$. The law varies continuously with $z$ (Figure~\ref{fig:recoverpoint}).

\begin{placedfigure}
\centering
\imagealt{The endpoints u plus and u minus are both adjacent to the middle vertex and to the same external vertices. Their stationary mass ratio records the barycentric coordinate at u. A point mapped to a feasible law and then to its stationary distribution is recovered by R.}{%
\begin{tikzpicture}[x=1cm,y=1cm,font=\small,>=stealth,line cap=round,line join=round]
\coordinate (up) at (0,.20); \coordinate (mid) at (1.30,.20); \coordinate (um) at (2.60,.20); \coordinate (nbr) at (1.30,1.48);
\draw[very thick] (up)--(mid)--(um);
\draw[black!65] (up)--(nbr)--(um) (mid)--(nbr);
\foreach \a in {up,mid,um,nbr}{\fill (\a) circle (1.8pt);}
\node[below] at (up) {$u^+$}; \node[below] at (mid) {$u^0$}; \node[below] at (um) {$u^-$};
\node[above] at (nbr) {$x$};
\begin{scope}[shift={(3.90,0)}]
\node (z) at (0,1.04) {$z$}; \node (w) at (1.80,1.04) {$w_z$}; \node (p) at (3.60,1.04) {$\pi_z$};
\draw[->] (z)--node[above] {$i_s$}(w); \draw[->] (w)--node[above] {$\pi$}(p);
\draw[->] (p.south) .. controls +(0,-.86) and +(0,-.86) .. node[below] {$R$} (z.south);
\end{scope}
\end{tikzpicture}}
\caption{Recovering a point from a stationary law. The path replaces a vertex $u$ of the subdivided complex. Each external neighbor $x$ joins all three vertices. For the law assigned to $z$, the two ends have identical neighbor sums, so $\pi_z(u^+)/\pi_z(u^-)=1+\ell_u(z)$ records its barycentric coordinate.}
\label{fig:recoverpoint}
\end{placedfigure}

For feasible $\pi$, project $(\pi_{u^+}/\pi_{u^-}-1)_u$ orthogonally onto the probability simplex on $V(T)$. Let $y'$ be the barycenter of the vertices of $T$ with these projected weights. Move from $y$ toward $y'$ by sup distance $\min(\delta,\|y'-y\|_\infty)$ and apply $r$. This continuous map is defined within $2\delta$ of $|K|$. On our family the path ends have identical neighbor sums, so their mass ratio is $1+\ell_u$ and $y'=z$ is reached. Finally $2h<\sqrt2$, the distance between distinct original vertices, forces graph diameter at least three. A disconnected complement would give diameter at most two. The fixed-marginal criterion below now gives $\bigcap_{s>0}\Pi_s(G)=\varnothing$.

\end{proof}

\subsection{Prescribing the vertex marginals}\label{sec:marginalflags}
In a rank-$r$ complex a normalized facet law $w$ gives the empty-face walk stationary probabilities $\pi_i=\sum_{F:\,i\in F}w_F/r$. A base polytope is the convex hull of the indicator vectors of the bases of a matroid. To allow partial information about these probabilities, fix vectors $g_i\in\mathbb R^p$ and write $v_F=\sum_{i\in F}g_i$. Prescribing $\sum_F w_Fv_F=b$ fixes $r\sum_i\pi_i g_i$; choosing the coordinate vectors for $g_i$ prescribes the entire stationary law. For a nonempty set $S$ of facets put $P(S)=\operatorname{conv}\{v_F:F\in S\}$. The relative interior of a polytope is its interior in its affine hull.

\begin{theorem}\label{thm:marginalflags}
Let $J$ be finite and pure of rank $r\ge2$. A moment $b$ is realized by positive facet laws of arbitrarily small positive spectral bound if and only if all tested links are connected and the facets admit an ordered partition into nonempty layers with the following two properties.
\begin{enumerate}
\item For each prefix $S$ consisting of whole layers, $b\in\operatorname{relint} P(S)$.
\item In each rank-two link, color the edges by the layers of their facets. The first nonempty color is a complete multipartite graph on its incident vertices. Each edge of a later color has an endpoint incident to an edge of a strictly earlier color in that link.
\end{enumerate}
As $b$ varies, the set so obtained is a finite union of relative interiors of linear images of matroid base polytopes. Moreover, for each $J$ and $b$ the proof gives an explicit number $\delta(J,b)>0$ such that the same test decides feasibility at every prescribed $0<t\le\delta(J,b)$.
\end{theorem}

\begin{proof}
Write $d_F=v_F-b$. For each admissible prefix $S_j$, minimize $\sum_{F\in S_j}e^{\alpha\cdot d_F}$ over $\operatorname{span}\{d_F:F\in S_j\}$. The convex hull of the $d_F$ contains a relative ball about zero, so on a nonzero span the exponential sum is coercive and has a critical point. The resulting law $u^j_F\propto e^{\alpha_j\cdot d_F}$ has moment $b$ (take $\alpha_j=0$ on zero span). The normalized mixture $\sum_j\epsilon^j u^j$ keeps that moment. Each new facet's leading coefficient is a layer constant times $\prod_{i\in F}e^{\alpha_j\cdot g_i}$. In \eqref{eq:weightlayers} all later bottom blocks vanish by (2); the first is diagonally congruent to a complete multipartite adjacency, with just one positive direction. Descent in Theorem~\ref{thm:fieldmenu} gives the required arbitrarily small bounds.

For necessity call $S$ defective if $0\notin\operatorname{relint}\operatorname{conv}\{d_F:F\in S\}$. Separation gives a functional $\ell$ nonnegative on $S$, somewhere positive there, with $|\ell(d_F)|\le1$ on all facets. For each nonempty defective $S$, maximize $\max_{F\in S}\ell(d_F)$ under these constraints by one linear program per candidate facet. Let $\eta>0$ be the least such maximum, or one if there are none. For $m$ facets set
\[
 B_0=2+2m/\eta,\qquad B_{j+1}=16(mB_j^m)^4,\qquad
 \delta(J,b)=[2(mB_{m-1}^m)^4]^{-1}.
\]
Among the $m$ intervals $(B_j,B_{j+1}]$, $0\le j<m$, one contains no successive ratio in decreasing mass order. Split at ratios exceeding $L=B_{j+1}$, so each layer has contrast at most $D=B_j^m$. A defective prefix of minimum mass $v$ contributes at least $\eta v$ to the zero moment sum against its separator; all later terms contribute at worst $-mv/L$. This proves (1). Disconnected links cost one.

If the first bottom color is not complete multipartite, take an edge $ij$ and a vertex $k$ missing both ends in this color, with neighbor $l$. Keep these four slots, first-color edges, and full degrees. Expansion at $k$ gives determinant $(S_{ij}S_{kl})^2\ge(mD)^{-4}$ for the normalized matrix. It has trace zero and norm at most one by entrywise domination, hence two positive roots, both at least $(mD)^{-4}$. Restoring later entries costs at most $3/L$ in norm. If a later edge has two new ends, pair it instead with the heaviest first-color edge. Their normalized entries are at least $1/(mD)$ and $1/m$. A crossing normalized entry is at most $1/\sqrt L$ since its mass is at most $1/L$ times the heavy edge and its new endpoint degree dominates its mass. The crossing block costs at most $2/\sqrt L$ in norm. In either case interlacing gives cost $>\delta(J,b)$, proving (2) and the positive cutoff.

For nested prefix polytopes, a supporting hyperplane of any prefix through a relative interior point of the first contains the first polytope. Their relative interiors therefore intersect in the relative interior of the first or not at all. When the intersection is nonempty, let $M$ be the complex generated by the first-layer facets. In each tested link of $M$, the principal block on its active slots converges under the mixture to the full limiting walk there. Interlacing and the first paragraph give second root $\le0$, so the four-slot determinant test above forces complete multipartiteness.

To check augmentation, work in any link and insert an active vertex $a$ into a face $B$ missing it. For maximal $S\subseteq B$ with $Sa$ a face, two slots of $B\setminus S$ would form an edge missing $a$ at both ends in the link at $S$. Thus insertion costs at most one slot. Given $|I|<|B|$, contract $I\cap B$ before each insertion of a missing member of $I$; discard an extra member outside $I$ if needed to maintain size. At the end $I$ extends by an original member of $B\setminus I$. Thus $M$ is a matroid with absent labels as loops. The first polytope is the image of its base polytope under the matrix of columns $g_i$, and there are finitely many partitions.

\end{proof}

The prefix condition is the positive-linear-fiber condition of the positive Bergman complex \cite{AKW}. For a connected graph with admissible stationary law $\pi$, it reduces to $\pi(C)\le1/2$ for each complement component $C$. Indeed positivity makes the first color spanning. Each $C$ lies in one part of that complete multipartite graph, and an edge contributes at most one end to the part.

Conversely, at equality take the complete bipartite cut at $C$, with product weights giving the two marginals. If every inequality is strict, reserve a small equal weight on every cross-component edge. The renormalized residual masses of the components remain below $1/2$. Represent them by adjacent intervals on the unit circle. A uniform point and its antipode choose distinct components almost surely; sample each endpoint proportionally to its residual marginal. Restoring the reserve gives positive weights on all cross edges with law $\pi$. All remaining edges can follow this spanning first layer. In particular no fixed positive marginal on a five-cycle works down to zero.

\begin{theorem}\label{thm:robustmarginals}
Fix $0\le t<1$. For a finite pure complex $J$ of rank $r\ge2$, every stationary vertex law realizable by positive facet weights is realizable with $\Lambda_J\le t$ if and only if $J$ is a matroid independence complex. If $J$ is not a matroid, two linear measurements of the vertex probabilities suffice to force the best possible bound arbitrarily close to one.

More generally, let $J$ be locally connected, let $b_*$ be any moment of a positive law as in Theorem~\ref{thm:marginalflags}, and take $b_0$ in the closed moment polytope. Set $b_\epsilon=(1-\epsilon)b_0+\epsilon b_*$ and let $\beta_b$ be the infimum of $\Lambda_J$ at moment $b$. Then $\limsup_{\epsilon\downarrow0}\beta_{b_\epsilon}<1$ exactly when $b_0$ has a representing law whose positive facets generate a locally connected subcomplex. Otherwise $\beta_{b_\epsilon}\to1$.
\end{theorem}
\begin{proof}
Suppose laws tending in moment to $b_0$ have costs bounded by $s<1$. Pass to a limit law $u$ and let $X$ be generated by its positive facets. In each tested link of $X$, restriction to the slots of positive limiting degree gives its normalized $u$-walk. Interlacing excludes two roots one, so $X$ is locally connected. Conversely, let $u$ represent $b_0$ on a locally connected subcomplex and choose $v>0$ of moment $b_*$. For $(1-\epsilon)u+\epsilon v$, links missing $X$ retain their $v$-walks. The other limits in \eqref{eq:weightlayers} consist of the connected $u$-walk and the $v$-walk restricted to the remaining slots. This proper principal block has radius below one: a zero-energy vector extended by zero is constant on the connected link. There are finitely many links.

In a matroid link, augmentation excludes a vertex missing both ends of an edge. Thus the bottom graphs are complete multipartite and all tested links are connected. For every admissible marginal the exponential law of Theorem~\ref{thm:marginalflags} on all facets has that marginal. Its vertex factors diagonally scale the bottom adjacency, preserving its single positive direction. Descent gives cost at most zero.

Write $v_F=\mathbf1_F$. If every edge of $\operatorname{conv}\{v_F\}$ exchanges a single label, then basis exchange holds \cite{GGMS}. Indeed $v_G-v_F$ is a nonnegative combination of incident edge directions at $v_F$: slicing the tangent cone by $-\sum_{i\in F}x_i=1$ gives a polytope with those rays as vertices. Each summand increases only coordinates outside $F$, so a coordinate in $F\setminus G$ can decrease only by an exchange into $G\setminus F$. This implies augmentation: for faces $I,I'$ with $|I|<|I'|$, take facets $F,G$ with $I\subseteq F$ and $I'\subseteq G$. Exchange towards $G$ until $F\setminus G\subseteq I$. Then $|G\setminus F|\le|I\setminus I'|<|I'\setminus I|$, and $F$ contains an element of $I'\setminus I$.

A nonmatroid therefore has an exposed edge $[v_F,v_G]$ with $k=|F\setminus G|\ge2$. Take an affine functional zero on this edge and at least one on all other facet vectors. At the mixture of the edge midpoint and any positive-law moment, in proportions $1-\epsilon,\epsilon$, prescribe the functional and one coordinate $i\in F\setminus G$ of $r\pi$. The first measurement bounds the mass outside $F,G$ by $O(\epsilon)$, and the second forces each of their masses to be $1/2+O(\epsilon)$. In the link of $F\cap G$ the cut $F\setminus G$ has both degree volumes bounded below; only the outside mass crosses, at most $\lfloor k^2/4\rfloor$ per unit. The cut indicator gives $\lambda_2\ge1-O(\epsilon)$ uniformly over realizations.

\end{proof}

One scalar measurement cannot force this loss of gap on a locally connected $J$. Mix the uniform law with mass on a facet of maximum or minimum score, according to which side of the uniform mean contains the target. This realizes every feasible scalar target. At the single-facet endpoint the preceding block argument gives a limiting second eigenvalue below one. Continuity on each segment and the finite number of possible facets give a uniform bound below one depending only on $J$. For a connected graph even an arbitrarily small positive bound can be met at any feasible scalar target $b$. Unless all edge scores equal $b$, choose a sequence of successively incident edges from below $b$ to above it, with intervening scores equal to $b$ (trim a path in the graph of incident edges). If the two ends meet directly, use them as a two-edge first layer. Otherwise start with the intervening edges one by one and then add both ends together. All prefixes realize $b$ in their relative interiors. Add the remaining edges in a connected order and apply Theorem~\ref{thm:marginalflags}. In the constant case any connected edge order suffices.

\subsection{Quantitative bounds and families of supports}
\begin{theorem}
\label{thm:orders}If the skeleton of a pure $d$-complex $J$, $d\ge2$, has treewidth $\le d+1$, then for each $0<t\le1/d$ support at $t$ is equivalent to real Cohen--Macaulayness. Over any field Cohen--Macaulayness gives a shelling from any facet. Given the decomposition, a shelling or an obstruction to shellability can be found in polynomial time.

At arbitrary treewidth ($d\ge1$), for each $0<t\le1$, assigning mass $(t/3)^{2j}$ to the $j$th facet of a shelling gives cost at most $t$. Conversely $\delta_m=(55m\,8^{m-1})^{-1}$ suffices for $m$ facets. On locally connected $J$, rational weights with $\theta_2\le\delta_m$ yield a polynomial-time shelling, with larger cutoffs for triangle- or $K_4$-free links. A locally connected nonmatroid of ridge multiplicity $\le b$ and ratio $\le R$ has $\theta_2\ge(bR)^{-2}$, sharply in exponent even on subcubic graphs.

For $a_F>0$ and a linear space $U$ containing the vertex fields $(\sum_{v\in F}h_v)_F$, the laws $a_Fe^{u_F}$, $u\in U$, support all positive bounds iff some $u$ strictly orders a shelling. Ridge fields suffice for shellable complexes, vertex fields precisely for linearly shellable ones \cite{Sentinelli}.
\end{theorem}

\begin{proof}[Quantitative estimates in Theorem~\ref{thm:orders}]
If a bottom-link vertex $z$ misses an edge $xy$, compress $S$ to $e_z,Se_z/\|Se_z\|,(e_x+e_y)/\sqrt2$. The compression has positive trace and determinant $-(P^2)_{zz}S_{xy}$, both factors are at least $1/(bR)$. Indeed each bottom-link vertex represents a ridge in at most $b$ facets, and the incident edge masses differ by at most a factor of $R$. Each positive transition probability is therefore at least $1/(bR)$. Interlacing and $\|S\|=1$ give the bound. For sharpness give the pendant and opposite triangle edges mass $u=1/R$, the other edges one. In \eqref{eq:threecell} we have $p=u/(2+u)$ and $q=u/(1+u)$; hence $T=pq/(1-q+T)\asymp R^{-2}$. Without such a triple, complete multipartite bottom graphs have unit adjacency nonpositive on zero-sum vectors. Descent gives matroidality \cite{OppenheimDescent,Vinzant}.

By Theorem~\ref{thm:fieldmenu} we need connected bottom prefixes. For adjacent reference ratios bounded by $K$, multiply $w_F$ by $Q^{\sum_{i\in F}t_i}$ with independent $t_i$ uniform on $\{0,\ldots,L-1\}$. Break ties by a generic vertex field and restore reference masses after ordering. As above $\lambda_2(P')\le Q^{L-1}\max(0,\lambda_2(P))$.

In a square $(a,b;c,d)$ take $s=\log_Q(ad/bc)\ge0$. For $s<1$ forbid opposite leaders (including ties). Opposite products gain equal factors, so such leaders require $\log_Q(a'/c'),\log_Q(a'/b')\in[0,s]$, allowing at most one integer per independent label difference. Opposite facets determine the link and at most two squares counted twice. At $L=m$ the expected count is $\le\binom m2/L^2<1$; conditional expectation derandomizes using polynomially many rational comparisons with powers of $Q$.

Choose the heaviest edge in each of two disconnected prefix components. After restoring $a$, scale each endpoint by its peak's inverse square root. The principal adjacency $M$ has matching entries one, cross entries $\le K$, and scaled degrees $\le\Delta=1+(b-1)K$. Square avoidance bounds other matching products $u_1,u_2\le K^2/Q$ (zeros allowed). At $Q=8K^2$, $\det M=(1-u_1-u_2)^2-4u_1u_2\ge1/2$ \cite[Proposition~3.3]{BHKL}. Trace zero and $\|M\|\le1+2K$ give two positive roots $\ge1/[2(1+2K)^3]$. Thus cost below $[2(1+2K)^3\Delta Q^{m-1}]^{-1}$ yields a shelling in $U$; at $a=1$ this exceeds $\delta_m$. For at most $H$ label-sharing neighbors per square, the local lemma \cite{ErdosLovasz} permits $L=\lceil\sqrt{e(H+1)}\rceil$ (one without squares) and $\lambda\le1/(55b\,8^{L-1})$ at $a=1$.

With $K=1$, $Q=1+1/m$, the determinant is at least $(1-1/Q)^2$ without $K_4$ and the triangle-free biadjacency has least singular value $\ge(1-1/Q)/2$. Dividing by $bQ^{m-1}$ gives sufficient original cutoffs $1/[81b(m+1)^2]$ and $1/[6b(m+1)]$, respectively.

Conversely a shelling introduces at most one slot per later facet. At successive ratios $\le x^2$, $x=\lambda/3$, remove the first clique of positive index one. After birth $b(v)$, facet $j$ contributes at most $x^{j-b(v)}$ to its row, and the birth step at most $x$ because all partners are older. Min--max gives cost $\le x+x/(1-x)\le3x$. This also applies to $a_Fe^{su_F}$ at large $s$ if $u$ orders a shelling.

Give a ridge born at step $j$ score $-B^j$, $B>d+1$. Decreasing facet sums group facets by their latest ridge birth. In group $j$ a facet other than $F_j$ shares at most one new ridge with it; its other ridges already cover the boundary of this ridge. Any tie order thus shells, and a generic vertex field separates ties. Ridge fields contain vertex fields, each facet vertex lying in $d$ ridges.

\end{proof}
A complex is linearly shellable if some vertex order gives a lexicographic shelling \cite[Theorem~3.2]{Sentinelli}. For adjacent reference ratios $\le K$ and maximum ridge multiplicity $b$, put $\Delta=1+(b-1)K$ and let $\kappa_K$ be the first positive zero of $z^3-z^2-(1+2K^2)z+1$. A vertex tilt of the reference law with cost $<\kappa_K/\Delta$ forces a lexicographic shelling; the converse for arbitrarily small positive bounds follows from Theorem~\ref{thm:orders}.

Perturb the vertex factors to be distinct within the slack and mark the earliest edge at each bottom vertex. A unique double mark in each link suffices by Theorem~\ref{thm:fieldmenu}. Otherwise take two doubly marked edges. An alternative matching would decrease both partners' factors while preserving the product of all four, so the cross edges form a substar with entries $p,q$ (zeros allowed). Scaling each endpoint by its peak mass to power $-1/2$ gives unit matched entries, $p,q\le K$, and degrees $\le\Delta$. The adjacency polynomial is $z^4-(2+p^2+q^2)z^2-2pqz+1$, bounded below on $z\ge0$ by $(z+1)[z^3-z^2-(1+2K^2)z+1]$. Determinant one and trace zero give two positive roots, both at least $\kappa_K$. Min--max on their span gives the claimed contradiction. A disconnected link already costs one.

For arbitrary $w$, put length $\log(w_{Rj}/w_{Ri})$ on every ridge exchange $i\to j$ at $R$. The least achievable ridge ratio under vertex fields is $e^\mu$, where $\mu$ is the maximum cycle mean (zero without arcs): summing potential inequalities gives the lower bound, and longest-path potentials after subtracting $\mu$ attain it. The cubic is positive and decreasing through $(2+2K^2)^{-1}$, so $\kappa_K>1/(4K^2)$. Without a lexicographic shelling, cost $\le t$ forces $e^\mu\ge(4bt)^{-1/3}$. The shellable example of \cite[Fig.~2]{Sentinelli} has $b=4$ and no lexicographic shelling, hence cost $\ge\kappa_1/4$ under all vertex tilts of the unit law.

\emph{The eight-vertex example.} Each entry $F/R_F$ lists a facet and the vertices $i$ for which $F\setminus\{i\}$ is old, in shelling order across rows. No earlier facet contains $R_F$, so every old face lies in an old ridge. Maximum ridge multiplicities by least label $1,\ldots,6$ are $3,4,3,3,2,0$ ($246$ occurs four times).
\[
\begin{array}{lllll}
4567/\varnothing &3567/3 &2467/2 &2478/8 &2468/68\\
1468/1 &2367/23 &2357/25 &2356/256 &2346/34\\
3468/38 &1368/13 &1348/134 &1248/12 &1246/126\\
1234/123 &1235/15 &1358/58 &1357/17 &1257/127
\end{array}
\]

A lexicographic shelling would induce a connected edge order in every two-vertex link. Two disjoint edges of the link cannot both join mutually earliest neighbors: neither endpoint of the later edge would have appeared before that edge. Write $ij$ in a comparison column for $i\prec j$. For each pair of candidate edges $e,f$ in the link of $S$, at least one listed comparison must hold. The entries are obtained by looking up all alternative neighbors at their four ends in the facet list above. For instance the edges in the link of $27$ form the path with successive edges $48,46,36,35,15$.
\[
\begin{array}{ccll@{\quad}ccll}
 &S&e,f&\text{comparisons}&&S&e,f&\text{comparisons}\\ \hline
A&27&15,48&31,68&K&56&23,47&34,72\\
B&27&15,46&31,34,86&L&27&36,48&43,56,68\\
C&16&24,38&43,82&M&37&15,26&21,52,56,61\\
D&27&15,36&31,43,56&N&36&57,48&14,25,27,28\\
E&46&18,57&21,25,28,31&O&36&18,57&25,27,41\\
F&57&12,36&16,26,31,32,43&P&13&57,68&27,46,56,87\\
G&27&35,48&13,65,68&Q&13&48,57&27,28,54,64,87\\
H&27&35,46&13,34,65,86&R&13&24,57&27,54,82,87\\
I&35&26,18&16,28,72,76,78&S&57&23,46&12,13,34,62\\
J&46&38,57&13,23,25,28&T&35&18,67&16,26,27,28,78\\
\end{array}
\]
The table below eliminates every vertex order. The letter following a forced comparison names the list in which it is the last available choice. Each final list has no available comparison. The rows partition all orders by comparing first $1,3$, then on the $31$ branch $2,7$, then the remaining pairs indicated in the first column. For instance the first row forces $5\prec6\prec8\prec2\prec1\prec3\prec4$, contradicting F.
\[
\begin{array}{l l c}
\text{initial}&\text{forced in order}&\text{violated list}\\ \hline
13&68(A), 34(B), 82(C), 56(D), 21(E)&F\\
31,27,56&68(G), 34(H), 82(C), 16(I)&J\\
31,27,65&34(K), 82(C), 68(L), 16(I), 52(M)&J\\
31,72,78,56&68(G), 34(H), 82(C), 14(N)&O\\
31,72,78,65&46(P), 28(Q)&R\\
31,72,87,26&65(G), 43(L), 12(S)&M\\
31,72,87,62&16(T), 25(J)&M\\
\end{array}
\]

\section{Link tests in small corank}\label{sec:smallcorank}
\subsection{Three omitted labels and their multiwedges}\label{sec:corankthree}
In corank $c$, overlap gives $\lambda_2\le(c-1)/(k-1)\le1/2$ for residual rank $k\ge2c-1$. All other links have at most $3c-2$ labels, so connected unit laws have a uniform gap below one.

\begin{proposition}\label{prop:geodesic}
Suppose $K$ is pure of rank $k\ge3$ on at most $2k$ vertices, its graph is connected, and any disjoint facets $F,G$ admit a path $H$ of $k$ ridge steps. Its unit graph walk has second root at most $(k-2)/(k-1)$. For positive facet masses take the maximum of this bound and $\max_{F\cap G=\varnothing}\min_H\lambda_2(P_H)$, using the inherited masses on each path and omitting the latter term if all facets meet.
\end{proposition}
\begin{proof}
Suppose a centered eigenfunction $Pf=\lambda f$ has $\lambda>t$, the proposed bound. Some facet through a maximum of $f$ is wholly positive: otherwise each facet average over the other $k-1$ slots is at most $(k-2)\max f/(k-1)$. Apply the same argument to $-f$. The two monochromatic facets exhaust the vertices; join them by a minimizing path $H$. Write $f=p-q$ for the positive and negative parts. For $g=\alpha p-\gamma q$ the eigen-equation gives
\begin{equation}\label{eq:signparts}
 g^\mathsf T(A-tD)g=(\lambda-t)g^\mathsf TDg+(\alpha-\gamma)^2p^\mathsf TAq .
\end{equation}
Choose $\alpha,\gamma>0$ to center $g$ for the degrees on $H$. The path bound makes the contribution from $H$ nonpositive on the left. Every other facet contains both signs, so $(\sum g_i)^2\le(k-1)\sum g_i^2\le[1+t(k-1)]\sum g_i^2$. Thus each remaining contribution is nonpositive, contradicting the strictly positive right side.

A shortest exchange path consists, after relabeling, of the length-$k$ windows in $[2k]$. At unit weights $L=(I+(k-1)P_H)/k$ chooses uniformly a window containing $i$ and then a uniform slot. Its possible starts form $[\max(1,i-k+1),\min(i,k+1)]$; common quantiles and offsets preserve order. Thus the operator induced by $L$ on consecutive differences has nonnegative entries. Take $f_i=k+1-i$ for $i\le k$ and $k-i$ thereafter. Window $j$ sums to $(k+1)(k/2-j+1)$, so averaging over starts $1,\ldots,i$ and reflecting yields $Lf=(k+1)f/(2k)$. The consecutive differences $f_i-f_{i+1}$ are strictly positive, so the displayed eigenvalue is the Perron root on differences. Hence $\lambda_2(P_H)=1/2$.

\end{proof}
\begin{lemma}\label{lem:small-link-bounds}
A connected simple graph on at most five vertices, with unit edge weights, has second walk eigenvalue at most $2/3$ unless it is the five-vertex path, whose second eigenvalue is $1/\sqrt2$. A locally connected pure triangle complex on at most six vertices, with unit facet weights, has second walk eigenvalue at most $1/2$.
\end{lemma}
\begin{proof}
Allow edge masses in $[1,q]$, $q\le5/4$. If $\lambda_2>2/3$, the smaller strict sign class of a second eigenfunction has at most two vertices. Each needs a same-sign neighbor, so the class consists of the endpoints of an edge $ab$. Thus $\lambda_2^2\le P_{ab}P_{ba}$. Two nonleaves give $\lambda_2\le q/(q+1)$, and any degree at least three gives $\lambda_2\le\sqrt{q/(q+2)}$. The edge must join a leaf to a degree-two vertex. Removing the leaf and its neighbor leaves a connected graph on at most three vertices, so the original graph is a path, a fork or a triangle with a two-edge tail.

The unit path on $n$ vertices has roots $\cos(j\pi/(n-1))$ on the cosine modes. In the other two graphs call the remaining three vertices $c,d,e$, with $c$ at the tail and $m=\mathbf1_{de\in E}$. At $t=2/3$ eliminate the leaf and the positive definite $d,e$ block from $tD-A$. The remaining off-diagonal is $-1$; the diagonals are $2t-1/t=-1/6$ and $3t-2/[(1+m)t-m]$, respectively $-1$ or $-4$ for the latter. Their product is below one, so exactly one eigenvalue of the pencil is negative. This proves the unit bound in both cases.

For triangles, connected vertex links and skeleton give ridge connectivity. Disjoint facets $U,V$ exhaust the labels. On a ridge path from $U$ to $V$, the step dropping from two vertices of $U$ to one starts at a ridge neighbor of $U$ and ends at a ridge neighbor of $V$. Apply Proposition~\ref{prop:geodesic}.
\end{proof}
\begin{theorem}Suppose\label{thm:corankthree} each facet omits three labels. At every $1/\sqrt2\le t<1$, support is equivalent to local connectedness, and unit weights suffice. Equivalently, on each five-set the edges complementary to the allowed omission triples must be connected on their active labels or absent, and no six-set may contain exactly two complementary omission triples.

On such a support, $\beta(J)<1/\sqrt2$ iff there are real numbers $h_F$ such that $h_b+h_c>h_a+h_d$ for every five-vertex path link with consecutive facets $a,b,c,d$. With $m$ facets this test decides support at each prescribed $1/\sqrt2-1/(512\cdot5^{m+1})\le t<1/\sqrt2$. There are examples of unbounded dimension without a cone vertex for which $\beta(J)=1/\sqrt2$ and every optimal law is constant.
\end{theorem}
\begin{proof}
Overlap gives $2/(k-1)\le2/3$ for $k\ge4$. A disconnected rank-three link is two disjoint triangles and costs one. For connected links apply Lemma~\ref{lem:small-link-bounds}.

For a tree, let $B$ be oriented incidence, $D$ the degree matrix and $R=\diag(1/w_e)$. The positive normalized Laplacian eigenvalues are those of $R^{-1/2}B^\mathsf TD^{-1}BR^{-1/2}$ by full column rank. Thus $B^\mathsf T\diag(s_v)B\succeq(1-t)R$ tests the bound with some $s_v\le1/D_{vv}$, equivalently $\diag(1/w_e:v\in e)\succeq s_v\mathbf1\mathbf1^\mathsf T$ \cite{AndersonDuffin}. If only bottom trees are tight, interpolate these common reciprocal masses and the $s_v$ toward a solution strict in the incidence pencils. The vertex inequalities remain weak and all other links retain slack for sufficiently small interpolation parameter.

For a four-edge path of masses $a,b,c,d$ write $z_e=1/w_e$ and $\ell(z)=z_a+z_d-z_b-z_c$. On the two-slot side the squared walk has off-diagonal sum $bc[(a+b)^{-1}+(c+d)^{-1}]/(b+c)=1-\lambda_2^2$. In reciprocal masses this is the identity
\[
4(z_b+z_c)(1/2-\lambda_2^2)=\ell(z)
 -\frac{(z_a-z_b)^2}{z_a+z_b}-\frac{(z_d-z_c)^2}{z_d+z_c}.
\]
Thus strict improvement requires $\ell(z)>0$ on every path (use $h=-z$ in the statement). Conversely, maximize $\eta$ under $|h_F|\le1$, $0\le\eta\le4$, $\ell(h)\ge\eta$ on all paths. If the strict system is feasible, its sign reversal from the statement can be scaled into this box. At a positive optimal vertex Cramer's rule gives $\eta\ge u=5^{-(m+1)/2}$, since the integral rows have norm at most $\sqrt5$. Set $z_F=1+\epsilon h_F$, $\epsilon=u/16$. The two squared-difference terms sum to at most $4\epsilon^2/(1-\epsilon)\le5\epsilon^2$. Since $4(z_b+z_c)\le9$, division by $1/\sqrt2+\lambda_2<2$ yields $1/\sqrt2-\lambda_2\ge(\epsilon u-5\epsilon^2)/18>u^2/512$. With a path $m\ge4$ and $\epsilon<1/128$; the Rayleigh formula preserves at least $(1-\epsilon)/(1+\epsilon)$ of each other unit gap $\ge1/3$, keeping its root below $0.68$. Without paths unit weights suffice.

On $\mathbb Z/7$ allow $\{i,i+s,i+3s\}$, $s=\pm1$ \cite[Table~1]{Csaszar}. The links fixing $\{0,i\}$ for $i=1,2,3$ have paths $(5,2,4,6,3)$, $(3,4,1,5,6)$, $(1,6,5,4,2)$, respectively; each six-set contains eight triples. Dihedral symmetry puts each omission in three inner and three outer positions. At bound $1/\sqrt2$ the sum of $\ell(z)$ is zero. The path identity forces both squares to vanish on every path, hence $a=b,c=d$. In omission notation $013\sim134\sim124$ (delete $2,5$ and $0,6$); rotations connect all fourteen.

Replace labels by nonempty classes and lift omissions by choosing representatives. Proposition~\ref{prop:wedgeprescription} below preserves the bound $1/\sqrt2$ since any two facets differ on at most three labels on either side (the lifted seed has facet diameter at least two). Holding fixed all but one representative per class gives a seed link, where all facet masses coincide. Changing one representative preserves an omission avoiding the changed class, so the common mass agrees on adjacent transversals. Every label lies in an omission, excluding cones.
\end{proof}

A simplicial multiwedge replaces each label $v$ by a nonempty class $C_v$. For every old facet $F$, omit one representative of each $C_v$ with $v\notin F$ and retain all other labels \cite{BBCG} (Figure~\ref{fig:wedgelift}). The next result lets us test an entire family on its seed. The distance between facets of the same size is the number of elements of either facet outside the other.

\begin{placedfigure}
\imagealt{The seed has edges va and ab. Doubling v gives one triangular lift of va and two triangular lifts of ab.}{%
\begin{tikzpicture}[x=1cm,y=1cm,>=stealth,font=\small,line join=round]
\draw[thick] (0,0) node[left]{$v$} -- (.85,0) node[below]{$a$} -- (1.7,0) node[right]{$b$};
\foreach \x in {0,.85,1.7} \fill (\x,0) circle (1.7pt);
\draw[->] (2.2,.05) -- node[above]{$v\mapsto\{v_1,v_2\}$} (4.35,.05);
\foreach \x/\first/\second/\third in {4.8/{v_1}/{a}/{v_2},6.7/{a}/{b}/{v_1},8.6/{a}/{b}/{v_2}}{
  \begin{scope}[shift={(\x,0)}]
  \draw[fill=black!7] (0,-.3)--(1,-.3)--(.5,.5)--cycle;
  \node[below] at (0,-.3) {$\first$}; \node[below] at (1,-.3) {$\second$}; \node[above] at (.5,.5) {$\third$};
  \end{scope}}
\end{tikzpicture}}
\caption{A multiwedge over a two-edge seed. The lift of $av$ contains the whole class $C_v$. The two lifts of $ab$ each omit one member. Vertices bearing the same label are identified.}\label{fig:wedgelift}
\end{placedfigure}

\begin{proposition}\label{prop:wedgeprescription}
Let $Y$ be a multiwedge of a finite pure complex $X$ of rank at least two, with facet distance diameter $D\ge2$ in $Y$. At every $1-1/D\le t<1$, the complexes $X$ and $Y$ support precisely the same weak and strict bounds. A witnessing law on $X$ extends by giving each lift the mass of its original facet and then normalizing. When $D=3$ both equivalences and the same extension hold throughout $1/2\le t<1$.
\end{proposition}
\begin{proof}
Split a vertex $v$ into $a,b$. Facets through $v$ acquire both twins in place of $v$; each other facet lifts once per twin. The link of $a$ recovers $X$ with $b$ in the original slot. Restricting any passing law to this link proves necessity. Under the proposed extension, links fixing one or both twins inherit the corresponding old tests.

In a rank-$k$ link fixing neither, the antisymmetric twin mode has nonpositive root. In the symmetric quotient every residual facet visits the merged state. Deleting that state leaves row sums $\le(k-2)/(k-1)$, bounding the second root by interlacing (a one-state quotient contributes no second root). For $k>D$ the overlap bound is $(D-1)/(k-1)$. Their minimum is below $1-1/D$ except possibly at $k=D+1$.

In fact overlap is strict for $k>D\ge2$ under local connectivity. Equality in the facet-mean oscillation bound of Section~\ref{sec:prelim} requires every facet meeting a maximum and every facet meeting a minimum to differ in $D$ private vertices at their respective extremes. Comparing a facet with itself excludes a facet meeting both. Each extreme facet therefore has exactly $k-D$ nonextreme vertices, shared with every opposite extreme facet. All have the same such face $C$. Its link contains minima, but every facet there meeting a maximum consists entirely of maxima, contradicting connectivity. A seed supporting $t<1$ has connected tested links. In a new link, each ordinary vertex is adjacent to both twins by the lift rule. If there is no ordinary vertex, residual rank at least two forces the edge $ab$.

For $D=3$ overlap handles $k\ge5$ (strict at five) and the quotient handles $k=2$. For $k=3,4$ put $r=k-1$. On ordinary slots write $a_i,b_i$ for old incident masses from facets missing, respectively containing, the split vertex, with total facet masses $A,B$ and off-diagonal adjacencies $E_0,E_1$. On twin-symmetric vectors $(f,z,z)$ the new pencil has ordinary block $tr\diag(2a_i+b_i)-2E_0-E_1$, mixed term $-4z\sum_i(a_i+b_i)f_i$ and central coefficient $2rt(A+B)-2B$, by counting the lifts.

Extend $f$ by zero at the old split vertex if active. Subtract $\kappa$ times the old pencil evaluated at $f+2z\mathbf1/[\kappa(r-1)(1-t)]$. Mixed terms cancel, the central coefficient becomes $2rt(A+B)-2B+4r(A+B)/[\kappa(r-1)(1-t)]>0$, and the ordinary block is
\[
 t\diag\big((2r-\kappa(r-1))a_i+(r-\kappa(r-1))b_i\big)
 +(\kappa-2)E_0+(\kappa-1)E_1 .
\]
At $r=\kappa=2$ this is $2t\diag(a_i)$ since $E_1=0$. At $r=3,\kappa=5/4$, clique summation gives $E_0\preceq2\diag(a_i)$ and $E_1\succeq-\diag(b_i)$, so the difference dominates $\diag((7t/2-3/2)a_i+(t/2-1/4)b_i)\succeq0$. Restrict to the inverse image of the old centered hyperplane. A strict old bound gives strict positivity there: a nonzero vector mapping to zero has $z\ne0$.

Each intermediate split is a link of $Y$ by fixing one twin at each later split in reverse order, so its facet diameter is at most $D$. Each final lift retains mass $w_F$ before division by $\sum_F w_F\prod_{v\notin F}|C_v|$.
\end{proof}

An obstruction in a five-vertex path can be shared by different links. Quantify the cost of such sharing by the \emph{contrast}, the largest facet mass divided by the smallest. Call a facet inner or outer if it gives, respectively, an interior or an end edge in a four-edge path link. These roles refer to all occurrences of the facet.

\begin{proposition}\label{prop:sharedpaths}
Let $2/3\le t<T=1/\sqrt2$, $q=t^{-2}-1$, and assume corank three with at least one four-edge path link. Any witnessing law has contrast at least $q$. When $5t^4+t^3-8t^2-t+3\le0$, contrast $q$ is attainable exactly when all tested links are connected and no facet has both roles. After normalizing the minimum to one, the entire set at this contrast then consists of mass $q$ on the inner facets, one on the outer facets, and independent choices in $[1,q]$ elsewhere. The same conclusion holds throughout $[2/3,T)$ if no bottom link is a triangle with a two-edge tail.

If a facet has both roles, contrast at least $R_t>q$ is necessary, where $R_t$ is the unique $1<R<3/2$ satisfying
\[
 x_R=\sqrt{2(1+R)}-1,\qquad
 \tfrac12\left(\frac{x_R}{x_R+R}+\frac{1}{1+R}\right)=t^2 .
\]
Consequently, in either range of the first assertion, for any contrast cap $q\le R<R_t$ the same connectivity and role conditions decide existence under that cap. One six-vertex complex and all its multiwedges attain $R_t$ for every $t$ in this interval.
\end{proposition}
\begin{proof}
On a four-edge path the formula in Theorem~\ref{thm:corankthree} expresses $1-\lambda_2^2$ as an average of $b/(a+b),c/(c+d)$ with weights $c/(b+c),b/(b+c)$. At contrast $R$ both terms are $\le R/(1+R)$, with simultaneous equality precisely when the outer masses are minimal and the inner maximal. Thus $R\ge q$ with the asserted forced roles at equality.

For connected links with masses in $[1,q]$, $q\le5/4$, rank three retains at least $1/q$ of its unit gap $\ge1/2$ (energy increases and centered variance grows by at most $q$). Higher ranks pass by overlap. The reduction in Lemma~\ref{lem:small-link-bounds} leaves paths, forks and triangles with a two-edge tail. For a shorter path or a fork, merge sibling leaves in \eqref{eq:threeedge} to bound the squared root by $[q/(1+q)]\,2q/(1+2q)\le25/63$; paths of at most two edges have nonpositive second root.

For the triangle with tail let $a,b$ be the successive tail masses, starting at the leaf. At the attachment vertex the triangle edges have masses $c,d$; the opposite edge has mass $e$. On the endpoints of that edge, $tD-A$ has block
\[
 H=\diag(tc-(1-t)e,td-(1-t)e)+e
 \begin{pmatrix}1&-1\\-1&1\end{pmatrix}\succ0 .
\]
The displayed diagonal part is positive since $t-(1-t)q>0$. Eliminating $H$ and the leaf gives diagonal entries $t(b-qa),tb-L$ and off-diagonal $-b$, where $L=(c,d)H^{-1}(c,d)^{\mathsf T}-t(c+d)$. Constants give a negative direction, so the test is $t(qa/b-1)(L/b-t)\le1$. Inverse order bounds $L\le\phi(c)+\phi(d)$, where $\phi(x)=x^2/[tx-(1-t)q]-tx$. Differentiation gives $\phi'(x)=2v-t(1+v^2)$ with $v=x/[tx-(1-t)q]\ge1/(2t-1)$. This derivative is nonpositive: $t(1+v^2)-2v$ increases there and at the lower endpoint equals $2(1-t)(1-2t^2)/(2t-1)^2$. Thus $L\le2\phi(1)$, attained at $c=d=1,e=q$ by symmetry. Since $qa\ge b$, the positive test values are largest at $a=q,b=1$. Substitution yields $5t^4+t^3-8t^2-t+3\le0$. This accounts for every free mass in the contrast-$q$ box.

Now let one facet of mass $x$ have both roles, with $1\le w_F\le R\le3/2$. Decrease free outer masses and increase free inner masses to minimize the path root. Indeed the derivative of $1-\lambda_2^2$ in $b$ has the sign of
\[
 ca-b^2+\frac{c(a+b)^2}{d+c}\ \ge\
 1-b^2+\frac{(1+b)^2}{1+R}
 =\frac{(1+b)(2+R-Rb)}{1+R}>0 ;
\]
reflection treats $c$. The two paths give lower bounds on their squared roots
\[
 A(x)=\tfrac12[x/(x+R)+1/(1+R)],\qquad
 B(x)=[R/(1+x)+x/(1+R)]/(R+x).
\]
On $[1,R]$, $A$ increases and $B$ decreases; the two agree at $x_R$. The minimum of $\max(A,B)$ is therefore $A(x_R)$, strictly decreasing in $R$ since $Rx_R'<x_R$. At $R=q>1$ the minimum exceeds $1/(1+q)=t^2$; at $R=3/2$ it lies below $(5/11+2/5)/2<4/9$ since $x_{3/2}<5/4$. This proves the unique threshold and the cap assertion.

For sharpness give $xya,xyb,xbc,xcd,yac,ybd,acd,bcd$ weights $x_R,R,R,1,1,1,R,R$ at $R=R_t$. The paths at $x,y$ have orders $a,y,b,c,d$ and $c,a,x,b,d$ and attain the two bounds. The three-edge path at $a$ passes by \eqref{eq:threeedge}; the square at $b$ has second root $(R-1)/[2(R+1)]$ by the determinant of its normalized two-by-two biadjacency, and the fork at $d$ reduces to $1,R,1+R$ with squared root $1/(1+2R)$. At $c$ the tail $y,a,d$ has masses $1,R$. Here $H\succ0$ since $t>R/(1+R)$ and the remaining diagonal $t(R-q)>0$, so at most one direction is negative. The skeleton has root $\le1-1/(2R)<2/3$ by the unit-gap comparison. Facet $xya$ has both roles. Proposition~\ref{prop:wedgeprescription} extends the law to every multiwedge; its seed link retains the lower bound.
\end{proof}

\subsection{Four-label tests in corank two}\label{sec:twoomissions}
Fix four labels $U$ outside a face of residual rank two. Each allowed omission $\{i,j\}\subseteq U$ contributes precisely the opposite edge $U\setminus\{i,j\}$ to the link. This rule relates the forbidden omission graph to the four-label walk (Figure~\ref{fig:quartetshapes}).

\begin{placedfigure}
\imagealt{Three connected four-slot links: a complete bipartite square, a triangle with a pendant edge, and a path of three edges.}{%
\begin{tikzpicture}[x=1cm,y=1cm,font=\small,line width=.7pt]
\draw (0,0)--(1,0)--(1,.65)--(0,.65)--cycle;
\foreach \p in {(0,0),(1,0),(1,.65),(0,.65)}\fill \p circle (1.7pt);
\node[below] at (.5,-.1) {complete multipartite};
\draw (3.4,0)--(4.4,0)--(3.9,.72)--cycle (4.4,0)--(5.15,0);
\foreach \p in {(3.4,0),(4.4,0),(3.9,.72),(5.15,0)}\fill \p circle (1.7pt);
\node[below] at (4.25,-.1) {pendant triangle};
\draw (6.9,0)--(7.55,.5)--(8.2,0)--(8.85,.5);
\foreach \p in {(6.9,0),(7.55,.5),(8.2,0),(8.85,.5)}\fill \p circle (1.7pt);
\node[below] at (7.9,-.1) {three-edge path};
\end{tikzpicture}}
\caption{Connected links on four active slots. The square represents the complete multipartite class. On the path, increasing the middle mass decreases the second eigenvalue by \eqref{eq:threeedge}.}\label{fig:quartetshapes}
\end{placedfigure}
\begin{proposition}\label{prop:twoholes}
Let $G$ be the forbidden omission graph in corank two. The following are equivalent: $\beta(J)<1$, absence of an induced $C_4$ in $G$, and support at $1/2$. Moreover $\beta(J)<1/2$ exactly when $G$ has neither an induced $C_4$ nor an induced $C_5$.
\end{proposition}
\begin{proof}
After unused slots are discarded, a disconnected quartet must consist of two disjoint edges. Their complementary omissions are the same two edges in reverse order, leaving an induced square of forbidden pairs (Figure~\ref{fig:fourforbidden}). Otherwise the connected graph is complete multipartite (unit adjacency nonpositive on zero-sum vectors), a pendant triangle ($T(1/3,1/2)<1/4$ by \eqref{eq:threecell}), or a three-edge path governed by \eqref{eq:threeedge}. Thus unit masses pass $1/2$ on every quartet. In residual rank $k\ge3$ two facets share at least $k-2$ vertices; the overlap bound in Section~\ref{sec:prelim} gives $\lambda_2\le1/(k-1)\le1/2$.

Equality in higher rank can occur only at $k=3$. In that link normalize the facet masses to sum to one, let $q_i=\sum_{F:\,i\in F}w_F$, and put $B_{iF}=\mathbf1_{i\in F}\sqrt{w_F/q_i}$ on active slots. Then $BB^\mathsf T=I+2S$, where $S$ is the normalized adjacency. At $\lambda_2=1/2$ its first two eigenvalues are $3,2$. Its trace is the number of active slots, at most five, so all five slots occur and $B$ has rank two. Row and column rescaling preserves rank. The ordinary triangle incidence columns therefore lie on a line in the hyperplane with coordinate sum three. A nonconstant coordinate distinguishes the columns and takes only the values zero and one. The two distinct triangles cover five slots, so their common slot has a disconnected link, already excluded.

A lightest diagonal in an induced pentagon is a middle path weight, forcing cost $\ge1/2$. Without squares or pentagons a common neighbor of the ends of an induced $abcd$ sees both $b,c$ (seeing one gives a square, neither a pentagon). Hence $m_{ac},m_{bd}>m_{ad}$ for $m_{ij}=|N_G(i)\cap N_G(j)|$. Masses $e^{-\epsilon m_{ij}}$ strengthen every middle edge relative to both outer edges; elsewhere use the strict slack at $\epsilon=0$.
\end{proof}

\begin{placedfigure}
\imagealt{Forbidden cycle 1 2 3 4 gives allowed omissions 13 and 24. The link has two disjoint edges 24 and 13.}{%
\begin{tikzpicture}[x=1cm,y=1cm,font=\small,>=stealth,line width=.7pt]
\draw (0,0)--(1,0)--(1,.7)--(0,.7)--cycle;
\foreach \p/\i/\loc in {(0,.7)/1/left,(1,.7)/2/right,(1,0)/3/right,(0,0)/4/left}
  {\fill \p circle (1.7pt) node[\loc] {$\i$};}
\node[below] at (.5,-.12) {forbidden pairs};
\draw[->] (1.8,.35)--(2.45,.35);
\node[align=center] at (3.8,.35) {$13\mapsto24$\\$24\mapsto13$};
\node[below] at (3.8,-.12) {omission to link edge};
\draw[->] (5.12,.35)--(5.8,.35);
\draw (6.3,.68)--(7.45,.68) (6.3,.02)--(7.45,.02);
\foreach \p/\i/\loc in {(6.3,.68)/2/left,(7.45,.68)/4/right,(6.3,.02)/1/left,(7.45,.02)/3/right}
  {\fill \p circle (1.7pt) node[\loc] {$\i$};}
\node[below] at (6.9,-.12) {retained edges};
\end{tikzpicture}}
\caption{An induced forbidden square. Each of the two link components carries positive stationary mass for every choice of positive facet weights, hence the second eigenvalue is one.}\label{fig:fourforbidden}
\end{placedfigure}

\begin{theorem}\label{thm:bipomissions}
Suppose each facet omits a pair and the allowed omission graph is triangle-free. For $0\le t<1$ a given positive law has full cost at most $t$ exactly when every residual quartet passes. For bipartite omissions it suffices to test the two-by-two subtables $\left(\begin{smallmatrix}a&b\\c&d\end{smallmatrix}\right)$ by $(ad-bc)^2\le t^2(a+b)(c+d)(a+c)(b+d)$.
\end{theorem}
\begin{proof}
Regard the normalized $m\times n$ omission table as the law of $(X,Y)$. In a $2\times2$ table reversing both orders gives the retained graph, hence the stated determinant test (vacuous for a zero marginal). A singleton side gives one-omission overlap and root $\le0$.

Put $r=m-1,s=n-1>0$, $k=r+s$. Off the class-constant modes $1,-1/(k-1)$, the retained sums $\sum_{i\ne X}f_i,\sum_{j\ne Y}g_j$ are centered. Their variances $\operatorname{Var}(f_X),\operatorname{Var}(g_Y)$ are bounded by $V_f=\mathbb E\sum_{i\ne X}f_i^2,V_g=\mathbb E\sum_{j\ne Y}g_j^2$ by one-omission overlap (equality for a single retained label). Thus the within-side adjacency terms are nonpositive. The cross term $2\operatorname{Cov}(f_X,g_Y)\le\rho(V_f+V_g)$ gives quotient $\le\rho/(k-1)$, where $\rho$ is maximal correlation, zero for a constant variable.

Write $a_{ij}=\Pr(X=i,Y=j)$, with row sums $p_i$, column sums $q_j$ and minors $\Delta_{ih,jl}=a_{ij}a_{hl}-a_{il}a_{hj}$. Expanding covariance gives
\[
 \operatorname{Cov}(f(X),g(Y))=\sum_{i<h,\,j<l}\Delta_{ih,jl}(f_i-f_h)(g_j-g_l).
\]
In the quartet bound for $|\Delta_{ih,jl}|$ group the two row factors with $|f_i-f_h|$ and the two column factors with $|g_j-g_l|$. Cauchy--Schwarz and
\[
 \sum_{j<l}(a_{ij}+a_{il})(a_{hj}+a_{hl})
 =p_ip_h+(n-2)\sum_j a_{ij}a_{hj}\le(n-1)p_ip_h
\]
and its column counterpart bound the covariance by $t\sqrt{rs\,\operatorname{Var}(f)\operatorname{Var}(g)}$. Hence $\rho\le\sqrt{rs}\,t\le(k-1)t$.

If all quartets pass $t<1/2$, an induced $2K_2$ disconnects a quartet and an induced $C_5$ violates a middle-edge test by the lightest-diagonal argument of Proposition~\ref{prop:twoholes}. Thus triangle-free omissions have neither obstruction. A shortest odd cycle would be induced and, at length $\ge7$, contain $2K_2$. Thus the graph is bipartite. For $t\ge1/2$ use overlap at $k\ge3$.
\end{proof}

\begin{corollary}\label{cor:omissionclasses}
For a triangle-free allowed omission graph $H$, an induced $2K_2$ precludes support below one. In its absence an induced $C_5$ gives support exactly on $[1/2,1)$ in $[0,1)$, with only constant masses attaining $1/2$. Otherwise $H$ supports every $t>0$ and supports zero exactly when its nonisolated part is complete bipartite. Every law passes at one.
\end{corollary}
\begin{proof}
Proposition~\ref{prop:twoholes} gives the obstructions and the unit bound. With neither obstruction the graph is bipartite and the row neighborhoods are nested (incomparable rows induce $2K_2$). In inclusion order assign row $i$ mass $L^i$ per allowed entry. Full minors vanish; each other positive-marginal table has rows $(a,0),(c,c)$ up to permutation, with $c/a\ge L$. Its squared root $a/[2(a+c)]$ tends uniformly to zero. At zero all minors vanish, forcing rectangular support, attained by unit masses.

With an induced pentagon (indices modulo five), every other nonisolated vertex has cycle neighborhood $\{i-1,i+1\}$ \cite[Theorem~2]{CGTT}. Indeed triangle-freeness allows at most two nonconsecutive neighbors. A vertex seeing only $i$ forms $2K_2$ with $(i+2)(i+3)$; one seeing none does so with any incident edge and a cycle edge missed by its partner. Equal or nonconsecutive types share a neighbor. If vertices $x,y$ of types $i,i+1$ are nonadjacent, the edges $x(i-1),y(i+2)$ induce $2K_2$. Thus the graph is a pentagon blow-up apart from isolates. On every transversal, equality at a lightest middle path edge propagates equal masses around the pentagon. Changing one representative preserves three cycle edges, so the common mass agrees on all transversals and hence on every omission.

\end{proof}

For the straight-line contraction, fix a full link of residual rank at least two and denote the active vertices by $V$. With unnormalized edge masses, the adjacency $A_w$ and degree matrix $D_w$ are linear in $w$.

\begin{proposition}\label{prop:quartetcenter}
Fix $0<t<1$. A positive normalized facet law $a$ is a star center of the set of laws of cost at most $t$ if, in each full link and for every edge $ij$ of its graph,
\[
     (tD_a-A_a)[V\setminus\{i,j\}]\succeq0 .
\]
In particular, on any fixed finite support with all full link graphs connected, this set is star-shaped about the uniform facet law for all $t$ sufficiently close to one.

In corank two, for $6/25\le t<1$, it suffices to apply the displayed test to four-label links. On four active slots it asks that $a_{ij}\le t\sqrt{d_i d_j}$ for each edge $ij$ in a perfect matching, where $d_i=\sum_j a_{ij}$. For $1/\sqrt2\le t<1$ the feasible set in corank two is either empty or star-shaped about the uniform law. The constant $1/\sqrt2$ is sharp.
\end{proposition}
\begin{proof}
Write $Q_b=A_b-tD_b$. First $a$ itself is feasible. Otherwise each sign class of a second eigenfunction contains an edge. Deleting an edge in the opposite class shows that each sign part has nonpositive $Q_a$-form. Their difference also has nonpositive form since the cross adjacency is nonnegative, contradicting $\lambda_2>t$. Now take a feasible $w$. If $b=(1-s)w+sa$, $0\le s\le1$, fails in this link, split a $D_b$-centered eigenfunction with root $\lambda>t$ into $p-q$, its disjoint positive and negative parts. Each sign class contains an edge by the eigen-equation. Deleting an edge in the opposite sign class gives $p^\mathsf TQ_a p,q^\mathsf TQ_a q\le0$. Consequently $g=\alpha p-\gamma q$ has $g^\mathsf TQ_a g\le0$ for $\alpha,\gamma>0$, since $p^\mathsf TA_aq\ge0$. But \eqref{eq:signparts} for the law $b$ gives $g^\mathsf TQ_b g>0$. Choose $\alpha,\gamma$ to center $g$ for $D_w$. Feasibility of $w$ then gives $g^\mathsf TQ_wg\le0$, contradicting $Q_b=(1-s)Q_w+sQ_a$ for every $s\in[0,1]$. For a connected graph each proper principal compression of the normalized adjacency has top root $<1$: a maximizing vector extended by zero cannot span the positive Perron line. The finite maximum gives the assertion near one.

Proposition~\ref{prop:quartetdescent} reduces corank two to quartets in the stated range. Deleting an edge leaves at most two slots, and positivity on a remaining edge $ij$ is exactly $a_{ij}\le t\sqrt{d_i d_j}$. Disconnected links fail below one. In a connected four-slot graph the endpoints of an edge cannot both be leaves, so equal masses give $a_{ij}/\sqrt{d_i d_j}\le1/\sqrt2$.

On a three-edge path, \eqref{eq:threeedge} makes feasibility equivalent to $F=y^2+y(x+z)-cxz\ge0$, $c=t^{-2}-1$. For $t<1/2$ the uniform law fails and a large middle mass succeeds. For $1/2\le t<1/\sqrt2$ we have $c>1$. Take $z=1$, $x$ large and choose the positive root $F=0$, which has $y=cx/(x+1+y)<c$. Along the line adding $u$ to each mass, the derivative at $u=0$ is $(1-c)(x+1)+4y<0$ for large $x$. After normalization, small $u>0$ therefore gives an infeasible point on the segment to the uniform law.

\end{proof}

\section{Deciding support at a prescribed bound}\label{sec:prescribed}

The facet ratios in Theorem~\ref{thm:prescribed} determine the infimum and its attainment. These certificates and the cut estimate in the proof of Theorem~\ref{thm:shellability} give Theorem~\ref{thm:promisegap} (\S\ref{subsec:complexity}).

For incidence tests on matchings and forbidden omissions see Sections~\ref{subsec:structural} and~\ref{sec:forbidden}.

\subsection{A variational test}\label{subsec:decision}
Order the facets by mass $w_1\ge\cdots\ge w_m$ and put $x_i=\sqrt{w_{i+1}/w_i}$. In the link of $\sigma$, let $b(v)$ be the first facet index with $\sigma v\subseteq F_{b(v)}$. Put $H_{vj}=\mathbf1_{\sigma v\subseteq F_j}\prod_{i=b(v)}^{j-1}x_i$, $D=\diag(HH^\mathsf T)$ and $B=(HH^\mathsf T-D)/(k-1)$. Every row contains a one, so the symmetric rank-$k$ walk $D^{-1/2}BD^{-1/2}$ extends continuously to the closed ratio cube with top eigenvalue one.

For a probability vector $\pi_\sigma$ on the vertices of each tested link, take Gram matrices $X_\sigma\succeq0$, $X_\sigma\pi_\sigma=0$, $\sum_\sigma\operatorname{tr}X_\sigma=1$. In each facet sum over tested $\sigma\subsetneq F$, with $I=F\setminus\sigma$:
\[
 D_F=\sum_\sigma\sum_{i\in I}X_{\sigma,ii},\qquad
 N_F=\sum_\sigma\frac{\sum_{i\ne j\in I}X_{\sigma,ij}}{|I|-1},
 \qquad S_F=tD_F-N_F .
\]
\begin{theorem}For connected tested links\label{thm:prescribed}, $\beta(J)$ is the least of finitely many algebraic $t<1$ with the following witnesses on a relatively open $q$-face of a ratio cube. All $\det((z+t)D-B)/(z+t-1)$ have nonnegative coefficients; at most $q+1$ $D_a$-unit eigenvectors $B_a u_a=tD_a u_a$ from possibly repeated links admit convex coefficients satisfying
\begin{equation}\label{eq:criticalstress}
 \sum_a c_a u_a^\mathsf T(\partial_iB_a-t\partial_iD_a)u_a=0
 \qquad(i\text{ free}).
\end{equation}
Positive minimizing ratios characterize attainment and decide support at algebraic bounds. A disconnected tested link forces cost one.

For $0<t<1$ take any tree decomposition per link graph. Support holds iff there are probabilities $\pi_\sigma$ on one bag each and $0<\eta\le1$ with $(1-\eta)\max_F S_F+(\eta/m)\sum_F S_F\ge0$ for every Gram field.
Compatible positive semidefinite bag matrices suffice, as do full matrices of ranks $r_\sigma$ with $\sum_\sigma r_\sigma(r_\sigma+1)/2\le m$. A width-$w$ skeleton decomposition decides support, including singular endpoints, with $O(2^{w+1}(w+1)^2)$ real coordinates per separator. For positive whole-link probabilities, $\beta(J)=\inf_\pi\max_X\min_{D_F>0}N_F/D_F$.
\end{theorem}
\begin{proof}
The positive ratios are dense in each compact cube, and unit weights give cost $<1$ by connectivity. After removing the Perron factor, the determinant has positive leading coefficient and real roots $\lambda_j-t$ ($j\ge2$). Its coefficients are nonnegative exactly when all these roots are nonpositive.

At a minimum $t<1$, every active link has a simple Perron root since its second root is $t$. In a free direction the one-sided cost derivative is the maximum of $u^\mathsf T(B'-tD')u$ over $D$-unit vectors in the active $t$-eigenspaces, by eigenspace compression \cite{Overton}. Strict separation would give descent, so Carath\'eodory gives \eqref{eq:criticalstress}. Conversely the witnesses force cost $t$. Along each smooth arc of witnesses the differentiated eigenpair equations and \eqref{eq:criticalstress} give $t'=0$. There are finitely many choices of faces and links and finitely many smooth path-connected cells of each rational semialgebraic witness set. Their values form a finite algebraic set \cite{BCR,BDLS,Tarski}, with positive ratios detecting attainment.

For $M=tD-A$ of negative index one, connected sets carrying negative directions must touch (meet or have an edge between them). Their subtrees of bags therefore meet pairwise and share a bag by the tree Helly property \cite{SeymourThomas}. Outside that bag $M\succeq0$. For $0<\epsilon<1-t$, the exterior block of $M+\epsilon D$ has nonnegative inverse by the normalized Neumann series. The Schur complement on the bag has negative index one and nonpositive off-diagonals. Choose a nonnegative lowest eigenvector, normalize to total mass one, and extend by zero outside the bag to obtain $\pi_\epsilon$. Completing squares gives $M+\epsilon D\succeq0$ on $\pi_\epsilon^\perp$, also when the bag is the entire link. Pass to a convergent subsequence of the normals and project test vectors onto $\pi_\epsilon^\perp$ to obtain $M\succeq0$ on the limiting hyperplane. Conversely a nonnegative hyperplane bounds the index by one.

For fixed centers $\pi_\sigma$, nonnegativity of every link pencil on $\pi_\sigma^\perp$ is equivalent, by rank-one decomposition, to $\sum w_FS_F\ge0$ for all Gram fields. The bag argument supplies centers for each passing law. For $w_F\ge\eta/m$ compact convex minimax \cite{BDX,Sion} exchanges law and field; all spare mass then goes to a maximizing facet. Compatible bag Grams glue by identifying their separator vectors isometrically in enlarged spaces \cite{GroneCompletion}. Only diagonal entries and cofacial pairs enter the scores. Centering means $\pi_\sigma^\mathsf TX_\sigma\pi_\sigma=0$ on one bag. At a minimizing field, range perturbations preserving trace and the $m-1$ score differences exist in both signs if $\sum r_\sigma(r_\sigma+1)/2>m$. Minimality in both directions forces the common score change to vanish. Continue the perturbation to a rank drop and iterate \cite{Pataki}.

Stationary centers of a passing law yield $\min_{D_F>0}N_F/D_F\le t$ by the weighted sum (trace one; $D_F=0$ implies $N_F=0$). Conversely above the proposed infimum choose positive centers with this minimum $<t$ for every field. Then $\max_F S_F>0$ uniformly by compactness, permitting a positive floor. The minimum of the quotients is upper semicontinuous since positive denominators persist.

Assign each facet once to a containing bag, contributing its pencil to every tested subface. For each live face (including $\varnothing$) split the pencil into forgotten and live blocks $M,C,E$. Range elimination counts $h=n_-(M)$ negatives and leaves
\[
 2z^\mathsf TLx+x^\mathsf TE_0x,\qquad
 L=\operatorname{proj}_{\ker M}C,\quad E_0=E-C^\mathsf TM^\dagger C .
\]
Store $h$, $K=\ker L$ and $Q=E_0|_K$ \cite{FHT}. Each dimension of $K^\perp$ gives a hyperbolic pair regardless of live additions; discard $h+\operatorname{codim}K>1$. A retained proper $K$ has a one-sign normal: $M\succeq0$, singular connected blocks have positive null vectors, and $C\le0$.

Joins add $h$, intersect kernels and add restricted forms by disjointness of forgotten slots. Pad with zeros at introduction. At deletion reconstruct the displayed pencil with any full-row-rank $L$ of kernel $K$ and any extension of $Q$, and eliminate the slot. Row changes reparametrize $z$; extension differences vanish on $K\times K$, hence have form $2(Tx)^\mathsf TLx$ absorbed by shifting $z$. Start from zero and test index $\le1$ at the last slot. These updates are semialgebraic on rank strata, so projection decides feasibility \cite{Tarski}; at most $2^{w+1}$ faces store a form and at most one normal on $w+1$ slots.

\end{proof}

The centering bag can require many slots. Attach a leaf of mass $a=((k-1)t^2+t)/(1-t^2)$ to each vertex of the unit $K_k$. Its contrast quadratic $(k-1+a)z^2+z-a=0$ has positive root $t$, and the nontrivial class-constant root is negative. All $k$ arms require center slots since each principal determinant has sign $t^2(k-1+a)-a=-t$.

For two ratio profiles let $e$ bound the Euclidean distance between corresponding rows of $H$. Normalization on vectors of norm $\ge1$ is nonexpansive by the cosine law. The normalized incidence matrices $U,V$ satisfy $\|U\|,\|V\|\le\sqrt k$, $\|U-V\|\le\sqrt k\,e$ by rowwise Cauchy--Schwarz (column support $\le k$). Comparing $(UU^\mathsf T-I)/(k-1)$ gives cost variation $\le4e$.

Round every ratio upwards to $\{1/N,\ldots,1\}$, taking $0$ to $1/N$. Telescoping changes a product of length $\ell$ by $\le\ell/N$; each row has at most one of each length. For the grid minimum $g_N$ this gives
\auxeq{\label{eq:gridmargin}}{0\le g_N-\beta(J)\le4e,\qquad e=N^{-1}\sqrt{\sum_{\ell<m,\ \ell\ge1}\ell^2}}.
At margin $\epsilon$, integer masses $N^{2(m-j)}\prod_{i<j}(Nx_i)^2$ use $O(m\log(2+m+1/\epsilon))$ bits, giving polynomial rational determinant tests at fixed dimension. Alternatively floor ratios at $\delta=R^{-1/(2(m-1))}$ for $m>1$. A changed product contains a floored factor and remains at most $\delta$, so $e\le\sqrt{m-1}\,\delta$ and $f_J(R)-\beta(J)\le4e$.

Adding an edge can decrease the normalized spectral gap \cite{EldanRaczSchramm}.
\begin{theorem}In\label{thm:weightinterval} a finite pure complex of positive dimension, fixing all but one positive facet mass gives an interval of feasible values at any $t$, possibly empty. A closed positive box has a corner of maximum cost. At $0<t<1$ the feasible weights on $m$ free facets sharing a ridge and fixed total are convex; at most $m$ links witness infeasibility.
\end{theorem}
\begin{proof}
On a rank-$k$ facet $F$, adding mass $z$ adds $zH$ to $tD-A$, where $H=\alpha I-\mathbf1\mathbf1^\mathsf T$, $\alpha=1+t(k-1)$. Disconnected links fail below one. For $W=V\setminus F$, $Q=(tD-A)[W]$ and $K=A[F,W]$, the preceding elimination counts $n_-(Q)+\dim K\ker Q$ negatives. Two rule out feasibility, one leaves an affine semidefinite constraint on $(K\ker Q)^\perp$. Zero requires $Q\succ0$: each singular semidefinite component has a positive null vector and an exit. If $W$ is empty the link is a simplex. For nonempty $W$ and $t<0$, the trace excludes $Q\succ0$.

It remains to show upward feasibility when $Q\succ0$, $0<t<1$. Write $B$ for the passing Schur complement, $d=D\mathbf1$ and $g=Q^{-1}d_W\ge0$ by the Neumann series. With $p=-B\mathbf1=(1-t)(d_F+Kg)>0$, the vector $\mathbf1$ is $B$-negative. Its $B$-orthogonal space $p^\perp$ is nonnegative because $n_-(B)=1$. For each facet $G$ set $j=|G\cap W|$, $l_G=w_G(k-1+\sum_{v\in G\cap W}g_v)$. Then $p_i/(1-t)=\sum_{G:\,i\in G}l_G$ and $\sum_G(\alpha-j)l_G=\alpha(k-1)\sum_G w_G$ by $\mathbf1^\mathsf TQg=(k-1)\sum_Gjw_G$. Hence $\sum_i p_i=(1-t)\sum_G(k-j)l_G>(k-\alpha)\max_i p_i$. Since $\|p\|^2\le\max_i p_i\sum_i p_i$, the squared projection norm of $\mathbf1$ on $p^\perp$ is $k-(\sum_i p_i)^2/\|p\|^2<\alpha$. Thus $H$ is positive there. Intersect the link intervals, pass to $t\downarrow0$ for zero ($t\ge1$ automatic), then interpolate along box coordinates.

A face contained in two free facets $Ru_i$ lies in $R$ and belongs to every free facet. In the link take $f=t$ on the residual ridge and $f=1$ elsewhere. Each free unit adds $(t-1)\alpha$ on the ridge and zero elsewhere to $(tD-A)f$, so the normal $(tD-A)f$ is fixed. Every edge contributes negatively to $f^\mathsf T(tD-A)f$. Thus the index test is an affine semidefinite constraint on the normal's perpendicular. All remaining links give fixed tests or single-variable intervals. Apply Helly in dimension $m-1$.
\end{proof}

For free facets $RI$ with $|I|=h\ge1$ and $I\cap R=\varnothing$, fixing the sums at all $(h-1)$-subsets of $I$ again gives convexity. If $j=|\sigma\setminus R|\le h-2$, summation fixes every degree, hence the test hyperplane $d^\perp$. At $j=h-1$ the surviving facets share a ridge and fixed total; otherwise at most one varies.
\subsection{The complexity of prescribed bounds}\label{subsec:complexity}

\begin{proof}[Proof of Theorem~\ref{thm:promisegap}]
For a yes instance take a minimizing ratio profile in a closed cube. With $N=\lceil16m^2/t\rceil$, rounding by \eqref{eq:gridmargin} increases the cost by at most $4m^{3/2}/N<t/2$. The rounded profile gives positive integer facet masses of $O(m\log N)$ bits each. At fixed dimension there are polynomially many links. For each, compute the coefficients in the determinant test of Theorem~\ref{thm:prescribed} by rational polynomial arithmetic and verify their signs at $t$. The determinants have polynomial degree and coefficient bit length by the determinant expansion bound. No certificate can pass on a no instance.

Reduce pure $d$-shellability \cite{Goaoc} by keeping the $m$ facets. Put $e=\binom m2$ and $t=2^{-3-4e}$. A shelling gives $\beta(J)\le0$ by Theorem~\ref{thm:shellability}. Otherwise a disconnected tested link has cost one. In the locally connected case take $s=1/2$ in the proof of Theorem~\ref{thm:shellability}. Each pair of facets contributes at most one exchange edge, so $p\le e$ and every law costs more than $\tfrac12\,16^{-p}$. Thus $\beta(J)\ge2^{-1-4e}>2t$. The binary denominator of $t$ has $O(m^2)$ bits, and both cases of the reduction meet the promise.

\end{proof}

\subsection{Shellings one above minimum treewidth}
At skeleton treewidth $d$, ridge connectivity characterizes support at $0<t<1$. Root a width-$d$ decomposition at a facet bag. Each later facet first occurs in a distinct bag introducing a vertex, so $m\le n-d$. Ridge traversal gives the reverse inequality and stacks one vertex per facet. Conversely support implies local connectedness, hence ridge connectivity by induction.

\begin{proof}[The treewidth assertion of Theorem~\ref{thm:orders}]
For $1\le j$ below a link's dimension, its induced $(j+1)$-skeleton preserves $H_j$ and the bottom walks there by cofacet summation. A nonzero harmonic $j$-cochain forces some cost $\ge1/(j+1)$ (Section~\ref{sec:prelim}). At $t\le1/d$ only $j=d-1$ in $J$ permits equality. Every nonzero centered localization is then a $1/d$-eigenvector and needs two adjacent slots of each sign. Each active $(d-2)$-face has at least four active slots; hence the active ridge complex has minimum degree $\ge d+2$, impossible at width $d+1$. Connectivity handles $\widetilde H_0$.

Conversely root a decomposition at a facet $F$ and prune redundant leaves. A private leaf vertex $v\notin F$ has its neighbors $W$ in one bag (in a single bag choose any $v\notin F$). If $|W|=d$, remove the ear and append it last; ridge connectivity guarantees its old base. Otherwise $|W|=d+1$, the star facets are $v(W\setminus\{j\})$, $j\in K$, $k=|K|\ge2$. Set $Y=J-v$, $U=W\setminus K$, $s=|U|$. Then $d=s+k-1$, $\lk_Jv=\Delta U*\partial K$.

If $K\notin Y$, replace the star of $v$ by $\Delta W$. The old star and the new simplex meet $Y$ along the same complex $\lk_Jv$. In links of interface faces both attachments add contractible pieces along the same intersection; newly created links are simplices. Purity, link homology and width persist. In an inductive shelling substitute for $W\ne F$ the star facets, first those based on attaching ridges $W\setminus\{j\}$. Their bases cover old intersections and shared radial ridges cover the new ones. Later attachments are unchanged.

If $K\in Y$, $\partial[K]$ bounds in $\lk_Y U$. Indeed for $A\subsetneq U$ adding the star to $\lk_Y A$ cones off a contractible $\Delta(U\setminus A)*\partial K$. Hence for disjoint $A,B\subseteq U$ with $A\cup B\ne U$,
\[
 \widetilde H_j((\lk_Y A)-B)=0\quad(j<d-|A|-|B|)
\]
by induction on $|B|$ using star--deletion on the restored vertex and its link. Move one vertex of $U$ at a time from link to deletion. At each step the intermediate $Z=(\lk_Y A)-B$ has $|A|+|B|=s-1$, so $\widetilde H_{k-1}(Z)=0$ and Mayer--Vietoris injects the moving vertex's link $\widetilde H_{k-2}$ into its deletion $\widetilde H_{k-2}$. The composite injects into $\widetilde H_{k-2}(Y-U)$, where $K$ fills the cycle (also for $U=\varnothing$).

A filling chain through every boundary face $K\setminus\{j\}$ puts $W\setminus\{j\}$ in an old facet, so $Y$ is pure. For $T\subsetneq K$, retain the chain terms containing $T$ and remove $T$ with incidence signs. This fills $\partial[K\setminus T]$ in $\lk_Y(U\cup T)$, the sole below-top class potentially uncovered by deleting the cone. Links missing a vertex of $U$ in the interface have contractible intersection; all others outside it are unchanged. Thus $Y$ meets the induction hypotheses. Shell from $F$, then append star facets along bases and earlier radial ridges. Each step deletes one vertex; facet intersections check the faces, attachments and output in polynomial time. Shellability supplies the homology condition and the laws.
\end{proof}

In dimension two the proof needs only a vertex of degree $\le3$ outside $F$ in every induced subgraph containing the triangle $F$ and another vertex. For a path link $a,b,c$, collapse the cone onto the path. If the link of $b$ in the deletion disconnects, Mayer--Vietoris and $H^1(Y)=0$ separate $Y$ at $b$; shell its pieces with $vab,vbc$ between them. Otherwise append both. Conversely, the active edges contain a triangle and have minimum degree four. In dimension $d$ discard each ridge $\sigma u$, $|\sigma|=d-1$, whenever $u$ belongs to no pair of disjoint surviving link edges. At cost $\le1/d$ every harmonic representative vanishes on discarded ridges. The surviving corners have minimum degree $d+2$, so degeneracy $\le d+1$ forces $H^{d-1}(J;\mathbb R)=0$.

For a connected width-three skeleton with $n$ vertices and $e$ edges, complete it to a $3$-tree. Represent the initial triangle by an edge and each stacking by a parallel three-edge path indexed by its triangles. Keep all $2n-4$ vertices and only actual facet edges. Oriented path dependencies equal triangle dependencies; with $c$ components this gives $\dim H^1=e-3n+5+c$. For a $3$-tree, $c=1$ suffices for connected links.

For the three width-three disk and annulus constructions, short-segment and extension estimates at the proposed open endpoints $1/2$ and $1/\sqrt3$ remain open.

\section{Support on structured complexes}\label{subsec:structural}

For matchings, homology and explicit weights can give the same threshold. More generally, local laws on shared facets must agree after rescaling. We determine when laws separate or extend, and when vertex and facet counts decide feasibility for tree links.

\subsection{Matching complexes}

\begin{proposition}
Let $J_r$\label{thm:matchsupport} consist of matchings of size $\le r$, $r\ge2$. On a complete $s$-partite $s$-uniform hypergraph ($s\ge2$) with smallest parts $r+a,r+b$, $0\le a\le b$, put $Q=a+b+2$, $D=(a+1)(b+1)$. On $K_{2r+c}$ put $Q=c+2$, $D=\binom{c+2}{2}$, $c\ge0$. At fixed excess sizes $\beta(J_r)$ is nondecreasing and first positive at $r=Q$. The support is $(0,\infty)$ for $r<Q$ and $[1/D,\infty)$ for $r>D$, with unit weights at $1/D$. At $r>D>1$ attaching a fresh simplex to each ridge removes the endpoint.

On an $m$-by-$n$ board with $m,n>r$, restrict the minimization to laws for which the stationary row and column are independent in every rank-two link. The minimum in this class is $1/D$, and only constant facet weights attain it, up to scale. On a full $m$-by-$(m+1)$ board, $m\ge4$, only constant weights attain $1/2$.

At full graph rank the thresholds are $1$ for even $N\ge4$, $0$ for $N=5$, and $1/3$ for odd $N\ge7$, attained except at zero. In the last case one ridge attachment removes the endpoint. For maximum ridge ratio $R$ and uniform law $\nu$, $\delta=\Lambda(w)-1/3\asymp\min(1,\log R)$ and $\|w-\nu\|_{\rm TV}\le C\sqrt N\,\delta$, sharply in $\sqrt N$ even for small $\delta$.
\end{proposition}
\begin{proof}

Links preserve excess and decrease rank. At residual rank $k$ the unit board walk is a product of complete-graph walks, so its second root is $[(k+a-1)(k+b-1)]^{-1}$. On $v=2k+c$ points the disjoint-pair adjacency is $\mathbf1\mathbf1^\mathsf T+I-B^\mathsf TB$ for point-pair incidence $B$. Since $BB^\mathsf T=(v-2)I+\mathbf1\mathbf1^\mathsf T$, its nonconstant roots are $1,-(v-3)$, normalized by $\binom{v-2}2$. Both costs peak at $k=2$, giving $1/D$, including $D=1$.

For $r<Q$ the shellable skeleton bounds $\min(r+a-1,\lfloor(2r+a+b-2)/3\rfloor)$ and $\lfloor(2r+c-2)/3\rfloor$ are $\ge r-1$ \cite[Theorem~1.2]{Athanasiadis}; see \cite{ZieglerChess,BLVZ}. Lower skeleta shell and Theorem~\ref{thm:shellability} applies. Zero fails by nonaugmentation of $11$ against $12,21$ (copy coordinate two in further parts), or $12$ against $13,24$ \cite[Corollary~5.9]{Vinzant}.

The two-part board is a retract by projection and injections copying its second coordinate. At $r=Q$ its two sizes sum to $3Q-2$, also the graph order. The nonzero integral reduced homology in degree $Q-2=\lfloor(3Q-4)/3\rfloor$ (below the first board size minus one) survives the $(Q-1)$-skeleton \cite{ShareshianWachs}. Thus $\beta(J_Q)>0$ by nonshellability, with disconnection at $Q=2$.

For $r>D>1$ freeze $r-D-1$ pairs. In this $D$-dimensional link $\widetilde H_{D-1}(-;\mathbb R)\ne0$: the board sizes satisfy $(m-D)(n-D)=D$ \cite[Theorem~1.2]{FriedmanHanlon}, and on $v=(c+2)^2$ points the square partition of diagonal $v-2D=c+2$ occurs \cite{Bouc}. The $D$-skeleton preserves the group, so \eqref{eq:weightedgarland} gives $1/D$. Attaching at every ridge gives every ridge of this link a private simplex; Proposition~\ref{prop:localhomology}'s ridge-attachment argument excludes equality. At vanishing equal new masses \eqref{eq:weightlayers} recovers the unit upper bound (zero tip blocks, simplex links at tips).

\smallskip
\noindent\emph{Two-dimensional board equality.}

Write $s=m-r+2$, $h=n-r+2$, $D=(s-1)(h-1)$ and $\pi_{ij}=p_iq_j$. The centered tests $f_{ab}(i,j)=(\mathbf1_{i=a}/p_a-1)(\mathbf1_{j=b}/q_b-1)$ have Gram kernel, summing with weights $p_aq_b$,
\[
 (\mathbf1_{i=k}/p_i-1)(\mathbf1_{j=l}/q_j-1).
\]
This equals one on edges and has stationary mean $D$ on the diagonal. Each test has mean zero by the assumed independence. Summing its Rayleigh inequality over $a,b$ gives $1\le D\lambda_2$. Since all $p_aq_b$ are positive, equality forces $Pf_{ab}=f_{ab}/D$ for every $a,b$. Evaluation at $(a,b)$ gives $(1/p_a-1)(1/q_b-1)=D$, forcing uniform marginals. From $(i,j)$ the equations with $a=i$ or $b=j$ now give uniform next-column or next-row marginals on the remaining slots. With neither equality the same expansion determines each joint transition as $1/D$. Hence every bottom link has constant edge masses. Ridge exchanges propagate equality: replace unwanted rows and columns by missing ones, then swap column assignments by three exchanges using a spare column.

On the full $m$-by-$(m+1)$ board encode a matching by a permutation $\pi$ with position zero for the spare column. Freezing all but three rows leaves the $3$-by-$4$ torus: vertex links are six-cycles, face numbers $12,36,24$, star swaps $(0,i)$ connect facets, and row order times $\operatorname{sgn}\pi$ orients them. The strip rigidity used for the torus in \cite{ZhangGaps} takes the following form on this board: at cost $\le1/2$ the weights are constant on parallel strips. The torus has two independent harmonic one-cochains. By \eqref{eq:weightedgarland} each restricts at each vertex to a link eigenfunction at $1/2$, unless the restriction is zero. A zero restriction forces the cochain to vanish: closedness makes every edge of the vertex star zero. At a neighbor two consecutive zero entries in the cyclic link force all its entries to vanish by the eigenvector recurrence and positivity. Propagating along edges proves injectivity at each vertex. Thus the $1/2$-eigenspace of every six-cycle has dimension two.

Give the triangles unit equilateral sides. The six triangles at each vertex develop without a cone angle, so the universal cover is the triangular lattice. Its orientation-preserving deck motions are translations, since a nontranslation rotation fixes a point. In lattice coordinates with edge directions $(1,0),(0,1),(1,-1)$ write $U_{ij},V_{ij}$ for the lower-left and upper-right faces of the unit cell. At $(i,j)$ the cyclic weights are $(t_0,\ldots,t_5)=(U_{ij},V_{i-1,j},U_{i-1,j},V_{i-1,j-1},U_{i,j-1},V_{i,j-1})$. Put $W=\sum t_k$, $d_k=t_{k-1}+t_k$. For the even-to-odd block $B$ of the symmetric normalized adjacency, both Gram matrices have eigenvalues $1,1/4,1/4$ and unit Perron vector $u_k=\sqrt{d_k/W}$ on the corresponding parity, hence equal $(I+3uu^\mathsf T)/4$. Comparing entries at distance two gives $4Wt_kt_{k+1}=3d_kd_{k+1}d_{k+2}$ and consequently $t_kt_{k+3}=t_{k-1}t_{k+2}$. Thus $x=t_0/t_1=t_4/t_3$, $z=t_2/t_3=t_0/t_5$, $y=t_2/t_1=t_4/t_5$ depend on $i,j,i+j$ respectively. The two perfect matchings give $|\det B|=(1+xyz)/[(1+x)(1+y)(1+z)]=1/4$.

Transform the three ratios by $a\mapsto(a-1)/(a+1)$ to get $p_is_j+(p_i+s_j)v_{i+j}=0$. Any two nonzero entries force the third. On a finite square cover write $I,J,D$ for their supports. If two are nonempty, $i+J=D=I+j$ for $i\in I,j\in J$. Averaging the reciprocal equation $1/p_i+1/s_j+1/v_{i+j}=0$ over $J$ makes $p_i$ constant on $I$, and cyclically for the others. Their support sizes agree, as do the means of all three log ratios (each averages $\log U-\log V$), so the three constants coincide, a contradiction. The remaining possibilities are $(U,V)=(a_i,a_i),(a_j,a_j),(a_{i+j},a_{i+j+1})$. In each remaining case the masses are constant along strips in one lattice direction. On the board these strips can be read without lattice coordinates. Opposite neighbors have the same column in each six-cycle, so a straight cycle alternates two columns through all three rows; the other parallel cycle uses the complementary pair. Give the two column pairs signs $\epsilon_j$. A ridge swap crosses between the two strips exactly when its retained ridge lies on one cycle, i.e., the exchanged columns have the same sign. Hence the slice weights have form $a+b\operatorname{sgn}(\pi)\epsilon_{\pi(0)}$.

With spare $j$ fixed, occupied three-cycles preserve weights and generate the alternating group. Globally the weight is therefore $A_j+B_j\operatorname{sgn}\pi$. Each four-column slice contains both parities for every spare: its four $A_j$ agree and its four $B_j$ sum to zero. There are at least five columns, so subtracting overlapping four-set sums makes all $B_j$ equal and hence zero. Unit weights attain $1/2$ by the preceding spectrum.

\smallskip
\noindent\emph{Odd graph matchings and a single attachment.}

Four remaining points disconnect; on five the Petersen graph shells but fails augmentation. Freeze down to seven points. The Conway--Smith antipodal triple cover of $KG(7,2)$ has Petersen neighborhoods and array $\{10,6,4,1;1,2,6,10\}$ \cite{HallPetersen,JKT}; the bijection on neighborhood edges lifts triangles. The recurrence $5u_i=c_i u_{i-1}+(10-b_i-c_i)u_i+b_i u_{i+1}$ gives $(1,1/2,0,-1/4,-1/2)$. Its distance matrix $U_{xy}=u_{\operatorname{dist}(x,y)}$ satisfies $AU=5U$. Being a polynomial in adjacency by the intersection recurrence, $U$ is a positive multiple (positive trace) of the spectral projector at five. Its unit Gram field $f$ sums to zero on each fiber since $3+6u_4=0$.

Neighbor fibers are matched, making fiber-centered functions invariant under the lifted walk and excluding Perron by connectivity. Descent in Theorem~\ref{thm:fieldmenu} bounds their quotients by $t/(1-t)$ for link cost $t<1$. The field has quotient $1/2$, giving the sharp unit bound $t\ge1/3$.

At a normalized limiting law of cost tending to $1/3$ the pencil $D/2-A$ remains nonnegative on that space. Its summed field tests vanish, hence $Af=Df/2$ there by invariance. Equality in descent ($1/2=1/3+(2/3)/4$) gives $P_v y=y/3$ on positive slots for $y_u=f_u-f_v/2$. The local Gram entries are $3/4,1/4,-1/4$ on equal, neighboring and nonneighboring slots. Pair the row at an active $u$ with $y_x$ for any original neighbor $x$. Its other two neighbors miss $x$, giving $P_v(u,x)-1/4=1/12$. Thus all three triangles on each active ridge have equal positive mass. Swapping unmatched and matched points connects the ridge graph, so the only limit is uniform. Freezing $r-3$ common pairs compares any neighboring facets in such a seven-point link.

For one pendant attachment take $(f_u+f_v)/\sqrt3$ at its tip. The tip has inner product $\sqrt3/2$ with each endpoint. The old triangles have mean edge inner product $1/2$, while the attached triangle has mean $(1/2+\sqrt3)/3>1/2$. Summing the coordinate Rayleigh tests of this fiber-centered field thus gives a quotient above $1/2$ for some coordinate. Descent excludes link cost $\le1/3$. A higher-rank ridge attachment contains that seven-point link, and vanishing pendant mass recovers the infimum.

\smallskip
\noindent\emph{Stability.}
Write the 15 masses in a Petersen link as $1+z_{ij}$, $\sum_{ij}z_{ij}=0$ over edges, and let $Z=(z_{ij})$, $d=Z{\bf1}$, $B=3Z-\diag d$. For ordinary adjacency $A$, the identity $A^2=2I-A+J$ makes $T=4I+2A-J$ six times the projector onto the eigenvalue-one space. Edge transitivity gives $\operatorname{tr}(TBT)=0$. To prove injectivity of $z\mapsto TBT$, partition the vertices into $i$, the neighbors $X$ of $i$, and the rest $Y$. Row $i$ of $T$ takes values $3,1,-1$ on these classes. The increment sums on $iX,XY,YY$ are $d_i,(Ad)_i-d_i,-(Ad)_i$. Thus $(TBT)_{ii}=16d_i-12(Ad)_i$. Vanishing would give $Ad=4d/3$, forcing $d=0$ because the eigenvalues of $A$ are algebraic integers. On an edge $ij$, $(AZ+ZA)_{ij}=0$ and $(AZA)_{ij}=d_i+d_j-z_{ij}=-z_{ij}$ since all three-step walks there backtrack. Expanding $TBT$ now gives $(TBT)_{ij}=36z_{ij}$.

Tracelessness, injectivity and compactness give a unit $h$ in the projected space with $h^\top B h\ge c\|z\|$. Subtracting $d^\top h/30$ centers it at the perturbed degrees and costs $O(\|z\|^2)$ in the Rayleigh numerator for $A+Z-(3I+\diag d)/3$, since $(A-I)h=0$. Its degree norm is bounded. Seven-point compactness then gives $\lambda_2\ge1/3+c'\|z\|$ in each such bottom link near equality. Hence adjacent masses differ by ratio $1+O(\delta)$ for small $\delta=\Lambda-1/3$, uniformly in $N$.

Conversely, if $R$ is the maximum ridge ratio, a transposition takes at most three ridge moves: for matched $ab,cd$ and spare $x$ change $ab$ to $xb$, $cd$ to $ad$, then $xb$ to $cb$. Two candidate transitions in a fixed link row correspond by at most two transpositions fixing its face and starting slot. Bijection of completions compares all row entries with their uniform values within $R^{\pm6}$. The same holds for the symmetric entries $\sqrt{P_{ij}P_{ji}}$; testing on coordinatewise absolute values bounds the perturbation norm by $R^6-1$. With $\delta\le2$ and the preceding lower estimate this gives $\delta\asymp\min(1,\log R)$.

Lift $g=\sqrt{w/\nu}$ to permutations with the final symbol unmatched. For small $\delta$ each star swap changes $g$ by $O(\delta)g$, so $\nu g^2=1$ gives energy $O(\delta^2)$. The normalized star gap is $1/(N-1)$ \cite{CLR}: the commuting class sums $C_k=\sum_{i<j\le k}(ij)$ have integer eigenvalues (on each invariant eigenspace traces of involutions are integral, so the eigenvalue is a rational algebraic integer). Their difference has simple top $N-1$ by connectivity and eigenvalue $N-2$ by following a symbol with opposite scores on two leaves. Hence $\|w-\nu\|_{\rm TV}\le\sqrt{\operatorname{Var}_\nu g}\le C\sqrt N\,\delta$ by Cauchy--Schwarz and Poincar\'e (use one for large $\delta$).

For sharpness sum independent fair edge signs over a facet, obtaining $H$. The centered sum $X=H-\nu H$ has sign variance $v=(N-1)(1-1/N)/2$ at every facet by uniform inclusion probability $1/N$, and fourth moment $\le3v^2$. H\"older and averaging give signs with $\nu|X|\ge\sqrt{v/3}$. Tilting by $e^{\eta H}$ gives $\delta=O(|\eta|)$ since $\log R\le2|\eta|$, whereas the right derivative of total variation at zero is $\nu|X|/2$.

\end{proof}

\paragraph{A four-rook obstruction}
On a bottom board link with maximum degree $D$, suppose the weights of the two diagonals of each rectangle differ by a factor at most $K$. A heaviest edge of weight $W$ and the opposite diagonal form an induced matching with normalized entries $\ge W/(KDW)$. Interlacing gives cost $\ge1/(DK)$. For four rooks on the five-by-five board the cost is at least $(1-Q^{-1})/(8Q^{14})$, $Q=15/14$. We also have, for any reversible walk changing both coordinates on an $s\times h$ board with positive stationary cell masses and $s\ge h\ge3$,
\begin{equation}\label{eq:twocolor}
 (s-1)(h-1)\lambda_2(P)\ge1-3\epsilon,\qquad
 \epsilon=\max_{v\in R_i,\,k\ne i}\big|(s-1)P(v,R_k)-1\big|.
\end{equation}
\begin{proof}
In any $h$ rows the stationary conditional probabilities of some column sum to at least one. Take its two largest probabilities $x,y$ in rows of masses $a,b$. Then $x\ge1/h$, $y\ge(1-x)/(h-1)$. The column indicator centered separately on these rows gives orthogonal mean-zero tests $f,g$, extended by zero off their respective rows. Both diagonal forms vanish. The joint flow between the two chosen cells is zero; the flows from them into the opposite row are at least $ax(1-\epsilon)/(s-1)$ and $by(1-\epsilon)/(s-1)$. Total crossing flow is at most $(1+\epsilon)\min(a,b)/(s-1)$. Expanding the centered indicators gives, for $\epsilon<1/3$,
\[
 -(s-1)\langle f,Pg\rangle
 \ge xy[(1-\epsilon)(a+b)-(1+\epsilon)\min(a,b)]
 \ge xy(1-3\epsilon)\sqrt{ab}.
\]
Divide by $\|f\|\|g\|=\sqrt{abx(1-x)y(1-y)}$ and use
$xy/[(1-x)(1-y)]\ge x/(h-2+x)\ge(h-1)^{-2}$. The larger root of the two-test compression gives \eqref{eq:twocolor}; if $\epsilon\ge1/3$ one test already gives $\lambda_2\ge0$.

Set $R=Q^{14}<3$, $c=(1-Q^{-1})/(8R)$, $\gamma=1/(4QR)$; then $Rc=1/120$, $c<\gamma^2$. Suppose cost $<c$. In each of the $2\binom52^2=200$ bottom three-by-three boards, a square is the four other cells in some center's row and column: adjacent cells have one common neighbor, and two cells in one row have both common neighbors in the missing column. At most one square can have all entries $\ge\gamma$. For distinct centers $00,01$ or $00,11$ take edges $(01,10),(00,11)$ or $(01,20),(10,21)$, respectively. Their triangular biadjacency has norm $\le1$ and determinant magnitude $\ge\gamma^2$ if both squares qualify, contradicting interlacing.

The square perturbation of Theorem~\ref{thm:orders}, assigning each board cell an independent exponent from $\{0,\ldots,14\}$ with base $Q$, increases the cost by at most a factor $R$ and preserves opposite-product ratios. For each qualifying square of ratio $<Q$ the two independent label differences give probability $\le15^{-2}$ of opposite leaders including ties. Since $200<15^2$, one labeling avoids every opposite-leader event. By Proposition~\ref{thm:matchsupport} ($a=b=1,r=4$) and Theorem~\ref{thm:fieldmenu} some bottom prefix disconnects. In each of two components choose a heaviest edge of mass $w$ and scale both endpoints by $w^{-1/2}$. The marked entries become one, cross entries $\le1$, degrees $\le4$. Three cross edges would give two common neighbors to adjacent cells.

Without a cross matching the quartet has determinant one, trace zero and norm $\le3$, so two roots are positive and the smaller is $\ge1/27$, giving normalized cost $\ge1/108>Rc$. Otherwise its biadjacency has norm $\le2$. Cross product $\le1/Q$ gives smaller singular value $\ge(1-Q^{-1})/2$ and cost $\ge Rc$. For cross product $>1/Q$, the pre-scaling weights have peaks $A,C$ and crossings $B,D\le\min(A,C)$ with $BD>AC/Q$. Thus all four are within factor $Q$ of the incident peaks. Undoing the perturbation gives normalized entries $\ge1/(4QR)=\gamma$, yet this qualifying square has ratio $<Q$ and opposite leaders, a contradiction.

\end{proof}

\subsection{Color classes and forest complements}

\begin{theorem}
For $r=d+1$\label{thm:colorinterval} vertex classes of sizes $n_i\ge2$, $d\ge2$, take as facets all $r$-sets missing a class. The support is $[1/d,\infty)$. Attaching a $d$-simplex with a private tip at each ridge in the boundary of one transversal simplex removes the endpoint, as does attaching one at every ridge.
\end{theorem}

\begin{proposition}
Give each edge of a nonempty finite simple graph $G$\label{thm:graphtemplate} without isolates one of $d-1$ colors or no color ($d\ge2$). Arbitrarily large pure $d$-complexes have as support in $(0,1)$ precisely the $t$ admitting positive edge weights with $\lambda_2(P_G)\le t$ and incident share $<t^2$ for each color at every vertex. For $\sqrt3/2\le t<1$, this means $G$ is connected and each vertex meets an uncolored edge or two different colors. The cutoff is sharp with two colors. With one color the same criterion holds for $t>1/\sqrt2$. For $k\ge2$, $1\le c<d$, the interval $(\tau,\infty)$ occurs, $\tau+kc\tau^2/(k-1)=1$, $\tau>0$.
\end{proposition}
\begin{proof}
Take $p>|V(G)|=h$ prime. Index the $p^2$ lines $(j,aj+b)$ in $[h]\times\mathbb F_p$ by $S=\mathbb Z/p^2\mathbb Z$. For each $(d-1)$-set $\sigma\subseteq S$ put $G$ on the line indexed by $\sum_{i\in\sigma}i$, using $\sigma$ as color labels. Forbid $\sigma$ and $(\sigma\setminus\{i\})uv$ when $uv$ has color $i$ there. Centers sharing $d-2$ elements have distinct lines meeting at most once, so each second-kind forbidden set lies in a unique added facet $\sigma uv$. Take all these edge facets and the core of allowed $(d+1)$-sets, with $d+1$ extra anchors. Every allowed smaller set extends by anchors. Shell the core by increasing nonanchor count, grouping equal nonanchor sets and sorting anchors lexicographically. Replacing a nonshared nonanchor by a spare anchor covers earlier intergroup intersections; lexicographic exchanges cover intragroup intersections.

Use core cost $<t$ and exterior masses $\epsilon b_{uv}$. Center links reproduce $G$. In an old bottom link new ridges are hubs $\sigma u$ and leaves $(\sigma\setminus\{i\})uv$, at most one private leaf per edge facet. At $(\sigma\setminus\{i\})u$ the new block consists of disjoint stars and isolates; the entries at hub $i$ are $\sqrt{b_{uv}/\sum_z b_{uz}}$, giving squared radius the color share. Rank-three new slots are mutually nonadjacent centers; higher ranks gain none. Equation~\eqref{eq:weightlayers} gives sufficiency.

For necessity note a general strict interlacing test. Two disjoint nonadjacent connected principal blocks of radii $\ge t$, each with an outside neighbor missing the other block, force $\lambda_2>t$. Extend their unit Perron vectors by $\delta$ on the respective (distinct) neighbors: the $S-tI$ compression has diagonal entries $\ge c\delta-O(\delta^2)$ and mixed entry $O(\delta^2)$. Now if every copy has a share $\ge t^2$, mark one offending corner. Since $\binom{p^2}{d-1}>\binom{p^2}{d-2}hp$ for large $p$, two marks share a corner. Share one disconnects the link; otherwise the two nonadjacent stars have private exits on lines meeting only at $u$. The test contradicts feasibility, and arbitrarily large primes suffice.

Write $p_0=t^2>1/2$, $q=(1-p_0)/p_0$. Start at a root along an uncolored edge or along two differently colored edges with equal weights. Continue indefinitely with no successive equal colors (uncolored edges impose no restriction). Until every edge is visited, start another such walk on an unvisited edge at a visited vertex. Connectivity permits this finite list. Give traversal $j\ge0$ mass $q^j$. Arrival--departure pairs assign at most $p_0$ to one color, as do the initial root departures together.

For $f$ vanishing at a walk's start, $y_j=q^{(j-1)/2}f(x_j)$ for $j\ge1$ gives quotient $2\sqrt q\sum y_jy_{j+1}/[(1+q)\sum y_j^2]<2\sqrt{p_0(1-p_0)}$: $2\sum y_j(y_j-y_{j+1})=y_1^2+\sum(y_j-y_{j+1})^2>0$ on a nonzero test. Kill at the root initially, at all previously visited vertices thereafter. Each nonempty killed space is finite-dimensional, so its maximum is strict. Increasing $q$ slightly preserves this finite collection of inequalities by continuity of the sums and makes the color caps strict. Interlace at the root for the initial walks and give later walks successively smaller scales in \eqref{eq:weightlayers}; unmatched later starts lie at old slots with slack. This works for $2\sqrt{p_0(1-p_0)}\le t$, equivalently $t\ge\sqrt3/2$. Conversely disconnection costs one and a monochromatic vertex has share one.

On an alternating $(4L+4)$-cycle strict caps require $p_0>1/2$. On two nonadjacent radius-$L$ intervals compare the killed radial walk of outward probability $p_0$ (one at zero). Its Perron vector decreases by $f_1=\rho f_0<f_0$ and $p_0 f_{j+1}=\rho f_j-(1-p_0)f_{j-1}<p_0f_j$. Actual outward probabilities $\le p_0$ therefore give both lifted tests quotient $\ge\rho$. Deleting zero leaves the constant-off-diagonal path, so $\lambda_2\ge2\sqrt{p_0(1-p_0)}\cos(\pi/(L+1))>t$ for large $L$ if $t<\sqrt3/2$.

With one color contract the uncolored components, each nontrivial, and root a quotient spanning tree. Grow the root component from an edge by successively lighter tree edges. Enter each child at $x$ by pairing the colored edge with an uncolored $xy$ at incoming share $p'\in(1-t^2,t^2)$. Grow that component similarly and add unused edges last. In \eqref{eq:weightlayers} the root block is an edge and later blocks are zero or a pair of radius $\sqrt{1-p'}<t$. Limiting colored shares are zero or $p'<t^2$.

Finally take $k$ equal uncolored cliques of order $\ge2$ divisible by $c$, coloring cross edges by endpoint-index sum modulo $c$. The lightest clique has stationary mass $\alpha\le1/k$ and escape probability $<ct^2$. Its indicator gives $\lambda_2>1-ct^2/(1-\alpha)\ge1-kct^2/(k-1)$, requiring $t>\tau$. Conversely assign shares $1-c\tau^2,c\tau^2$ uniformly to internal and external neighbors. Clique constants have nontrivial root $\tau$, contrasts negative root, and each color share $\tau^2$.

\end{proof}

\begin{proposition}
Let $X$\label{thm:forestcore} be locally connected and pure of dimension two, with complementary induced subcomplexes a connected nonempty pure triangle core $Y$ and a forest. Relative shellability over $Y$ \cite{SW} is equivalent to $H^1(X,Y;\mathbb R)=0$. If $Y$ shells, support at $0<t<1/2$, shellability of $X$ and $H^1(X;\mathbb R)=0$ are equivalent, sharply in $t$. Vanishing exterior masses extend any core law of cost $s$ with limiting cost $\le\max(s,1/\sqrt2)$. Arbitrarily large examples with shellable core and complementary matching support exactly $(\tau_m,\infty)$ for every integer $m\ge2$, where $\tau_m=[2\cos(\pi/(m+2))]^{-1}$, $\tau_\infty=1/2$.
\end{proposition}
\begin{proof}
Call $Y$ old and its complementary forest $T$. Above $x\in T$ put one node per old-neighbor component of $\lk(x)$, including isolates. Each $xya$ with $xy\in T$ joins the nodes over $x,y$ containing $a$ in a graph $G$. Subtract a coboundary to make a relative cocycle zero on $T$. Its old-to-new values are then precisely constants on components of $G$, modulo one constant per tree. Thus $\dim H^1(X,Y)=c(G)-c(T)$.

Call $xab$ with $a,b$ old a cap. Each component reaches a cap by following an old neighbor's connected link to its first old vertex. Start a tree at a cap. Grow a reached node across its caps along old bases, then cross $xya$ into a neighboring node. This attaches along $xa$ and, if $y$ was reached, along $xy$ already in the reached subtree. All attachments are unions of ridges, giving a relative shelling when $c(G)=c(T)$. Conversely connected attachments create no relative $H^1$. Since $Y$ is connected, $H^1(X,Y)\hookrightarrow H^1(X)$; \eqref{eq:weightedgarland} kills the latter below $1/2$. Concatenate shellings and use Theorem~\ref{thm:shellability}. The five cyclic triples modulo five with one triangle as core collapse along length-two edges to a circle. Unit vertex links are three-edge paths and the skeleton roots $(2z^2+2z-1)/3$, $z=\cos(2\pi j/5)$, $1\le j<5$, are below $1/2$. This gives sharpness.

For extension, components over a tree can be added along shared projected edges: contraction in $\lk(x)$ connects its old-neighbor nodes via tree neighbors $y$, consecutive nodes then sharing $xy$. For a new component take a triangle at such an edge with old vertex $z$ and follow $\lk(z)$ through the forest toward a cap. Start at the last edge $x_0x_1$ with both ends reached. The subsequent $x_2,\ldots,x_l$ are fresh by the subtree property; radial slots $x_jz$ and the cap side $x_l a$ are new. Add $x_{j-1}x_jz$ in order and then $x_lza$, as one light batch of masses $1,1,A,A^2,\ldots$. At $z$ the new path entries are $1/\sqrt2,O(A^{-1/2}),\ldots$; at $x_1$ the sole new edge has entry $1/\sqrt2$ (to $a$ for $l=1$). Other reached vertices gain at most one slot, fresh links are stars, and new skeleton row sums are $\le1/2$ since every batch facet contains $z$. Finish by ordinary shelling steps, which add singletons to old links or start a one-edge link and add at most one skeleton vertex. Equation~\eqref{eq:weightlayers}, first taking $A$ large then successive scales small, gives the claimed limit.

Fix finite $m\ge2$, $q=1+\lfloor m/2\rfloor$, $k=q+2$, and a prime $p>k$. Take one fresh pair $x_i,y_i$ per slope $0\le i<k$. On each of the $p$ lines $z_h=(h,j+ih)$, $0\le h<q$, draw an alternating path of $m$ steps on radial edges starting at $x_i z_0$. Blue switches endpoints at the same $z_h$; red advances to $z_{h+1}$ at the same endpoint. Each step supplies a triangle. Cone a connected graph on the $qp$ grid points containing all red bases to form the induced shellable core. Different lines meet at most once; different intercepts of one slope are disjoint. Links are connected: at a fresh endpoint each cap meets the opposite hub through a blue triangle, and at an old point every blue pair reaches the core through an adjacent cap.

Shell one line per pair from a cap, then insert each remaining line at a smaller scale. The path in Figure~\ref{fig:radialwalk} has one slot per radial edge. For $a_j=\sin((j+1)\pi/(m+2))$, $0\le j\le m$, weight step $j$ by $a_{j-1}a_j$, $1\le j\le m$. Set $a_{-1}=a_{m+1}=0$. The degree of slot $j$ is $a_j(a_{j-1}+a_{j+1})=2\cos(\pi/(m+2))a_j^2$, so every normalized path entry equals $\tau_m$. New slots induce a red matching at a pair endpoint, a blue pair or isolate at a grid point, and none in the skeleton. Thus limiting cost is $\le\tau_m$.

\begin{placedfigure}
\imagealt{Five radial edge slots on a four-step path alternate between switching hubs and advancing grid points.}{%
\begin{tikzpicture}[x=1cm,y=1cm,font=\small,line width=.7pt]
\foreach \j/\name in {0/{xz_0},1/{yz_0},2/{yz_1},3/{xz_1},4/{xz_2}}{
 \coordinate (s\j) at (2.05*\j,0); \fill (s\j) circle (1.7pt) node[below=2pt] {$\name$};}
\draw (s0)--node[above]{switch} (s1) (s2)--node[above]{switch} (s3);
\draw[dashed] (s1)--node[above]{advance} (s2) (s3)--node[above]{advance} (s4);
\end{tikzpicture}}
\caption{One line in the forest-complement construction, with $m=4$ and hubs $x,y$. Each slot represents an edge of the complex and each step a triangle. A switch changes hubs at one grid point; an advance follows the line at one hub.}\label{fig:radialwalk}
\end{placedfigure}

At arbitrary weights the normalized path still has Perron root one. Comparing with $\tau_m$ times ordinary path adjacency shows each line has a red entry $>\tau_m$ or a blue entry $\ge\tau_m$. Deleting the opposite hub at a fresh endpoint leaves a red matching, permitting at most one strict excess. At a grid point extend each blue pair by a cap neighbor on its line, strictly increasing its radius. The extended triples have no cross couplings (lines meet only there; no grid-only core triangle). Interlacing permits at most one blue entry $\ge\tau_m$ per point. This would assign $kp$ lines to $2k+qp<kp$ slots for $p>k$, excluding the endpoint for arbitrarily large hosts.

\end{proof}

If at most $b$ facets contain each ridge and adjacent facet mass ratios lie in $[1/R,R]$, Theorem~\ref{thm:orders} permits only matroids at $0\le t<(bR)^{-2}$ \cite[Corollary~5.9]{Vinzant}. For a minimal nonface $C$ of size at most $d+1$, choose $i,j\in C$ distinct. In the link of $C\setminus\{i,j\}$ these two slots span a zero principal block, so interlacing gives $\lambda_2\ge0$. Otherwise $J$ is the full $d$-skeleton on its $n$ vertices. The empty walk has trace zero and Perron root one, hence $\lambda_2\ge-1/(n-1)$. At unit weights each link walk is uniform on a complete graph of order at most $n$, and the empty link realizes equality.

\subsection{Separating the support problem}

At corank $c=|V|-d-1$, restriction to $W$ complements in $W$ the allowed $c$-omissions contained there. An empty test list imposes no constraint.

Partition the tests into nonempty blocks $B$ of cost $L_B(a_B)$, their largest second eigenvalue at positive local weights $a_{Bi}$. An index $i$ denotes a facet mass or a variable with known positive multiples as masses. Join $B$ to each shared variable $i$ in the block and orient the edge $B\to i$ with value $\ell_{Bi}=\log a_{Bi}$. Let $\delta=\max_C|\sum_C\pm\ell_{Bi}|/|C|$ over simple cycles, with signs from traversal and $\delta=0$ on forests.

\begin{proposition}\label{prop:cyclematching}
One positive law gives each link in $B$ gap $\ge e^{-2\delta}(1-L_B(a_B))$. The smallest maximum log-weight error after per-block rescaling is $\delta$. On an incidence forest the infimum is $\max_B\inf L_B$, attained iff every maximizing block attains its infimum.
\end{proposition}
\begin{proof}
Log errors $p_i-p_B-\ell_{Bi}$ telescope on cycles, so their maximum absolute value is at least $\delta$. Conversely the arcs of lengths $\delta\pm\ell_{Bi}$ have nonnegative cycle sums. Shortest distances from a new zero-cost source give potentials of error $\le\delta$. Scale private weights by $e^{p_B}$. Relative to the rescaled law, Dirichlet energy loses at most a factor $e^{-\delta}$ and centered variance grows by at most $e^\delta$ (Section~\ref{sec:prelim}). On a forest $\delta=0$, so the block laws glue exactly. At the largest block infimum every maximizing block must attain the bound, and every other block can pass strictly below the bound.
\end{proof}
For free masses restriction gives $1-\beta(J)=\sup_{(a_B)}e^{-2\delta}\min_B(1-L_B(a_B))$. With fewer tests this formula controls only the retained links.

\begin{theorem}\label{thm:twoanchors}
Let $J_0\subseteq J$ be pure of full dimension, with a unique minimal nonface $C$ of $J_0$ in each exterior facet. At $t>\max(0,\beta(J_0))$ support is equivalent to support on all such $\lk_J C$, and any such laws extend unchanged. For shellable $J_0$ this covers all $t>0$.

If the allowed omissions contain the bases of a rank-$c$ matroid and all its other allowed $c$-sets have rank $c-1$, support at $t>0$ is equivalent to support on each hyperplane restriction. Give each basis mass $H/t^2$ if the hyperplane masses sum to $H>0$, and one otherwise. 

For locally connected $J$ and $0<\lambda<1$, set $k=d+1-|\sigma|$. Retain faces $\sigma$ equal to the intersection of their incident facets if two such facets satisfy \auxeq{\label{eq:intersectionfilter}}{|(F\cap G)\setminus\sigma|<(1-\lambda)(k-1)}, $k\ge2$. Iteratively discard tests sharing at most two facets with all other tests combined. The survivors decide support; at $\lambda\ge1-1/d$ at most $\binom m2$ pair intersections enter.

If $d\ge2$ and at most $B\ge2$ facets meet any vertex, local connectedness characterizes support for $1-[d^2(d-1)B^2(B-1)]^{-1}\le t<1$. Mass ratios across a vertex can be kept within $4d(B-1)$.
\end{theorem}
\begin{proof}
Each exterior face has its facet's unique minimal nonface $C$ and returns to $J_0$ upon dropping any vertex of $C$. Relative chains thus split as $\bigoplus_C\widetilde C_{*-|C|}(\lk_J C)$ with independent exterior laws. Scale a base law of cost $r<t$ and minimum facet mass $m_0$ by $M$. In an old link call $u$ covered if $\sigma u\in J_0$. Two uncovered slots $u,v$ in one exterior facet would force its unique minimal nonface $C$ into both $\sigma u$ and $\sigma v$, hence into the old face $\sigma$. Contracting the base walk diagonally to full degrees bounds its quotient on a hyperplane by $\max(0,r)$. If exterior mass totals $H>0$, put $s^2=H/(H+Mm_0)$. The exterior transition matrix has row sums $\le s^2$ on covered slots, and each uncovered slot steps only to covered slots. Testing values $s,1$ on covered and uncovered slots gives radius $\le s$. Take $M$ large (or just the base law for $H=0$).

For the matroid clause, let $J_0$ have facets complementary to the rank-$c$ bases. Each extra omission spans a hyperplane $W$ whose complement is its facet's unique dual circuit. Its link is the restriction to $W$. Unit base cost $\le0$ \cite{ALOV,Vinzant} gives $s=t/\sqrt{1+t^2}$ at $M=H/t^2$, also for partial stressed-hyperplane relaxations \cite{FNV}. At a clique separator $P,\Sigma,Q$ with no omission in $\Sigma$ \cite{MYPZ}, crossing omissions are dual bases of the rank-$(|V|-c)$ truncation with part capacities $|P|-1,|\Sigma|,|Q|-1$; internal omissions span their sides. The rank hypothesis matters: on $|\Sigma|=c$ with bases $pqI$ ($I\subseteq\Sigma$, $|I|=c-2$), adding $\Sigma$ leaves the clique on $\Sigma$ disjoint from $pq$ and no hyperplane test.

Minimum residual overlap $s$ gives $\lambda_2\le1-s/(k-1)$ (Section~\ref{sec:prelim}, \cite{GaubertQu}). Opposite constant values on the differences of a minimizing pair give limiting equality by concentrating there (one facet costs $-1/(k-1)$). Removing common simplex slots leaves rank-$l$ modes scaled by $(l-1)/(k-1)$ and nonpositive extra centered modes. Restoring fewer than $(1-\lambda)d$ shared slots yields at most $\sum_{0\le j<(1-\lambda)d}\binom{d+1}j$ intersections per pair, just one for $\lambda\ge1-1/d$.

Local connectedness gives ridge connectivity by induction on rank. In rank two, connected edges can be joined successively across vertices. In higher rank the facets containing any one vertex are ridge-connected by induction on its link, and two adjacent vertices belong to a common facet. A path in the connected skeleton now joins the stars. For two pins root at the middle facet or pair $U$ of a shortest ridge path, distance $h$ from each pin. For one or zero pins root at the pin or any facet, $h=0$. Give $F$ mass $a_F\epsilon^{\operatorname{dist}(F,U)-h}$ with $a_F$ its pinned mass or one. The root simplex or pair costs $\le0$. Each later facet meets an earlier ridge and adds at most one slot. Cross-level normalized entries tend to zero and new diagonal blocks vanish. Small $\epsilon$ restores the test at its pins; reverse the deletions. Three pinned path edges $a,1,a$ cost $a/(a+1)$. More generally $\lceil(k-1)\lambda\rceil$ new slots per facet or outside vertices per pin keep new row sums below $\lambda$. At integral $s=1+(k-1)\lambda$, $s$ slots suffice with a strict row per component; a constant-row clique attains equality for $2\le s<k$. For graphs only disjoint edges enter, and exhaustion implies shellability.

In the skeleton let $h(v)$ be the graph distance from a fixed vertex to $v$. Set $q=[4d(B-1)]^{-1}$ and $w_F=q^{\min_{v\in F}h(v)}$. At a vertex of height $j>0$, divide the incident mass at minimum height $j$ by the incident mass at minimum height $j-1$. This mass ratio $\rho_v$ is at most $q(B-1)$ by the vertex incidence bound. The inward and outward step probabilities are respectively $\ge1/[d(1+\rho_v)]$ and $\le\rho_v/(1+\rho_v)$. Off the root, $2^h$ has pointwise quotient $\le1-1/(4d+1)$; interlacing gives the empty-link bound. A nonempty rank-$k$ link joins at most $B$ unit cliques in a connected graph of diameter $\le B$ and volume $\le k(k-1)B$. A path between extrema gives energy $\ge(\max f-\min f)^2/B$, while variance is at most volume times squared range divided by four. Reweighting within $1/q$ leaves gap $\ge4q/[d(d-1)B^2]$. Thus finite connected covers of a fixed locally connected complex share an interval below one.
\end{proof}

With overlapping minimal nonfaces, fix compatible supporting exterior masses at $0<t<1$. In an old link write $A$ for the uncovered adjacency, $D$ for full degrees there, and $\rho_k$ for the largest rank-$k$ Dirichlet radius (zero if empty). If every maximal old face within an exterior facet omits at most $s\ge2$ slots and $\rho_s\le u\le1$, $u>0$, then
\[
 \rho_k\le\frac{s-1}{k-1}\left(1+\frac{u^{-1}-1}{\binom{k-1}{s-1}}\right)^{-1}\quad(k\ge s).
\]
For a nonnegative Perron test $x$, sum the one-vertex-extension pencils. A facet with $j\le s$ uncovered slots contributes its $j$-clique exactly $k-j$ times. Its adjacency is bounded above by $(j-1)I$, giving $(k-s)x^\mathsf TAx\le(k-2)\rho_{k-1}x^\mathsf T(D-A)x$. Iterate, treating zero radii by continuity. A complete old skeleton with one or all $s$ new vertices per exterior facet and positive class-constant masses gives equality by the constant Perron vector. For $s=2$ the bound is $u/[1+(k-2)u]$. Thus strict bottom tests suffice over a strictly subcritical base by scaling. At a tight bottom face, let $Q=tD-A$, $P$ the old block, $K$ the coupling, and $H=K\ker Q$. Eliminating the range of $Q\succeq0$ and pairing its kernel with its image gives negative index $\dim H+n_-((P-KQ^\dagger K^\mathsf T)|_{H^\perp})$. Two independent fluxes exclude every finite scaling.

\begin{proposition}\label{prop:separatorloads}
Let $V=P\sqcup \Sigma\sqcup Q$ with $P,Q\ne\varnothing$ private. Allow all $c$-omissions meeting both sides, $c\ge2$. Fix side laws agreeing on $\Sigma$ with zero-clipped costs $L_P,L_Q$. For allowed $c$-sets $I\subseteq\Sigma$ put $h_x(I)=\sum_{i\in I}w_{x(I\setminus\{i\})}$, assigning zero to forbidden omissions. As the minimum crossing mass diverges, the least limiting clipped cost is
\[
 L=\max\{L_P,L_Q,\max_{I,x\in P,y\in Q}r_{Ixy}\},\qquad
 r_{Ixy}=\frac{w_I}{\sqrt{(w_I+h_x(I))(w_I+h_y(I))}} .
\]
Take the empty maximum as zero. Equal crossing masses realize $L$. At $0<t<1$, $t\ge L$, finite extensions of cost $\le t$ have arbitrarily large minimum crossing mass if $c=2$ or each private pair $x,y$ has at most one tie $r_{Ixy}=t$. For $c=3$ the inequalities below characterize feasibility with arbitrary ties.
\end{proposition}
\begin{proof}
At common crossing mass $M\to\infty$, covered slots carry the unit rank-$k$ truncation of the partition matroid with private capacities one below each side size, of second root $\le0$ \cite{ALOV}. Only private singletons on their sides can be uncovered; bounded couplings vanish after normalization. For two such slots $x,y$ with remaining labels $U$, set $W=\sum_{I\in\binom Uc}w_I$, $H_x=\sum_{B\in\binom U{c-1}}w_{xB}$ and similarly $H_y$. Their block radius is $W/[(k-1)\sqrt{(W+H_x)(W+H_y)}]$, zero for $W=0$. Otherwise let $u$ be the largest contributing response. Summing $w_I/u\le\sqrt{(w_I+h_x(I))(w_I+h_y(I))}$ and applying Cauchy--Schwarz gives $W/u\le\sqrt{(W+(k-1)H_x)(W+(k-1)H_y)}$, so the radius is $<u$ for $k>2$. For $k=2$ the covered degree-square-root vector and uncovered Perron vector have limiting quotients $1,r_{Ixy}$ with vanishing coupling even for unequal divergent crossings. Together with the side costs this proves the optimal limit.

At a bottom tie the uncovered block $B$ of $tD-A$ has rank one and a positive null vector $n$. For coupling $-K$, $f=Kn\ne0$ since $t<1$. The inertia formula requires $t\diag(C\mathbf1)-C+tD_0-KB^\dagger K^\mathsf T\succeq0$ on $f^\perp$, with $C_{ij}=w_{xy(I\setminus\{i,j\})}$, extra side degree diagonal $D_0$ and Moore--Penrose inverse $B^\dagger$. For $c=2$ the two coordinates on $f^\perp$ have nonpositive product, so the leading form is $\ge tM$ on unit vectors.
For at most one tie per private pair put $v=f+\epsilon\mathbf1$ on its $I$, $v=1$ elsewhere, and use coefficient $\prod_{i\in B'}v_i^{-1}$ on $xyB'$. On $I$ this gives $C_{ij}\propto v_iv_j$ and pencil proportional to $\diag(v_i^2+tv_i\sum_{j\ne i}v_j)-vv^\mathsf T$. On unit vectors in $f^\perp$ the loss is $\le c\epsilon^2$; the diagonal at a maximizer $p$ of $f$ is $\ge f_p^2$, elsewhere $\ge t\epsilon f_p$. Thus the compression is positive definite for small $\epsilon$. With two private labels the covered law is a product tilt of a uniform matroid.

For $c\ge3$ give crossings with $j\ge3$ private labels coefficient $K_0^{j-2}$. With $m>c$ residual privates the top tier omits $c$ of them, covering every coverable slot by the unit private partition-matroid truncation with separator coloops. For $3\le m\le c$ it omits them all, leaving a complete skeleton. Coverable privates enter one tier later, private pairs at least two later: their normalized block vanishes and separator couplings are $O(K_0^{-1/2})$. Take $K_0$ large, then scale all crossings by $M\to\infty$. These limits give strict slack except at bottom ties, where the strict compression absorbs the bounded correction.

For $c=3$ use $z_i=w_{xyi}$ per private pair and $C_{ij}=z_l$ on a tight triple $ijl$. Its compressions must hold simultaneously with $\min_i z_i\to\infty$. Conversely take $z_i\ge N$ and three-private masses $(1+Z)^3$, $Z=\max(N,\max z_i)$, ignoring empty lists. With two privates, omitting one separator gives a product tilt at all ratios, and bounded side terms change the normalized covered block by $O(N^{-1})$. With three privates no crossing retains two; coverable private--separator entries are $O((1+Z)/\sqrt{N(1+Z)^3})$. Above three privates the top tier covers all coverable slots. In both latter cases at most one singleton is uncovered and its bounded couplings vanish. For large $N$ the nontight mixed links thus pass; the compressions handle ties.
\end{proof}

Merge forbidden $c$-sets, then blocks, sharing $c-1$ labels. If the terminal blocks are proper, the $c$-sets in no block form the bases of a paving matroid \cite{Knuth}: each $(c-1)$-set belongs to at most one block, which contains its forbidden extensions, giving exchange. Every merger is forced. Only terminal restrictions matter; up to $c+2$ labels their nontrivial tests are connected graphs, which shell. For fixed $c\ge3$ the same support occurs without a clique separator. Place the original labels on $(1,x,\ldots,x^{c-2},0)$ in $\mathrm{PG}(c-1,q)$ and allow the projective bases and original omissions. Each added omission spans that hyperplane; unused points are cone vertices. For large $q$ each pair belongs to a forbidden $c$-set and sets smaller than $q^{c-1}$ are faces. There overlap bounds cost by $(c-1)/(h-c)$, $h=(q^{c-1}-1)/(q-1)$.

\begin{theorem}Every\label{thm:symtransfer} nonempty finite pure $X$ of rank $r\ge1$ occurs as a link in arbitrarily large triply transitive $J$ with the same supported bounds $t>0$. This equivalence holds also for weights invariant under the respective full automorphism groups. The host $J$ contains the complete $(\dim J-\dim X-1)$-skeleton.
\end{theorem}
\begin{proof}
Take $E=V(X)$ as first-coordinate basis in $V=(\mathbb F_2^E)^m$ with $A\le\operatorname{Aut}(X)$ acting diagonally. The affine group $G$ is triply transitive since distinct nonzero differences are independent. Include the $A$-orbits of $E$ and $r+1$ prescribed extra points in $B$, and choose other orbits by fair independent coins \cite{RussellSundaram}.

Write $N=|V|$. For $g\notin A$ of linear part $L$, at most one $L-a$, $a\in A$, has rank $<m/2$, since distinct $a-a'$ have rank $\ge m$. That exceptional equation $gx=ax$ has at most $N/2$ solutions, all others at most $N2^{-m/2}$ each. Thus $\ge N/3$ points satisfy $gx\notin Ax$ for large $m$. Discard prescribed orbits at either end and greedily take disjoint pairs $(Ax,A(gx))$: each uses up $\le4|A|$ sources, giving $\ell\ge N/(16|A|)$ pairs. The number selected only at the source is $\operatorname{Bin}(\ell,1/4)$. Its lower tail through $r+1$ is $O_r(N^{r+1}(3/4)^\ell)$, still negligible summed over $|G|\le N^{1+\log_2 N}$. Fix $B$ so $|B\setminus gB|\ge r+2$ for all $g\notin A$.

Put $c=|B|-r$. The blocks $gB$ overlap in at most $c-2$ positions and $G_B=A$. Allow all off-block $c$-sets (paving bases), and the $g(B\setminus F)$ inside blocks for facets $F$ of $X$. Theorem~\ref{thm:twoanchors} extends block laws independently and $\lk(V\setminus B)=X$. Each $|B|$-set contains an allowed omission: otherwise single exchanges force all its $c$-sets into one block, equal to that set, which contains allowed omissions.

To recover blocks, join forbidden sets sharing $c-1$ labels. Inside $B$ their complements are the nonfacet $r$-sets. Exchanging for extra points connects each to the $r$-subsets of $B\setminus E$, a connected family missing every label in some member. The forbidden component thus has union $B$. All automorphisms consequently permute blocks by seed isomorphisms. With $A=\operatorname{Aut}(X)$ all seed automorphisms extend, giving invariance by restriction; conversely copy an invariant seed law to each block and use equal basis masses.

\end{proof}

Taking $A=1$ instead gives a host where every supported $t>0$ has a $G$-invariant witness. For the full-group version take $X$ to be the cycle graph on $n\ge5$ vertices. It shells in path order; edge transitivity forces equal invariant masses, with Fourier roots $\cos(2\pi j/n)$. Hence its shellable host admits every positive bound while the least fully invariant bound is exactly $\cos(2\pi/n)$. Invariant empty and vertex walks are uniform complete walks by triple transitivity. Above 24 labels fourfold transitivity forces a complete skeleton \cite{Curtis}, of cost $-1/(|V|-1)$ at unit mass. At zero a two-edge path has a coloop, whereas a vertex-transitive matroid is a simplex or stays coloop-free under contraction.

The cones on the six-vertex projective plane and on the cone over $K_5$ have bases of vector $(6,15,10)$. New faces in $W$ are $(V\setminus W)\cup\eta$ for input faces $\eta$, hence counts agree. In decreasing dimension pair each new face lacking the cone point with its extension. Both hosts collapse onto the same spanning matroid and relative chains give real Cohen--Macaulayness. The second input shells, giving every positive bound. Proposition~\ref{thm:cyclicgap} below gives the first profile $t\ge\cos(2\pi/5)$. A boundary ear can likewise remove the endpoint $1/2$. Start with the five cyclic triples $T_i=\{i-1,i,i+1\}$ modulo five and attach one triangle with a fresh vertex along a boundary edge. Write $a,b,c$ for three consecutive original masses. In the middle vertex link, functions on the original three-edge path extend constantly along any added tail. This extension preserves energy and can only increase the centered degree variance. By \eqref{eq:threeedge}, a law of cost $\le1/2$ requires $[a/(a+b)][c/(c+b)]\le1/4$. At a minimum $b$ each factor is at least $1/2$. Equality forces $a=b=c$, and propagation makes all five original masses equal. At an endpoint of the attached edge extend the path test $(2,1,-1,-2)$ constantly along the tail. The old degree mean was zero, and positive mass at the nonzero endpoint strictly increases the minimum centered variance. The old gap $1/2$ thus decreases, a contradiction. At unit original masses the three-edge links have cost $1/2$ and the skeleton has cost below $1/2$ by its five Fourier modes as above. Letting the ear mass tend to zero preserves these bounds in the limit by \eqref{eq:weightlayers}.

A \emph{pinned} edge has prescribed mass. The vectors and scalars below are indexed by pin endpoints.
\begin{proposition}\label{prop:pinned}
Pin a nonempty edge set in a connected graph at positive masses $a_{ij}$ with endpoint set $W$. Arbitrarily small positive bounds are feasible iff a free-edge component containing an edge meets every pin, or there exist $s_i>0$ and unit $p_i\in\mathbb R^{|W|}$ such that $p_i=p_j$ on nonedges and $a_{ij}=s_i s_j(1-p_i\cdot p_j)$ on pins.
\end{proposition}
\begin{proof}
Take edgewise extended limits at limiting cost $\le0$. Each divergent-edge component has diverging volume but bounded escape, so its indicator quotient tends to one. Two such indicators have vanishing normalized coupling; a disjoint pin with bounded-degree ends likewise gives a second positive quotient. Thus a divergent component is unique and meets every pin. Without divergence the limiting adjacency on $W$ has at most one positive eigenvalue, by interlacing and diagonal congruence. Every component contains a pin, so every component contributes a positive eigenvalue. The graph on $W$ is therefore connected. Deflating the Perron root gives $A=ss^\mathsf T-YY^\mathsf T$, $s>0$; the zero diagonal makes $p_i=Y_i/s_i$ unit. Conversely this formula completes $W$ with positive index one; assign vanishing masses to zero edges. In the component case grow its $h$ edges in connected order with masses $\epsilon^{-h},\ldots,\epsilon^{-1}$ and insert the pins. Each edge meets a reached vertex and contributes a zero new block in the limit. In both cases append remaining edges in connected order at successively smaller scales.
\end{proof}
For cross-color pins use orthogonal vectors on complement components. The system $\log s_i+\log s_j=\log a_{ij}$ is solvable on trees and odd unicycles; squares require equal opposite products. On a tree every profile extends at $0<\lambda<1$ iff contracting free components gives a star. Its center can meet every pin; a unit pin between pins of mass $L$ forces $\lambda_2\ge1-1/L$.

\subsection{Extending weights from a subcomplex}\label{subsec:extensions}

Fix a positive law of cost $\le t$, $0<t<1$, on a nonempty pure subcomplex $H\subseteq J$ with $\dim H=\dim J=d\ge2$. An \emph{extension} is a sequence of positive laws on $J$ with the given masses on $H$, exterior masses tending to zero and $\limsup\Lambda_J\le t$. A \emph{hole} is a missing $(d-2)$-face. On incidences of $(d-2)$-faces $\sigma$ with missing ridges $R$, take $y_{\sigma R}\ge0$ of total mass one if any ridge is missing. Extend $y$ by zero on ridges of $H$. Let $\mathcal R_F$ be the set of missing ridges of $F$. Put
\[
 D_F=\sum_{R\in\mathcal R_F}\ \sum_{\substack{\sigma\subsetneq R\\|\sigma|=d-1}}y_{\sigma R},
 \qquad
 N_F=2\sum_{\{R,S\}\in\binom{\mathcal R_F}{2}}
           \sqrt{y_{R\cap S,R}\,y_{R\cap S,S}} .
\]
The sum for $N_F$ uses unordered pairs of distinct ridges. For $\theta$, take the maximum over $y$ of the least ratio $N_F/D_F$ with $D_F>0$, or zero if no ridge is missing. A lower bound for the ratios gives convex constraints in $y$.

\begin{proposition}\label{thm:saturation}
Without holes extension holds iff $t\ge\theta$. Mark ridges of $H$. Weight facets touching unmarked ridges nonnegatively, some positively, with $tD-A\succeq0$ on unmarked slots throughout the bottom links (full degrees); mark the positive facets' ridges. Exhaustion in any order decides extension. Below $1/d$ sole-unmarked-ridge moves suffice, at $1/d$ stalls need linear tests. Each $0<\theta<1$ arising here gives arbitrarily large pure $d$-complexes of unrestricted support $(\theta,\infty)$.

For a spanning triangle core exhaust sole-unmarked-edge moves. Allow $uv\to vw$ if $uvw$ is a triangle and $uw$ marked. At $1/2$ singletons and directed cycles decide extension. If each remaining triangle has a marked edge, a component of unoriented edges joined by moves has threshold $\tau_m$ of Proposition~\ref{thm:forestcore}, $m$ its supremal walk length. For at most one hole per ridge and $t\le2/(3d-1)$ extension is equivalent to shellability relative to $H$.
\end{proposition}
\begin{proof}
With the fixed core first, \eqref{eq:weightlayers} tests the second root on every initial block and the full radius on later blocks; powers of $\epsilon$ realize any passing levels. Without holes only bottom links gain slots. Let $T(b)$ be the largest new-block radius at positive exterior masses $b$. Centering a test on slots of stationary mass $\alpha=o(1)$ bounds its uncentered quotient by $\Lambda_J+(1-\Lambda_J)\alpha$. Conversely scale each near-minimizing $b$ down before taking the next. Thus extension holds through the endpoint $\inf_b T(b)$ and above it.

For unit facet contributions $M_F=\bigoplus_\sigma(uD_\sigma-A_\sigma)|_{\rm new}$, $T(b)<u$ means $\sum b_FM_F\succ0$. If impossible, cone separation gives $X\succeq0$ of trace one with $\operatorname{tr}(XM_F)\le0$ for every $F$. Replacing $X$ by $\sqrt y\sqrt y^{\,T}$, $y=\diag X$, can only lower these traces since all off-diagonals of $M_F$ are nonpositive. The resulting inequalities are exactly $N_F\ge uD_F$, proving $\inf T=\theta$.

Levels make legal moves; extra marks only restrict their pencils, so spent moves may be skipped. Conversely use successive moves as levels, unused facets last. Summing the all-ones tests over corners counts $d$ corners per unmarked ridge and one per ordered ridge pair, giving $b_Fq(dt-q+1)$ for $q$ unmarked ridges. A sole ridge passes. At a stall $q\ge2$, impossible below $1/d$; at equality each positive facet has $q=2$ and the pencils must kill $\mathbf1$. Zero row sums suffice since these pencils are Laplacians. This is a weak saturation process \cite{BollobasWeak}. With holes, premarking all ridges incident to them still gives a necessary sole-ridge test below $1/d$ by restriction to old corners.

To realize $0<\theta<1$, label the seed vertices distinctly in a large $\mathbb F_p$ and place a copy on the graph of every degree-$<d$ polynomial. Distinct copies share at most $d-1$ labels. With $d+1$ anchors the facets avoiding all copied missing ridges shell as in Proposition~\ref{thm:graphtemplate}; every allowed face of size $\le d$ extends by anchors. Adjoin the exterior copies. Their missing ridges are private, so $T$ splits by copy. A shelling law and light exterior weights pass every $u>\theta$. Conversely $p^d$ copies each contain a connected block of radius $\ge\theta$ at one of $O(p^{d-1})$ corners. Two blocks at a shared corner have distinct private exits: each meets an old slot (a closed block would force $\theta=1$), and their copies meet only at that corner. The two-block test of Proposition~\ref{thm:graphtemplate} excludes $\theta$.

For triangles at a $1/2$ stall the first productive layer uses only $q=2$. In that layer let $A$ be the direct sum of normalized missing adjacencies, $U$ the reversal of directed slots and $h_{uv}=\sqrt{D_{uv}}$ the square root of the layer mass at $uv$. A triangle of mass $w$ contributes $2w$ to $\langle h,AUh\rangle$ and $4w$ to $\|h\|^2$. The contraction $AU/\|A\|$ follows directed moves: if the longest walk has length $m$, its $(m+1)$st power vanishes. Thus $1/(2\|A\|)\le\cos(\pi/(m+2))$ \cite{HdH}, or $\|A\|\ge1/2$ without a length bound. Conversely assign successive steps on a longest walk masses $a_{j-1}a_j$, $a_j=\sin((j+1)\pi/(m+2))$, giving entries $\tau_m$ on matched turns at each corner. Repeated occurrences preserve the pencil inequality by pulling back tests; on a cycle use equal masses per occurrence. Any marked edge propagates to its component by sole-ridge moves. At $1/2$ only cycles can start a stalled layer. If all remaining triangles touch a marked edge, the move components use separate triangles, so their first productive layers give the componentwise thresholds.

With at most one hole per ridge the $(d-3)$-skeleton is old: two corners of any containing ridge pass through each $(d-3)$-face. A facet with $q$ unmarked ridges shells exactly for $q\le1$ or for $q=2$ with unseen ridge intersection (a seed). Indeed their common intersection lies outside all attaching ridges; for $q\ge3$ it is old or no ridge attaches. Such moves pass: old links gain at most one slot and new ones start with a simplex.

Conversely exhaust $q\le1$ moves in each witnessing level. Set $x=(d-1)t/(1-t)\le2/3$; in each seeded hole keep the unmarked stationary mass of its birth graph $\alpha<1-x$. At a stall let $e$ count the unseeded holes of a facet of mass $b_F$. Their ridge pairs are disjoint, hence $2e\le q$. In the all-ones test earlier links keep the killed bound; for each unseeded hole allow the trivial bound one, adding $2(1-t)b_F$. At seeded holes centering gives $t+(1-t)\alpha$, so the correction at each of at most $q-2e$ further slots is strictly below $(1-dt)b_F$. Thus a nonnegative total is bounded above by the sum against $b_F$ of
\[
 q(dt-q+1)+2e(1-t)+(q-2e)(1-dt)=2e(d-1)t-q(q-2),
\]
strictly for $q>2e$. Some unseeded hole remains. There call $q=2$ edges clean. For dirty facets with $e>0$, $q(q-2)\ge3e$, equal only at $(3,1)$ where the bound is strict. Some unseeded hole therefore has dirty fraction $\delta<2(d-1)t/3$, also if all edges are clean.

Its clean components (including isolates) have stationary masses $p_i$ and total outward flow $\le\delta$. Center their indicators to get $1-\sum p_i^2\le\delta/(1-t)<2x/3$. Thus $p=\max p_i>1/2$; if $p\le x$ the left side is $\ge2p(1-p)\ge2x(1-x)\ge2x/3$. The component of mass $p>x$ has an edge since a singleton weighs at most half. Seed one clean edge and traverse the component by sole-ridge moves. This restores $\alpha<1-x$ and makes progress in the finite level.

\end{proof}

For $\theta=4/5$ use $E(K_{3,3})$ as vertices. Give each star a cyclic triangle of missing sides. Add at each vertex a triangle on its two incoming sides, whose third side joins disjoint graph edges; take the anchor core avoiding missing sides. Missing incidences of masses four at the head and one at the tail give $N_F/D_F=12/15$ on stars and $8/10$ otherwise. Conversely with masses two on stars and three on added triangles, every missing block is the path $2/5,3/5,2/5$ (four degrees five), with Perron vector $(1,2,2,1)$. Proposition~\ref{thm:saturation} gives the open endpoint.

In Theorem~\ref{thm:colorinterval} mark facets missing any of the first $d$ colors. The unmarked ridges are their transversals. A facet doubling color $i$ at such a ridge has two unmarked ridges; give it mass $1/(n_i-1)$ at either. Each color supplies degree one, and only the doubled $j$ supplies missing neighbors in the corner omitting $j$. Thus the missing row sum one equals $D/d$, as required \cite{Emtander}.

\begin{proposition}
Let $J$\label{prop:localhomology} have dimension $d$, fix $1\le j<d$, and put $\tau=1/(j+1)$. At each $(j-1)$-face $\sigma$ let $u_\sigma$ bound its second root for every positive law. With $r_+=\max\{r,0\}$, put on each $j$-face $B$ $a_B=\sum_{\sigma\subsetneq B,\,|\sigma|=j}(\tau-u_\sigma)_+$. For a real $j$-cycle $z$ supported on $a_B>0$ and a cocycle $\eta$ with $\langle\eta,z\rangle=1$, every law satisfies
\[
 (j+1)(\Lambda-\tau)\Big(\sum_B w(B)\eta(B)^2\Big)
 \Big(\sum_{z_B\ne0} z_B^2/[a_Bw(B)]\Big)\ge1 .
\]
In particular, support at $\tau$ forces every such cycle to bound in $J$.
\end{proposition}
\begin{proof}
Give each $(j+1)$-simplex $T$ of the skeleton mass $w(T)$. The bottom links of the weighted skeleton have the original adjacencies and slot degrees $(d-j)w(B)$. The harmonic representative $\phi$ of $[\eta]$ minimizes $E(\phi)=\sum w(B)\phi(B)^2$ and pairs to one with $z$. Its restrictions, signed by incidence, are centered by co-closedness. Identity~\eqref{eq:weightedgarland} on this skeleton gives $\Lambda\ge\tau$; summing the local deficits from $\Lambda$, counting each $B$ exactly $j+1$ times, gives $(j+1)(\Lambda-\tau)E(\phi)\ge\sum a_Bw(B)\phi(B)^2$. Apply Cauchy--Schwarz to $\langle\phi,z\rangle$ and use $E(\phi)\le E(\eta)$.
\end{proof}

Minimum residual facet intersection $s_\sigma$ allows $u_\sigma=1-s_\sigma/(d-j)$ by the overlap test of Section~\ref{sec:prelim} at $k=d+1-j$. Suppose $\beta(X)=\tau$ and some ridges carry a nonzero real $j$-class. Attach one simplex with private tip per chosen ridge. To represent the same class on $a_B>0$, assign each face of a representing cycle to a ridge containing it and subtract its signed cone boundary: the new faces contain tips, whose subface links are simplices. Retraction onto the old ridges preserves the class. Proposition~\ref{prop:localhomology} excludes $\tau$. For fixed old weights and new masses $\epsilon\downarrow0$, old normalized blocks couple to zero tip blocks by $O(\sqrt\epsilon)$; other links are simplices. Hence the infimum stays $\tau$.

\begin{proof}[Proof of Theorem~\ref{thm:colorinterval}]
Retract to one vertex per color. The boundary of their transversal simplex survives in degree $d-1$ on its $d+1$ ridges, giving the lower bound and attachment assertion above.

Give a facet of counts $c_i$ missing $h$ colors mass $\epsilon^{h-1}/\prod_i\binom{n_i}{c_i}$. In a link of counts $s_i$ its pattern mass is proportional to $\epsilon^{h-1}\prod_i\binom{c_i}{s_i}$ by cancellation; within-color contrasts have nonpositive roots. First suppose the $j$ observed colors occur once and put $r=d+1$, $k=r-j$. Leading patterns omit one fresh color and double another, with multiplicities two for an observed double and one otherwise. Observed rows go uniformly to fresh colors. Each fresh row sends $a=2/[(k-1)(r+j)]$ to itself and each observed color ($2j+k$ degree units per missing color, $k-1$ partners); it sends $b=[1-(j+1)a]/(k-1)$ to each other. Contrasts within the observed group, between groups and within the fresh group give $0,-ja,a-b$ whenever present. For $k\ge3$, $(k-1)(r+j)\ge2r$ gives $a-b\le0$. For $k=2$ later patterns omit both fresh colors, leaving the fresh contrast $1/d$ exactly.

If any observed color repeats, the $k=r-\sum s_i$ leading draws are distinct and uniform from at least $k+1$ fresh colors, a complete-graph quotient. One or two observed slots cost one or two extra powers of $\epsilon$, respectively, so their normalized entries vanish. All modes except the exact $1/d$ above have strict slack; one positive $\epsilon$ suffices.

\end{proof}

Color all edges of a connected nontrivial simple graph $H$ alike and add one uncolored leaf per vertex. The triangle host of Proposition~\ref{thm:graphtemplate} requires $\ell_i/C_i>(1-t^2)/t^2$ for leaf mass $\ell_i$ and base degree $C_i$. Eliminating leaf diagonals in $tD-A$ gives $tD_C-A_H-(1-t^2)\diag(\ell_i)/t$. At the cap boundary this is $\Psi(t)D_C-A_H$, $\Psi(t)=(2t^2-1)/t^3$. The strict diagonal difference and continuity make the test equivalent to $\lambda_2(P_H)<\Psi(t)$ for some base law.

If $H$ is noncomplete, nonadjacent slots give $\lambda_2\ge0$ and shellability gives arbitrarily small cost (Theorem~\ref{thm:shellability}); on $K_k$ uniform weights attain the trace bound $-1/(k-1)$. The host intervals are $(1/\sqrt2,\infty)$ and $(t_k,\infty)$, respectively, with $t_k$ the unique positive root of $t^3+2(k-1)t^2-(k-1)$ by monotonicity. For $t_k<t\le1/\sqrt2$ the private-exit argument ($p^2>2kp$) gives a clique copy passing all caps. Its $k$ disjoint hub--leaf pairs have radii $\sqrt{\ell_i/(\ell_i+C_i)}>\sqrt{1-t^2}\ge t$, so a centering probability must hit each. The clique and pendant-edge bags give width $k-1$ there even for free host weights; other links can be wider. For fixed laws see the example after Theorem~\ref{thm:prescribed} at every $0<t<1$.

Call a link active if it attains the cost.

\begin{proposition}\label{thm:activeincidence}
Join each active face to its containing facets at a positive unconstrained local minimum of cost $0<t<1$. If every active link has rank two and its graph is a cycle, has a universal vertex, or admits a separating clique, this incidence graph contains a cycle. On a triangulated surface the empty face or two adjacent vertices are active.
\end{proposition}
\begin{proof}
For an active link put $Q=tD-A$, $E=\ker Q$. If the edge variations span a positive definite form on $E$, the first-order Schur test of Theorem~\ref{thm:prescribed} gives strict descent. Otherwise separation gives a nonzero positive semidefinite stress supported on $E$ and orthogonal to every variation. Its Gram rows satisfy
\[
 \sum_jw_{ij}X_j=td_iX_i,\qquad 2X_i\cdot X_j=t(\|X_i\|^2+\|X_j\|^2)\quad(ij\text{ an edge}).
\]
Summing at $i$ makes $i\mapsto\|X_i\|^2$ harmonic, hence constant. Scale the nonzero Gram field to make every row a unit vector. Adjacent rows have inner product $t>0$ and $\sum_i d_iX_i=0$, excluding a universal vertex.

If a clique $K$ separates, at most one complementary component has a negative direction in $B_C=tD_C-A_C$ (full degrees). No component has Perron root $t$: its positive null vector applied to $B_C X_C=A_{C,K}X_K$ would annihilate a nonzero nonnegative combination of acute clique rows. Thus some $B_C\succ0$. Its inverse is nonnegative by the Neumann series. For $L=B_C^{-1}A_{C,K}$ one has $X_C=LX_K$ and $L\mathbf1=\mathbf1+(1-t)B_C^{-1}D_C\mathbf1>\mathbf1$. A boundary edge $iz$ then has $X_i\cdot X_z=t\sum_yL_{iy}+(1-t)L_{iz}>t$, impossible.

On a cycle $X_{i\pm1}-tX_i$ have equal positive lengths and cancel after weighting. Thus weights are constant; normalize to one, so $t=\cos\theta$, $\theta=2\pi/n$, $n\ge5$. Set $\alpha_j=(j+1/2)\theta$ and perturb edge $j,j+1$ by $\epsilon\cos\alpha_j+\epsilon^2\cos(2\alpha_j)/4$. For a perturbation $c$ the $(l,k)$ Fourier entry of $Q_c$ in modes $n^{-1/2}e^{ikj\theta}$ is
\[
 2[t\cos((k-l)\theta/2)-\cos((k+l)\theta/2)]\,n^{-1}\sum_j c_je^{i(k-l)\alpha_j}.
\]
The unperturbed diagonals are $q_k=2(t-\cos k\theta)$. From kernel modes $\pm1$ the linear term couples only to $0,\pm2$, by $-v,v$ respectively with $v=(1-t)\cos(\theta/2)$; these five modes are distinct. The quadratic term on the kernel has zero diagonal and off-diagonal $(t^2-1)/4$. Hence its second-order Schur correction gives diagonals $-v^2/q_0-v^2/q_2=t(1-t^2)/(2(2t+1))>0$ and off-diagonal $(t^2-1)/4-v^2/q_0=0$, yielding strict descent.

In an incidence forest, root each component at an active face. Scale the improving law at each child to match its parent facet. There is no other previously assigned mass there, all scalings tend to one, and inactive links keep their slack by continuity. Keeping unused masses and normalizing contradicts local minimality. On a surface with inactive empty face the active links are cycles or paths (a path with positive second root has a cut vertex); an incidence cycle then puts two active vertices in one triangle.

\end{proof}

\paragraph{A limiting core on the five-by-five board}
For normalized laws on the five-by-five four-rook board $J$ with $\limsup\Lambda\le1/4$, let $a$ be a limit and $H$ its positive facet support. Interlacing gives $\Lambda_H(a)\le1/4$. Fixing those masses at $a_F$ changes weights by factors in $[1/K,K]$, $K\to1$, hence $|S'-S|\le(K^2-1)S$ entrywise and $\|S'-S\|\le K^2-1$ by testing absolute values. This gives an extension. If each three-rook face misses at most one two-rook face, Proposition~\ref{thm:saturation} shells relative to $H$ at $d=3$. Each tetrahedron attaches along a cone or its whole boundary, both with $H_1=0$, so $H_2(J,H;\mathbb Z)=0$. Thus $\widetilde H_2(H;\mathbb Z)$ surjects onto $\widetilde H_2(J;\mathbb Z)=\mathbb Z/3$: the three-skeleton retains the full board's boundary maps in degrees two and three \cite{ShareshianWachs}.

\subsection{A sharp counting test below one half}

With tree bottom links and local connectivity, vertex and facet counts decide support below $1/2$. The obstruction is a bridge flanked on each side by an edge at least as heavy.

For a weight-$b$ bridge $uv$ in a connected rank-two link with other incident masses $A,C>0$,
\begin{equation}\label{eq:bridgehalf}
 \lambda_2(P)\ \ge\ \sqrt{\frac{AC}{(A+b)(C+b)}} .
\end{equation}
Collapse each side beyond its endpoint. The path $A,b,C$ keeps the energy, and extra holding mass increases $\min_z\sum_i d_i(f_i-z)^2$. The three-edge formula proves \eqref{eq:bridgehalf}. On bipartite sides collapsing by color with $u,v$ in the middle cells gives the same estimate with total side masses.

If each facet in a nonempty set bridges a bottom link with at least $p,q\ge1$ other set facets at the ends, its lightest member yields $\beta(J)\ge\sqrt{pq/((p+1)(q+1))}$.

\begin{theorem}
Let $J$\label{thm:stackedhalf} be locally connected and pure of dimension $d\ge1$, with $n$ vertices, $m$ facets and tree rank-two links. For $0<\lambda<1/2$, support at $\lambda$, stacking and $n=m+d$ are equivalent. At $n<m+d$, positive weights of cost $1/2$ force some rank-two link to be a three-edge path of equal weights. The cutoff is sharp in every $d\ge2$.
\end{theorem}
\begin{proof}
Order the facets by decreasing mass. A disconnected edge prefix in a tree link has an omitted bridge of mass $b$ separating two prefix edges of mass $\ge b$. Color-collapse on both sides in \eqref{eq:bridgehalf}: the bound is $\ge1/2$, with equality only when each side consists of one mass-$b$ edge. Otherwise all prefixes are connected and the rank induction of Section~\ref{sec:orders} gives a shelling. Two old attaching ridges would close a cycle in the tree link of their intersection, so each step adds a vertex \cite{Floystad}. Conversely, in any ridge-connected order each new facet adds at most one vertex; $n=m+d$ forces equality at every step, hence stacking. A stacking order shells and Theorem~\ref{thm:shellability} supplies every positive bound.

The five cyclic unit triangles $\{i-1,i,i+1\}$ violate the count but pass at $1/2$ by their three-edge links and skeleton overlap (Theorem~\ref{thm:twoanchors}). Joining a simplex preserves this bound: the link of its full face recovers the complex, and all other bottom links are stars or edges, with higher links cones or joins of simplices with old links (coning contracts every positive root).
\end{proof}

If $n<m+d$ without a three-edge link, one side has an edge of weight $\ge b/R$ adjacent to its prefix edge, giving $f_J(R)\ge\sqrt{(R+1)/(4R+2)}$.

For triangle complexes with tree links peel triangles giving only leaves or sole link edges; exhaustion would reverse-shell and stack. At a stall of cost $1/2$, \eqref{eq:bridgehalf} puts each of the $l$ lightest survivors in the middle of a distinct equal-weight three-edge link. These witnesses use all $3l$ incidences, isolating the triangles by connectivity. Each has two interior edges at its witness; two boundary edges per vertex give one per triangle. The dual cycle gives uniform $X_m=\{\{i-1,i,i+1\}:i\bmod m\}$, $m\ge5$. Its skeleton roots $(2\cos u+\cos2u)/3$, $u=2\pi j/m$, are convex in $\cos u$ and equal $-1/3$ at $\pi$, so exactly $5\le m\le8$ pass.

\section{Forbidden graphs and sparse links}\label{sec:forbidden}
For two omitted labels write $J_G$ for the complex with facets complementary to the nonedges of $G$. Induced cycles obstruct support via homology, and perfect elimination orders give shellings. At larger bounds Proposition~\ref{prop:quartetdescent} supplies the four-label tests of Section~\ref{sec:twoomissions}.

\subsection{Induced cycles and four-label tests}

Write $d\ge2$ for the dimension, so the number of labels is $n=d+3$. For $0<t<1/d$, support is equivalent to chordality of $G$. At $1/d$ the only additional graphs are $C_5$ and $C_6$ in their respective dimensions. Shellability of Cohen--Macaulay complexes in this codimension is classical \cite[Proposition~2.4]{HSJY}.

In a perfect elimination order, shell complementary nonedges lexicographically: for disjoint $ab$ before $ij$ with $a<i$, one of $ai,aj$ is an earlier nonedge giving a ridge. For an induced $m$-cycle, $m\ge4$, the link of the complementary face has $\widetilde H_{m-4}\ne0$: the Alexander dual of the link is the clique complex of the cycle \cite{BjT}. Garland (connectivity for $m=4$) excludes proper cycles at $t\le1/d$ and a spanning cycle below $1/d$.

For each fixed $n\ge7$ we have $\beta(J_{C_n})>1/d$. At $n=6$ all minimizing laws converge after normalization to the same positive law. Suppose costs tend to $1/d$, $n\ge6$. Orient a harmonic ridge cochain by complementary triples $T$ using the ground-set volume. For its alternating entries $h_T$ put $D_T=\sum_{\{i,j\}\subseteq T}w_{ij}$, $y_T=\sqrt{D_T}h_T$, and normalize $\sum y_T^2=1$. Take subsequential limits of $y$, degree ratios and normalized quartet adjacencies. By Garland the summed nonnegative centered deficits from the current cost tend to zero. Each squared residual is at most twice its deficit by the spectral interval $[-1,1]$, giving the signed $1/d$ eigen-equations on every limiting quartet.

Take $\alpha=D_T$ for a nonvanishing $y_T$ and call a triple active when $y_T$ stays nonzero and $D_T\asymp\alpha$. Join pairs of weight $\gg\alpha$ in $L$. For an active triple and a fourth vertex $v$ with two neighbors in the triple, every other slot has larger degree, decoupling from this slot by the square-root degree-ratio bound, impossible. With one neighbor only its replacement by $v$ can contribute; the two-slot equation makes that replacement active with normalized coupling $1/d$. If $v$ has no neighbor in the triple in $L$, all four degrees are $O(\alpha)$. After dividing the centering equation by $\sqrt\alpha$, only active-scale entries survive, and their signed values have both signs. A slot of degree $o(\alpha)$ has vanishing coupling to each active-scale slot. Since the limiting eigenvalue $1/d$ is positive, a nonzero entry of either sign needs another active entry of the same sign. All four triples are therefore active.

An active triple meets three components of $L$ (move toward a second representative along a shortest path to contradict the two-neighbor rule). Replacements within a component or from a fourth component now give every such triple. Each component is a clique: nonadjacent members and representatives of two other components would give four active triples. For a nonsingleton $E$, take $e,e'\in E$, $j,k$ from distinct other components. The two-slot equation gives $w_{jk}/\alpha$ positive in the limit, so no cycle edge between those components is possible. Each component is independent on the cycle, hence $E$ is a vertex cover and must be a parity class. The other class consists of singletons, since a second nonsingleton would likewise cover the cycle. In limiting scale units $D_{ejk}D_{e'jk}=d^2w_{jk}^2$. At least three choices of $e$ force $w_{ej}+w_{ek}=(d-1)w_{jk}$ independently of $e$. These pair sums determine each $w_{ej}$, zero at a cycle neighbor, contradicting $w_{jk}>0$.

Thus $L$ is edgeless, every triple active, and in scale units the last-slot equation reads
\[
 w_{ik}h_{ikl}-w_{jk}h_{jkl}-w_{ij}h_{ijl}=(w_{ij}+w_{jk}+w_{ik})h_{ijk}/d .
\]
For $A_i=h_{i,i+1,i+2}$ the two forbidden consecutive pairs have zero mass, so $h_{i,i+2,l}=A_i/d$ outside the triple. Applying this formula to $h_{i,i+2,i+4}=h_{i+2,i+4,i}$ gives $A_i=A_{i+2}$. In $(i,i+1,i+3,i+5)$ cyclic permutation gives $h_{ijk}=h_{jkl}=h_{ikl}=A_{i+1}/d$. Substitution and reflection give $(d-1)c_i=(d+1)b_{i+1}=(d+1)b_i$ for $b_i=w_{i,i+2}>0$ (the consecutive-triple degree), $c_i=w_{i,i+3}$. The path $b_i,c_i,b_{i+1}$ has root $(d-1)/(2d)>1/d$ for $d\ge4$. At $d=3$ these ratios determine the law.

On $C_n$ four consecutive labels give the matching lower bound $1/(1+b)$ for each distance law of Corollary~\ref{cor:forbiddencycles}: $b=5/2,r_*$ for $n\ge7$, and $b=3$ for $n\ge8$.

Deleting two labels of $C_6$ leaves a path $1,2,1$, an alternating square $2,1,2,1$, or the triangle just described with $(l,m,u)=(1,2,1)$. The three-edge formula, the bipartite determinant, and $T(1/3,2/3)$ give $1/3$ in each case. Proposition~\ref{prop:quartetdescent} suffices.

Put $d=\max(1,\omega(G)-1)$ and $q=(4/3)^{1/d}$ in Corollary~\ref{cor:forbiddencycles} when $G$ has no induced four- or five-cycle. Masses in $[3/4,1]$ retain $3/4$ of the unit gap by energy--variance comparison, giving $\max\{7/16,1/(1+q)\}$ over nonpaths and paths.

\begin{proposition}\label{prop:quartetdescent}
If every facet omits two labels, for $6/25\le t<1$ a given positive law has cost at most $t$ iff $g_U=-\det(D_U-t^{-1}A_U)\ge0$ on every four-set $U$. Here $(A_U)_{ij}$ sums the masses of omitted pairs in $U\setminus\{i,j\}$ off the diagonal, and $D_U=\diag(A_U\mathbf1)$. With all but one mass fixed, its feasible positive values form an interval; failure is witnessed on at most six labels, sharply at $t=1/3$. Every law in a positive box passes iff all its quartet corners pass (at most $64$ per quartet). For $1/6\le t<6/25$, testing all four- and five-label links is necessary and sufficient.
\end{proposition}

\begin{proof}
For a random rank-$r$ facet $F$ put $q_i=\Pr(i\in F)$ and $B_{iF}=\mathbf1_{i\in F}\sqrt{w_F/q_i}$ on active slots. The Gram matrix $BB^\mathsf T=I+(r-1)S$ has trace $n$ and Perron root $r$, hence $j[1+(r-1)\lambda_{j+1}]\le n-r$. In corank two $\lambda_3\le0$, giving the determinant test; with a ghost the padded determinant is zero and $n-r\le1$ forces $\lambda_2\le0$.

Write $f_F=\sum_{i\in F}f_i$. The Gram test is $H=\operatorname{Var}f_F-[1+(r-1)t]\min_b\sum_i q_i(f_i-b)^2\le0$ for all $f$. Conditional on $v\in F$ denote the same form for $F\setminus\{v\}$ by $H_v$ and put $R=\sum_v q_v^2H_v\le0$ by induction. We show $R\ge kH$ for $r\ge3$, where
\[
 \alpha=\frac{1+(r-2)t}{2(r-1)},\quad k=\frac{2r(r-2)\alpha}{1+(r-1)t},\quad
 \gamma=\frac{1-t}{[1+(r-2)t][1+(r-1)t]}.
\]
For independent $F,G$, let $C=F\cap G$ and $L(V,W)=\sum_{i\in V,j\in W}(f_i-f_j)^2$. Pairing independent samples for both variances gives $R-kH$ as the expectation of
\[
 \tfrac12(|C|-k)(f_F-f_G)^2+\alpha[(r-2)L(F,G)-\sum_{v\in C}L(F\setminus\{v\},G\setminus\{v\})].
\]
Equal facets give zero. With private values $a,b$ this is $\alpha L(C,C)+\eta(a-b)^2$, $\eta=(r-2)t(1-t)/(2+2(r-1)t)$. For $T=C\setminus\{i\}$ put $g_i=f_i-\bar f_T=(r-1)(f_i-\bar f_C)/(r-2)$. Each such $T$ receives $\alpha(r-2)c g_i^2+\eta(a-b)^2/(r-1)$ with $c=2(r-2)/(r-1)$, summing to the stated expression. With two private pairs take $T=C$ and $g_i=f_i-\bar f_T$. The bracket is $2L(C,C)+L(C,F\setminus C)+L(C,G\setminus C)\ge(r-2)\|g\|^2$. Thus this pair contributes at least $\alpha(r-2)[\|g\|^2-\gamma(\epsilon\cdot g)^2]$, $\epsilon$ its pair contrast. No other intersection occurs.

For fixed $T$ let $w_{ij}=\Pr(F=T\cup\{i,j\})$, $B_i=\sum_{p<q}w_{ip}w_{iq}$ and $U_1\ge U_2\ge U_3$ the matching products with contrasts $\epsilon_j$. Counting both facet orders and dividing by $2\alpha(r-2)$ gives the lower bound
\[
 \sum_j U_j[\|g\|^2-\gamma(\epsilon_j\cdot g)^2]+c\sum_i B_i g_i^2
       +t\gamma\sum_{i,p<q}w_{ip}w_{iq}(g_p-g_q)^2 .
\]
We may decrease $c$ to any number $\ge1$. Assume $U_1=ab>0$. With crossing total $C_0$ the two matched-pair indicators compress the walk to two cells with stay probabilities $x=2a/(2a+C_0),y=2b/(2b+C_0)$. Thus $x+y-1\le t$ and $C_0>0$.

Divide by $ab$. To the identity form add only matched-edge/crossing terms, reducing $t\gamma$ to $0\le d\le t\gamma$. For a crossing $ij$ of mass $h$ from $a$ to $b$ with mates $i',j'$, the added form is
\[
 ch(g_i^2/b+g_j^2/a)+dh[(g_{i'}-g_j)^2/b+(g_i-g_{j'})^2/a].
\]
Call the resulting matrix $W$. Its inverse test $\epsilon_1^\mathsf TW^{-1}\epsilon_1=\sup_z(2\epsilon_1\cdot z-z^\mathsf TWz)$ is convex in the crossing masses, hence largest at one crossing of mass $C_0$. The two blocks there give
\[
 K=\frac1{u(q)+dp}+\frac1{u(p)+dq},\quad p=C_0/a,\quad q=C_0/b,\quad u(v)=\frac{1+cv}{2+cv}.
\]
Indeed the first block is $\diag(1+cq,1)$ plus $dp$ times the edge Laplacian, tested on the contrast. To prove $K\gamma\le1$, set $p=2/x-2$, $q=2/y-2$, $d=t\gamma$. Both summands increase in $x,y$, so take $x+y=1+t$.

For $(r,t)\in\{3\}\times[1/4,1)$ or $r\ge4$, $t\ge1/6$, set $(r_0,c,t_0)=(3,1,1/4)$ or $(4,4/3,1/6)$. With $v(y)=u(2/y-2)$ and $\gamma_0$ evaluated at $r_0$, each denominator divided by $\gamma$ is bounded below by $v(1+t-x)/\gamma_0+tp$. Here $v=1-y/2$ or $(8-5y)/(8-2y)$, so $|v'/v|\le4/3<-(\log\gamma_0)'$ and only $t=t_0$ matters. Before division by $\gamma_0$, the rank-three denominator is $7/40+x/2+1/(5x)\ge7/40+\sqrt{2/5}>4/5=2\gamma_0$. In rank four the excess over $2\gamma_0=5/6$, times $36x(34+12x)$, is $660x^2-662x+170>0$ by discriminant $-10556$. Thus $K\gamma\le1$.

For $r=3$, $6/25\le t\le1/4$, use $c=1$, $d_0=.099\le t\gamma\le.1$, $\gamma\le475/1147$. Set $s=x+y$, $e=1-s/2-2d_0$ and $H(x)=x/(x^2/2+ex+2d_0)$. The single-crossing bound $K_0=H(x)+H(y)$ at $d=d_0$ increases in each coordinate and at fixed $s$ decreases away from equality: $H''$ has sign $x^3/2-6d_0x-4d_0e<0$. Hence $\min(x,y)\le.46$ gives $K_0\le K_0(.46,.79)<2.410$; $s\le1.20$ gives $K_0\le K_0(.6,.6)<2.404$. Both pass.

Otherwise $.46<x,y<.79$. Write $\rho,\kappa$ for the first row and column shares of crossing mass. The centered pair indicator has quotient $s-1$ and relative squared residual at most $s(1+t-s)$ by the spectral interval $[-1,t]$. Within the first pair its stay probabilities $a/(a+\rho C_0),a/(a+(1-\rho)C_0)$ have conditional variance at least $x^2(1-x)^2(2\rho-1)^2$ by AM--GM. The multiplier in the residual is $1+(1-y)/(1-x)>1.38$, similarly for the other pair. Since $x(1-x),y(1-y)>.165$ and $s\le1.25$, summing yields $2[\rho(1-\rho)+\kappa(1-\kappa)]\ge1-17(1.25-s)$.

For the single-crossing matrices $W_e$, put $z_e=W_e^{-1}\epsilon_1$. Completing squares and $W_e\succeq I$ subtract at least $\mathbb E\|z_e-\mathbb Ez_e\|^2$ from $K_0$ for their mixture. Moving an endpoint swaps its pair's entries, whose difference by the two-slot inverse is $\ge1/(1+.17v)-1/(1+v)>.26$: here $v=C_0/b$, $v,C_0/a\in[.53,2.35]$ and $.1(2+C_0/a)/(1+C_0/a)<.17$. Both swaps therefore subtract at least $(.26)^2[1-17(1.25-s)]$. Now $F(s)=K_0(s/2,s/2)=2s/(.396+.802s-s^2/4)$ satisfies $F'=2(.396+s^2/4)/(.396+.802s-s^2/4)^2>1.39>17(.26)^2$ on $[1.20,1.25]$. The corrected bound is at most $F(1.25)-(.26)^2<2.413<1/\gamma$.

Cauchy--Schwarz gives $\gamma(\epsilon_1\cdot g)^2\le g^\mathsf TWg$. Use this for the excess $U_1-U_2$. The remaining three products are at most $U_2$, and their contrast vectors are orthogonal of squared norm four. They cost at most $4\gamma U_2\|g\|^2$. Since $4\gamma\le2$, $U_1-U_2+4\gamma U_2\le\sum_j U_j$ pays for all contrasts. Summing over $T$ gives $kH\le R\le0$.

For $c=1,d=0$ the same inverse test gives $K\le2+x+y\le3+t$. As $\gamma$ decreases with $r$, test only ranks below the first $r\ge3$ with $[1+(r-2)t][1+(r-1)t]\ge(1-t)(3+t)$, or at most $(\sqrt3-1)/t+O(1)$ labels as $t\downarrow0$.

By Theorem~\ref{thm:weightinterval} each quartet cuts one free mass to an interval and tests a box at its $2^6$ corners. A fixed failure uses four labels; empty intersection needs at most two intervals sharing the free pair, hence six labels. This is sharp at $t=1/3$: take rows $(1,z,4),(0,1,4),(0,0,3)$, $z>0$. The three-edge test $9ab\le(a+c)(b+c)$ for middle mass $c$ gives $z\ge2$ in the upper left rectangle and $27z\le7(z+4)$, or $z\le7/5$, on rows $1,3$ and columns $2,3$. Together these need all six labels. On a proper restriction use $z=2$ if the first rectangle survives, one otherwise. Other three-edge tests reduce to $36\le40$ or $27\le35$; the sole full rectangle $(z,4),(1,4)$ has squared correlation $0$ or $16/720$. The rest have zero marginals, proving feasibility by the bipartite omission test.

\end{proof}

For an omitted pair $E$ on five active labels put $s_i=\Pr(i\in E)$ and $q_i=1-s_i$. Then $1+2\lambda_2(P)\le2\max_i s_i/q_i$. Indeed the centered omitted and retained sums have the same variance, and $(x_i+x_j)^2\le2(x_i^2+x_j^2)$ bounds the former after centering at the $q$-mean.

At fixed total, two adjacent free pairs or three pairs on three labels give a convex ridge test. Sharp seven- and nine-label witnesses and unboundedly many feasible-total components for two adjacent free pairs in a matroid remain open.

In each induced path $a,b,c,d$ of the forbidden graph $G$, call $ac,bd$ short and $ad$ long, allowing a pair to have roles in several paths.
\begin{proposition}Fix\label{prop:sixlabels} $1/3\le t<1/2$, put $q=t^{-1}-1$, and define $s>0$ by $(s+q)(s+1)=q/t^2$. Consider support by a positive law whose largest facet mass is at most $R$ times its smallest. An induced square precludes support. For $1\le R<q$ support is equivalent to the absence of induced squares and four-vertex paths. For $q\le R<s$ a pair that is both short and long precludes support, with a witness on at most six labels. For $R\ge q$, in the absence of a square or a mixed pair, giving short pairs mass one and the others mass $q$ passes every link. Thus for $q\le R<s$ the two obstructions characterize support at ratio at most $R$, and six labels can be necessary.
\end{proposition}
\begin{proof}
Scale the minimum to one. For a path of masses $a,z,b$, $(a+z)(b+z)\ge ab/t^2$ forces $z\ge q$. If $z$ is outer on another path, its middle mass is $\ge s$. These two paths share a pair and use at most six labels. Without a square or a path, unit quartet roots are $\le1/4$ by Proposition~\ref{prop:twoholes}; Proposition~\ref{prop:quartetdescent} lifts the bound.

In the absence of a square or a mixed pair, assign mass one to short pairs and $q$ to the others. Paths pass at equality. On a complete multipartite quartet with weights in $[1,R]$, put $C=2R/(1+R)$ and $\theta=(R-1)/(R+1)$. Since $|w-C|\le\theta w$, each edge satisfies $2wxy-\theta w(x^2+y^2)\le2Cxy$. The unit adjacency is nonpositive on the zero-sum hyperplane, so the second root is at most $\theta$. At $R=q$ this is at most $t$.

Here and below a connected quartet with nonadjacent last two slots and upper entries $(u,v,z,y,w,0)$ passes $t$ if, for some $h$,
\[
 L_t(h)=t[(u+v+z)h^2+u+y+w]+2uh
       -\frac1t\left[\frac{(vh-y)^2}{v+y}+\frac{(zh-w)^2}{z+w}\right]\ge0 .
\]
Indeed this is the Schur form of $tD-A$ on $(h,-1)$ after two positive diagonal pivots, leaving at most one negative direction. In a pendant triangle denote the leaf mass by $l$, the base by $m$, the connectors by $u,v$. If $u\ge l$ use entries $(u,l,v,0,m,0)$: $L_{1/3}(1)=8(u-l)/3+(v+m)/3-3(v-m)^2/(v+m)\ge0$ since $1/2\le v/m\le2$. Reflection covers $v\ge l$. Otherwise $l=q$, $u=v=1$; if $m=1$ the root is at most $T(1/2,1/2)<1/3$ since $p=l/(l+2)\le1/2$.

If $m=l=q$, the nonshort pairs are $ij,xy$ and the short ones $iy,jy$, where $i,x,j$ form a path and $y$ is isolated on these labels. For nonshort $a,b$ and any common neighbor $k$, $N[a]\cup N[b]\subseteq N[k]$: a violation gives a square or extends $a,k,b$ to an induced path. Thus $N[i]\subseteq N[x]$. Every common neighbor $z$ of $i,y$ sees $x$, and $N[x]\cup N[y]\subseteq N[z]$ since $xy$ is nonshort. Hence $iy$ cannot be short. Proposition~\ref{prop:quartetdescent} lifts the quartet tests.

For sharpness add a universal neighbor to $a,b,c,d$ along the path, then a leaf at $a$. The long pair $ad$ is short on the path from $d$ via the universal neighbor and $a$ to the leaf. There is no induced square or pentagon. On five labels, any common neighbor of a long pair sees both internal path vertices, hence lies on no induced four-vertex path there. Thus every proper restriction permits ratio $q$, while the full graph requires $s$.
\end{proof}

Starting with isolates $z,v_0$, adjoin successively a universal $x_j$ and a leaf $v_j$ at $v_{j-1}$. The path $z,x_j,v_{j-1},v_j$ forces ratio at least $q_j$, where $q_0=1$ and $(q_{j+1}+q_j)(q_{j+1}+1)=q_j/t^2$. Thus $q_j\uparrow1/(2t^2)-1$. Equality and a ratio bound $q_{j-1}$ on proper restrictions would rule out uniform witness size near this limit; simultaneous upper weights are open.

A \emph{gem} is a four-vertex induced path with a universal neighbor. A clique separator $\Sigma$ (possibly empty) splits $G$ into the induced pieces on $P\cup \Sigma$ and $Q\cup \Sigma$, where $P,\Sigma,Q$ partition its labels, $P,Q\ne\varnothing$, and no edge joins $P$ to $Q$.

\begin{corollary}\label{cor:forbiddencycles}
Suppose each facet omits two labels and $G$ joins the pairs forbidden as omissions. In (i) and (ii), $J$ supports $t$ exactly when $G$ contains no induced $C_4$ or $C_5$.
\par\noindent (i) If splitting along clique separators leaves gem-free pieces, the range is $1/3\le t<1/2$. This includes all $G$ of treewidth at most two.
\par\noindent (ii) If $G$ has clique number at most $\omega\ge2$, put $q=t^{-1}-1$ and let $\zeta(R)$ be the positive root of $z^2+z/(R+1)-R^2/[(R+1)(R+2)]=0$.
The range is $1/3\le t<1/2$ with $\zeta(q^{\omega-1})\le t$. In particular $3/7\le t<1/2$ suffices for every $K_4$-free $G$.
\par\noindent (iii) In the class of (i), the forbidden induced cycle lengths are $4,5,6$ for $t_*\le t<1/3$, and $4,5,6,7$ for $p\le t<\beta(J_{C_7})$. Here $t_*=(1+r_*)^{-1}$, where $r_*\in(5/2,3)$ solves $r_*^3-r_*^2-3r_*-2=0$. On $C_7$, $t_*$ is optimal among rotation-invariant laws. Here $p=1/(1+b)$, where $b>3$ solves $b^3-b^2-4b-8=0$. Three distance masses suffice at $p$, the optimal rotation-invariant bound on $C_8$. The masses $16,49,52$ also suffice at $16/65$.
\par\noindent (iv) In any corank-two complex, a law taking at most two values can have cost below $1/4$ only if $J$ is shellable. The threshold is sharp for every forbidden graph $C_n$, $n\ge8$.
\end{corollary}
\begin{proof}
Necessity follows from Proposition~\ref{prop:twoholes}. In a square- and pentagon-free graph a common neighbor of the ends of an induced four-vertex path must see both internal vertices (otherwise close a square or pentagon). Thus a mixed pair creates a gem. Proposition~\ref{prop:sixlabels} applies on each gem-free piece; glue by Theorem~\ref{thm:twoanchors} with parallel classes $P,Q$ and loops $\Sigma$. At treewidth two every component off a triangle sees at most two of its vertices by the $K_4$ minor test. These form a clique separator, leaving triangles and triangle-free pieces.

For (ii) give $ij$ mass $q^{-m_{ij}}$ where $m_{ij}=|N(i)\cap N(j)|\le\omega-1$ (the common neighbors form a clique). On a path $a,b,c,d$ its internal vertices give $m_{ac},m_{bd}\ge m_{ad}+1$; the middle mass dominates both outer ones by $q$, giving root $\le t$. The other quartets are complete multipartite or pendant triangles. Scale weights to $[1,R]$, $R=q^{\omega-1}$. Proposition~\ref{prop:sixlabels} bounds the multipartite root by $(R-1)/(R+1)<\zeta(R)$ by substitution.

On a connected four-vertex link, a positive second eigenvalue is simple. Indeed, every three-vertex principal adjacency has trace zero and nonnegative determinant, hence at most one positive eigenvalue. Interlacing gives $\lambda_3\le0$, and connectedness gives $\lambda_2<1$. The eigenvalue equation forces each sign class to contain two adjacent vertices. The two same-sign edges therefore form a matching. In the derivative for an edge $ij$ the factor $2f_if_j-\lambda(f_i^2+f_j^2)$ is negative across signs and positive on a match: the eigenvalue equations there give $\lambda|f_i/f_j|\le w_{ij}/d_i$ and its reverse, summing to $<2$. Raising the two matched weights and lowering the others therefore increases the root throughout, since no coordinate can vanish at a positive root. The extremal pendant triangle gives $T(R/(R+2),R/(R+1))=\zeta(R)$. At $t=3/7$, $\omega=3$ the defining quadratic evaluates to $766/20825>0$; $q$ thereafter decreases. Apply Proposition~\ref{prop:quartetdescent}.

For (iii) the lower bounds on $C_4,C_5,C_6$ are $1,1/2,1/3$; on $C_7$ the bound is strictly above $1/4$. In a gem-free piece excluding these first three cycles, give distance-two pairs mass one and all other allowed pairs $b=r_*$ or $3$, aiming at $t_*$ or $1/4$ respectively. Test quartets by Proposition~\ref{prop:quartetdescent}. A forbidden triangle leaves $\le3$ active slots. Otherwise the forbidden forest has the following types.

With no forbidden edge the matching comparison gives root $\le(b-2)/(b+2)$ on $K_4$. A claw leaves a star; a path gives $1,b,1$ by (i). For two disjoint edges, two opposite short cross pairs and two long ones would complete a six-cycle via the two intermediates (a chord between them gives a square). Thus the square determinant gives zero or $(b-1)/(2(b+1))$. For a path $i,j,k$ and an isolate $l$, short $li,lk$ force short $lj$: otherwise the two intermediates yield a six-cycle, a pentagon when adjacent or a square when equal. Both connectors short therefore give the uniform pendant triangle, of root $T(1/3,1/2)<1/4$. Otherwise one connector has mass $b$. The pendant has mass one (omission $ik$). By matching comparison raise the base to three, lower the long connector to $5/2$ and the other to one. The resulting upper entries $(1,1,5/2,0,0,3)$ give $\det(D-4A)=(9/2-16)(22-144)-88-960-400=-45$. 

With one forbidden edge the diamond is maximized on its matching. Reflection gives the even nonconstant root $-(b+1)/(b+2)$ and the odd equations $z(b+2)u=-u+(b-1)v$, $z(b+1)v=(b-1)u$. At $b=r_*$ these give $1/(1+b)$ by its cubic. On $C_7$ quartet $0246$ realizes the diamond and four consecutive vertices realize the path: decreasing $b$ raises the path root (also at $5/2$), increasing it raises the diamond root.

At $b=3$ with forbidden $ij$, the worst diamond has omissions $(ij,ik,il,jk,jl,kl)=(0,3,1,1,3,1)$ up to symmetry. Its short pairs give $i,x,l,y,k,z,j,i$; long $ik,jl$ force distinct intermediates outside the quartet and forbid all chords except among $x,y,z$. An $xz$ chord gives a square; shortcutting $xy,yz$ when present otherwise gives an induced cycle of length five to seven. Thus when $C_7$ too is excluded, fix a differing entry and polarize the rest. Switching one matched, outer crossing or central weight gives $\det(D-4A)=-1800,-9144,-3312$ respectively. The determinant tests and clique gluing prove the claimed bounds.

Exclude also induced $C_7$. Put $a=1$, $c=b(b-1)/2=2(b+2)/b$ and give allowed omissions masses $a,b,c$ at distances $2,3,\ge4$, including infinity. The path root is $a/(a+b)=p$ and the complete quartet root is at most $(c-2a)/(c+2a)=p$. For two disjoint forbidden edges $ij,kl$, every connected induced graph on at most seven labels is chordal and gem-free, hence Ptolemaic \cite{Howorka}. Three short cross pairs (distance two) and their intermediates give opposite distance products $1,4,6$. With only $jk$ short, $ik,jl$ have length three. If $il$ had length three, its two intermediates and the one for $jk$ would give products $1,6,9$. Both triples violate Ptolemy's inequality, so $il$ has length four. The resulting four-cycle has second eigenvalue $(b^2-c)/[(1+b)(b+c)]=p$. Two opposite short pairs alone were excluded above. With none short the normalized determinant is at most $(c^2-b^2)/(4b^2)$, with two adjacent short at most $(c-b)/4$, and with four it vanishes.

For a diamond polarize around its matching. A short match or long outer crossing gives upper entries $(u,v,z,y,w,0)$ with first five $(1,c,1,1,1)$ or $(1,c,1,b,c)$. Otherwise $il,jk$ are short and $ij$ puts both matches within distance three; the seven-step walk above forces the central crossing long, giving $(b,b,1,1,b)$. The nonuniform pendant gives $(b,c,0,1,1)$, the uniform one passing by its quadratic. In these four cases $L_p(h)$ of Proposition~\ref{prop:sixlabels} exceeds $1.13,2.45,.71,.58$ for $h=1/2,3/2,1,3/4$, using $3.11<b<3.12$, $3.28<c<3.29$, $.243<p$ and $1/p<4.12$. Claws and at most three slots give nonpositive second root.

For masses $16,49,52$ the path gives $p'=16/65$, the square and complete graph strict slack. The same four forms with third vector $(49,52,16,16,52)$ give $>18,>3,127/170,127/340$ at $h=1/2,1,1,1$. Both $p,p'>6/25$; quartet descent and clique gluing finish both constructions.

On $C_8$ a rotation-invariant law has masses $1,B,C$ up to scale. The quartets $0123,0134,0246$ give lower bounds $1/(1+B),(B^2-C)/[(1+B)(B+C)],(C-2)/(C+2)$. Passing at $p$ forces $B\ge b,C\le c$. On this range the middle expression increases strictly in $B$ and decreases strictly in $C$, and equals $p$ at $(b,c)$. This proves optimality and uniqueness up to scale.

For (iv) restrict to an induced cycle. Lengths four through six force cost $\ge1/3$; longer cycles contain the induced path $0,\ldots,5$. Scale the masses to $1,R$. On consecutive quartets the path root $\sqrt{ab/[(a+c)(b+c)]}<1/4$ forces $R>3$ and middle mass $c=R$. On the square $0,1,3,4$ the diagonal entries are $w_{03}=w_{14}=R$. If $w_{13}=1$, its normalized bipartite determinant has magnitude $(R-1)/(2(R+1))$ or $(R-1)/(R+1)$ as $w_{04}=R$ or one. Both exceed $1/4$. Hence $w_{13}=w_{24}=R$ by translation, forcing the path on $1,2,3,4$ to cost at least $1/2$. Part (iii) supplies the sharp masses $1,3$ on $C_n$, $n\ge8$.
\end{proof}

If $H$ is triangle-free, each neighborhood in the line graph $L(H)$ consists of at most two disjoint cliques, excluding gems. The induced cycles of $L(H)$ of length $\ge4$ are exactly the cycles of $H$ of those lengths, since nonconsecutive edges are disjoint. Throughout the interval $[p,\beta(J_{C_7}))$ of (iii) the criterion is girth at least eight, including forests.

For $1/6\le t<1$ adjacent twin duplication preserves support: the quartet and suspension comparisons in Theorem~\ref{thm:longcycles} also hold weakly, and restriction to one twin recovers the original law.

More generally one-point suspension \cite{JL} preserves support at $0<t<1$, $t\ge(c-1)/(c+1)$ in corank $c\ge1$. Copy masses to both twin links. In a residual rank-$k$ link retaining both twins, their contrast has nonpositive root. Identifying them on the symmetric subspace gives the compression of a cone over the old link with masses through the split vertex halved (count the two copies of each remaining facet). Energy--variance comparison retains half the normalized gap. Coning scales positive roots by $(k-2)/(k-1)$, enough for $t\ge(k-2)/k$; for $k\ge c+2$ use overlap. A twin link gives the converse.

For a hexagon normalize its masses to total twelve. At the law $w^*$ of short weights one and diameter weights two, write deviations as $x_i,z_i$ with $z$ of period three. The first variations of $\det(D-3A)$ on quartets $(i,i+1,i+2,i+3)$ and $(i,i+1,i+2,i+4)$ are respectively $48(x_i+x_{i+1}-z_i)$ and $108(2x_i+z_{i+1}-2x_{i+2}-2x_{i+4})$, by the path and pendant formulas. The twelve scaled forms sum to zero. In their common kernel the cyclic shift satisfies $(2+S-S^2-2S^4)x=0$, whose sole sixth root of unity is one. Normalization removes this direction. Simplicity of the affected eigenvalue gives $\Lambda(w)-1/3\asymp\|w-w^*\|_1$ near $w^*$, and the preceding compactness conclusion extends this globally. For a closed chain of $m$ overlapping hexagons whose shared omissions change cyclic distance by total $\ell$, summing their log mass ratios gives $\beta\ge1/3+a|\ell|/m$ for an absolute $a>0$.

\subsection{Changing the forbidden omissions}
Subdividing a forbidden omission or allowing a forbidden pair can activate new links. When does a law extend to the new facets?

\begin{proposition}Let\label{prop:omissionstellar} a pure complex of positive dimension have corank $c\ge2$. In the family of forbidden $c$-omissions, subdivide a member $I$: replace it by the $c$ sets $x(I\setminus\{i\})$, $i\in I$, on a new label $x$, keeping the other forbidden sets. If all $c$-subsets of some $I\cup\{y\}$, $y\notin I$, were forbidden, the new support has cost one under every law. Otherwise every strictly feasible $0<t<1$ remains strictly feasible. For $c=2$ and $6/25\le t<1$, weak feasibility is also preserved.
\end{proposition}
\begin{proof}
In the first case the link on $I\cup\{x,y\}$ consists of $K_c$ on $I$ and the disjoint edge $xy$. Otherwise first allow $I$ with mass $\epsilon>0$ on the old labels. Each affected residual set $U$ satisfies $I\subsetneq U$ and $|U|\ge c+2$, and already had a permitted omission. An inactive $z$ would have every $c$-set of $U\setminus\{z\}$ forbidden, so $z\in I$ and stays inactive. Continuity preserves strictness for small $\epsilon$.

In Proposition~\ref{prop:separatorloads} take $P=\{x\}$, $\Sigma=I$, $Q=V\setminus I$. All crossing omissions are permitted. The $P$ side has just the omission $I$; each interface radius is $\sqrt{\epsilon/(\epsilon+\sum_{i\in I}w_{(I\setminus\{i\})y})}$, $y\in Q$, with forbidden masses zero. The sum is positive by hypothesis. Small $\epsilon$ makes every radius $<t$, so equal, sufficiently large crossing masses give strict support.

At an affected tight quartet the positive second root is simple, and both same-sign edges are present. Opening the missing edge strictly decreases the root by the derivative formula in the proof of Corollary~\ref{cor:forbiddencycles}(ii). For small $\epsilon$ all quartet tests therefore pass. Apply Propositions~\ref{prop:quartetdescent} and~\ref{prop:separatorloads} as above.
\end{proof}

\begin{theorem}\label{thm:longcycles}
Write $J_G$ for the positive-dimensional corank-two support of $G$. Subdividing an edge in a triangle forces cost one; subdividing any other edge preserves strict bounds in $(0,1)$. For $n\ge4$ the sequence $\alpha_n=\beta(J_{C_n})$ is nonincreasing and equals the minimum of $\beta(J_G)$ over nonshellable supports on $n$ labels. Thus for $0<t<\alpha_n$ support is equivalent to shellability. All cycles of length $n\ge11$ support a common $1/6<s<5/26$; each law beating $1/4$ uses at least three masses. If $G$ is triangle-free and $G'$ splits a vertex into an adjacent pair, partitioning its old neighbors, then $\beta(J_{G'})\le\max\{1/6,\beta(J_G)\}$.
\end{theorem}
\begin{proof}
Subdivision follows from Proposition~\ref{prop:omissionstellar}. A nonshellable support contains an induced $C_k$ in $G$ \cite{CutTopology}; restriction and subdivision give $\beta(J_G)\ge\alpha_k\ge\alpha_n>0$ by Theorem~\ref{thm:shellability}, sharply on $C_n$. With at most $m$ facets, $k(k-3)/2\le m$, so the minimum is $\alpha_h$, $h=\min\{n,\lfloor(3+\sqrt{9+8m})/2\rfloor\}$, provided $h\ge4$. Universal vertices pad $C_h$ by cones, preserving its positive infimum. For $h<4$ the class is empty.

Corollary~\ref{cor:forbiddencycles}(iv) gives the two-mass obstruction. On $C_{11}$ take masses $14,59,95,129$ at omission distances $2,3,4,5$ and $t=5/26$. For quartet adjacency $A$ (opposite omission weights) and degree matrix $D$, interlacing makes $E=-\det(D-A/t)/\det D>0$ the strict test. Let $U\ge V\ge W$ be opposite-edge products, $L=U+V+W$, $B_i=\sum_{j<k}A_{ij}A_{ik}$, $\gamma=(1-t)/[(1+t)(1+2t)]=91/186$.

Number the quartet from 1 to 4 and write $x_i=tD_{ii}$, $y_{ij}=A_{ij}$. Grouping determinant terms by cycle type gives
\begin{equation}\label{eq:quartet-handdet}
\begin{aligned}
\det(tD-A)={}&\prod_i x_i-\sum_{i<j}y_{ij}^{\,2}x_kx_l
                  -2\sum_{i<j<k}y_{ij}y_{jk}y_{ki}x_l\\
              &+U^2+V^2+W^2-2(UV+UW+VW).
\end{aligned}
\end{equation}
Here $k,l$ in the pair sum and $l$ in the triple sum are the complementary indices. Dividing by $-\prod_i x_i$ gives $E$.

In the rank-three comparison of Proposition~\ref{prop:quartetdescent}, truncating the three products at $V$ costs at most $4\gamma V\|g\|^2$ by orthogonality. The remaining contrast has entries $\pm1$. Weighted Cauchy--Schwarz absorbs it strictly for $g\ne0$ if $Z=\gamma(U-V)\sum_i(L+B_i-4\gamma V)^{-1}<1$. The denominators are positive since $U>0$ and $4\gamma<2$. In the two starred rows we instead use $Z'=\gamma K$ from the same proof, with $c=1$, $d=t\gamma$ and $U>V$. For each nonconstant vector on five labels subtract its value at the common singleton $T$; the four remaining differences give $g\ne0$. Summing the strict bounds gives $kH<R\le0$ in the notation of that proposition, as required.

For each cyclic gap word $g$ of sum eleven, listed up to rotation and reversal, set $e=\lfloor10E\rfloor$, $z=\lceil1000Z\rceil$ (using $Z'$ at stars). The twenty rows exhaust the orbits by Burnside: only the identity rotation fixes quartets, and each reflection fixes $\binom52$ pairs of reflected pairs, giving $(\binom{11}4+11\binom52)/22=20$.
\[
\begin{array}{r|rr@{\qquad}r|rr@{\qquad}r|rr@{\qquad}r|rr}
g&e&z&g&e&z&g&e&z&g&e&z\\ \hline
1118^*&1&792&1226&94&919&1316&248&288&1424&178&687\\
1127&141&907&1235&211&842&1325&247&581&2225&2&992\\
1136&368&688&1244&214&852&1334&312&678&2234&8&971\\
1145&402&652&1253&254&855&1343&366&690&2324&33&900\\
1217&2&964&1262^*&73&945&1415&219&450&2333&76&921
\end{array}
\]
For example $2225$ represents $0,2,4,6$, with upper entries $(14,95,14,129,95,14)$ of $A$ in row order. Substitution gives $E=54469888/255049725$ and $Z=32227153647/32511425678$. In the starred rows the two matched masses coincide, so $K=2/[u(p)+dp]$, $p$ the crossing total divided by either matched mass and $u(p)=(1+p)/(2+p)$. Choose $1/6<s'<s<5/26$ above all these seed costs. The five-label test at $s'$ gives full cost $<s$ on $C_{11}$.

For $\max\{1/6,\beta(J_G)\}<s<1$ take a law of cost $<s$; the comparison at $\beta(J_G)=1$ is automatic. Duplicate a vertex as adjacent twins, copying its omission masses. Tests retaining at most one twin are inherited. In a quartet with both, the twin contrast is nonpositive and the symmetric adjacency $2az^2+4z(bv+cw)$ has positive index at most one.

A five-set with both twins suspends an old quartet: incident edges receive both twins, the others one in each of two copies. Write $a$ for the old incident weights, $B$ for the remaining adjacency, $b=B\mathbf1$, $A_0=\sum a_i$, $H_0=\sum b_i/2$. On $(z,z,v)$ the half shifted form has blocks $A_0-2s(A_0+H_0),\,a+b,\,B-s\diag(a+2b)$. The old shifted form on $(z/(1-s),v+z\mathbf1/(1-s))$ dominates it: its top entry is $2(A_0+H_0)/(1-s)$, mixed block unchanged, lower block larger by $s\diag b$. Even a weak old bound yields strictness. A nonnegative new two-plane meets the old nonpositive space; its intersection vector would be in the kernels of the difference and old form, hence $z=0$. This contradicts four nonzero coordinates for a positive quartet root. An old ghost leaves at most three active coordinates and no positive root; common ghosts are discarded and the twin contrast is nonpositive.

Give omissions opened by repartitioning neighbors between $x,y$ mass $\epsilon$. Five-set slots are already active (no forbidden $K_4$). In a quartet an inactive slot faces a forbidden triangle: two such triangles share $xy$, so no edge opens between the two slots. Old--new entries are $O(\sqrt\epsilon)$, leaving the old block plus zeros in the limit. All tests remain strict, and five-label descent gives cost $\le s$. Taking infima proves the split bound. Subdivision propagates the strict $C_{11}$ seed bound to all longer cycles.

\end{proof}

\begin{corollary}\label{cor:modules}
Let $J_G$ be a positive-dimensional corank-two omission complex. Suppose its forbidden graph $G$ is built from graphs on at most six vertices by substitutions and by gluing along a common clique, retaining all its edges. If $G$ is chordal, $J_G$ supports every positive bound. Otherwise its least supported bound is $1,1/2,1/3$ according as its shortest induced cycle of length at least four has length $4,5,6$.
\end{corollary}
\begin{proof}
For $1/6\le t<1$, restriction to representatives and fibers of $G=H[G_1,\ldots,G_k]$ tests $H$ and every $G_i$ (complete forbidden graphs impose nothing); squares obstruct. Conversely a nonclique fiber $M$ has clique external neighborhood $\Sigma$, since nonneighbors in each give a square. Keep one $m\in M$ and restore $M\cup \Sigma$ along the clique $\{m\}\cup \Sigma$ by Theorem~\ref{thm:twoanchors}; $\Sigma$ cones over $J_M$, also when it exhausts the exterior. This reduces to a clique blowup, which passes by twin duplication.

An induced cycle of length $\ge5$ either lies in a fiber or uses at most one vertex there: a common exterior neighbor forces a chord or a square. A clique separator cannot separate two vertices of an induced cycle outside the separator: the cycle would need two nonadjacent separator vertices. Thus every induced cycle of length $\ge5$ descends to a seed. With no squares or pentagons these are chordal or hexagons, so $1/3$ propagates and a hexagon forces equality. Shorter holes are covered by Proposition~\ref{prop:twoholes}.

\end{proof}

\begin{proposition}
Replace each edge\label{prop:networks} of a simple graph by a connected chordal graph with the same two terminals and private internal vertices. Let $G$ be their union and $P$ the union of one shortest path per terminal pair. For positive-dimensional omission complexes, $\max\{1/6,\beta(J_G)\}=\max\{1/6,\beta(J_P)\}$. For $6/25\le t<1$, support at $t$ is equivalent. For $1/6\le t<6/25$ a law on $P$ with weak quartet and strict five-label bounds extends with these bounds.
\end{proposition}
\begin{proof}
Restrict to the induced $P$ for necessity; glue distance-one pieces along their edge by Theorem~\ref{thm:twoanchors}. At distance $\ell\ge2$ give $v$ layer $\ell$ and each $x\ne v$ layer $\min(d(u,x),\ell-1)$. Blowing the internal path vertices up to these cliques contains the desired piece and preserves the tests by Theorem~\ref{thm:longcycles}.

Delete surplus edges with clique common neighborhood \cite{Culbertson}: choose $x$ simplicial in the target. Its desired neighbors form a clique in its current chordal neighborhood, so until equality a simplicial $y$ exists outside that clique (a noncomplete chordal graph has two nonadjacent simplicial vertices). Delete $xy$: a new hole would have sole chord $xy$, hence be a square through two nonadjacent common neighbors. Recurse off $x$; its desired neighbors remain a clique. A private endpoint keeps the common neighborhood a clique in the whole union.

Give the opened omission mass $\epsilon$. In a nonempty link two activating slots would be its unique previous omission and together with the opened pair induce a forbidden square. Thus at most one activates, with couplings $O(\sqrt\epsilon)$; an empty link gains a simplex. Strict inequalities persist. At a tight quartet the added edge lowers the positive second eigenvalue, as in the proof of Proposition~\ref{prop:omissionstellar}. Proposition~\ref{prop:quartetdescent} gives the extension. For infima take strict bounds decreasing to $\max(1/6,\beta(J_P))$ when this is below one.

\end{proof}

\begin{corollary}
For every $m\ge1$\label{cor:symmetry} replace each vertex of $C_8$ by a clique of order $m$ and join consecutive cliques completely. Its omission complex is vertex-transitive and admits a law of cost strictly below $17/70$. Every law invariant under simultaneous rotation of the eight cliques has cost at least $p>17/70$.
\end{corollary}
\begin{proof}
Equal-label representatives inherit rotation invariance on $C_8$, so Corollary~\ref{cor:forbiddencycles}(iii) gives the lower bound. True twins preserve strict support above $1/6$. On the octagon assign $i,i+k$ the entry in row $k$, column $i\bmod4$ (consistent on diameters):
\[
\begin{array}{c|rrrr}k&0&1&2&3\\ \hline
2&47&47&33&33\\3&147&123&103&123\\4&134&128&128&134\end{array}
\qquad
\begin{array}{c|rrrr}S&0123&0124&0125&0134\\ \hline
N(S)&27&237&13625&185\\
S&0135&0136&0145&0246\\
N(S)&3078&896&12786&210\end{array}.
\] For the quartet matrices of Proposition~\ref{prop:quartetdescent}, set $E=-\det(17D-70A)/(17^4\det D)$. The table gives $\min\lfloor1000E\rfloor$ over translates and reflections of each $S$; the law has period four. For instance $0123$ has path masses $47,147,47$, degrees $(47,194,194,47)$ and determinant $-536827080096$. The translates of $0123$ have second roots $47/194$, $\sqrt{47\cdot33/(170\cdot156)}$ and $33/136$. The largest, $33/136$ at $2345$, minimizes $E=(t^{-2}-1)(1-\lambda_2^2/t^2)$ for these paths, with $t=17/70$. Formula~\eqref{eq:quartet-handdet} applies to every orbit. The orbit sizes $8,16,8,8,16,8,4,2$ sum to $\binom84$. Thus all strict quartet tests pass; finiteness and quartet descent give a common bound in $(6/25,17/70)$.
\end{proof}

For a $K_4$-free obstruction at $1/3$, take the union of the six-cycles $012345$, $164789$, $8ab6cd$, $aefcgh$, $eijgkl$, $i1mkno$, $012pnq$ and join $6$ to all of the first. The wheel and its two four-edge ears form $B$. Any cycle in $B$ using an ear has length at least six since its ends are nonadjacent. The hub chords every nontriangular wheel cycle through it. The four other cells form a band with layers $(8,6),(a,c),(e,g),(i,k),(1,n)$, unit tracks and two-edge diagonals. Layer mates have no common band neighbor, so gluing the six-cells at successive layers creates no cycle shorter than six. In $B$ terminal layer mates also have distance at least three. Two band excursions, or a single one returning on the same layer, therefore require six edges. A single excursion across layers costs at least four band edges, equality only on a track whose ends $8,1$ or $6,n$ are nonadjacent in $B$. Thus all triangles lie in the wheel and no induced square or pentagon occurs. The seven rings remain induced since terminal layer mates are nonadjacent and each ear closes along an induced two-edge path. Along $02,14,68,ac,eg,ik,1n,02$ the successive changes in hexagon distance are $1,1,0,0,0,0,-1$. At costs tending to $1/3$ the telescoping mass ratio would tend to two, so $1/3<\beta\le3/7$ by Corollary~\ref{cor:forbiddencycles}.

Chords of an induced hexagon have limiting short-to-long ratio $1:2$ at $1/3$. Their factors must multiply to one on closed walks, fixing $w_e=a_es_i$ up to component scales. Match the remaining quartets by Proposition~\ref{prop:cyclematching}. On a single cycle each block supplies a semialgebraic ratio set \cite{Tarski}; intersecting cycles require joint choices. With at most two shared scales per block, orient interval endpoints as lower bounds. Cycle products must be $\le1$, strictly if any bound is strict. Inflate strict bounds slightly on the finite graph; maximum path products from a unit source then give scales.

For limits use the earliest level in each row (Theorem~\ref{thm:prescribed}). Identify shared levels, keeping private ones isolated. Subsequence limits give an acyclic strict order and consistent leading ratios on fundamental cycles. Conversely choose exponents in topological order and scale matched coefficients by their powers of $\epsilon\downarrow0$. Quartet descent applies at $1/3+o(1)$.

\subsection{Endpoint weights in incidence geometries}
Let $\mathcal P$ be a finite set of points with lines of size at least two,
such that every two points lie on exactly one line and some three points
are noncollinear. Let $G$ be the point--line incidence graph and $b$ the
number of unordered pairs of disjoint lines. Normalize one point-pair
omission mass to one. The contrast of a law here means its largest allowed omission mass divided by its smallest. Put $\rho=4+3\sqrt2$.

\begin{proposition}\label{prop:incidencerigidity}
The optimum for $J_G$ is $1/3$. Its optimizing laws give mass one to
point pairs and intersecting line pairs and two to nonincident
point--line pairs. The masses $x_{LM}$ on disjoint lines are characterized
by $1\le x_{LM}\le\rho$ and the quartet tests on four lines alone.
The optimizer set is compact of dimension $b$, is star-shaped about the all-ones choice of the free masses, contains $[1,4]^b$,
and its least-contrast laws form exactly $[1,2]^b$. More generally, an
independent box $\prod_e[1,r_e]$ on disjoint line pairs lies in the
optimizer set exactly when $1\le r_e\le\rho$ for every $e$ and
$(r_e-1)(r_f-1)\le9$ whenever $e,f$ use four distinct lines.

In an affine plane write $R_i$ for the largest mass of a pair of lines in
direction $i$. The four-line tests reduce to the tests within individual
directions and $(R_i-1)(R_j-1)\le9$ for $i\ne j$. The within-direction
tests are automatic for planes of orders two and three and for laws
constant on the line pairs of each direction.
\end{proposition}
\begin{proof}
A noncollinear triple with its sides is an induced hexagon. Its $1:2$ chord ratio fixes all point-pair masses: compare pairs sharing a point, using an off-line point for a collinear triple, then bridge disjoint pairs. Intersecting lines and nonincident point--line pairs also occur on such hexagons. This gives the forced weights and lower bound.

For disjoint lines $L,M$ of mass $x$, choose a point on each. The resulting four-cycle has second eigenvalue $|4-x|/[3(x+2)]$. The bound $1/3$ forces $x\ge1$. With $K$ the line through the two chosen points and $p\in L\setminus K$, $(p,L,K,M)$ has upper entries $(1,x,1,2,2,0)$; $\det(D-3A)=168[(x-4)^2-18]$ forces $x\le\rho$ by Proposition~\ref{prop:quartetdescent}.

Assume these bounds. For two matched weights $a,b$ and unit crossings the within-pair contrasts are negative and the pair-constant root is $Q(a,b)=1-2/(a+2)-2/(b+2)$. The inequality $Q(a,b)\le1/3$ is equivalent to $(a-1)(b-1)\le9$. Corollary~\ref{cor:forbiddencycles}(ii) permits increasing matches and decreasing crossings. Mixed quartets with no incidence thus pass by $Q(\rho,2)$ since $\rho<10$. There are at most three incidences.
\begin{itemize}
\item Three give a star or the path $1,2,1$; two disjoint give the preceding square.
\item Two adjacent give a pendant triangle. In the $1+3$ split the edge away from the singleton and its opposite, necessarily matched, have masses two and one. Lowering both connectors to one gives $T(1/3,2/3)=1/3$. In the $2+2$ split the leaf and connectors weigh one and two, giving $T(1/5,m/(m+2))\le1/3$ for base $m\le\rho<10$.
\item One incidence gives $(x,2,2,2,0,1)$ in the $2+2$ split, with determinant $-48(x^2+39x+2)$. In the $1+3$ split the variable edges form a star with just one match; polarization gives $(1,\rho,1,2,2,0)$, already tested.
\end{itemize}
Four points are uniform. On four lines the worst box corner for a matching has root $Q(r_e,r_f)$ (use $r_e=1$ on intersecting lines). Thus $[1,4]^b$ passes, giving dimension $b$, and the forced masses one and two give the least-contrast cube. Closedness in $[1,\rho]^b$ gives compactness. Segments to all ones stay feasible by Proposition~\ref{prop:quartetcenter} on four lines (unit normalized entries $1/3$), and by the mixed tests above.

In an affine plane disjointness means parallelism. Unless four lines are parallel, two nonunit matches use different directions and have unit crossings; their worst root is $Q(R_i,R_j)$. One nonunit match passes by $Q(\rho,1)$. Four parallel lines are uniform for a direction-constant law and cannot occur in orders two and three.
\end{proof}

In a projective plane of order at least two every two lines meet. Write $w^*$ for the law just determined. Two point pairs can be compared using at most four triangle comparisons, and line pairs and nonincident point--line pairs require at most two more. The hexagon stability estimate therefore gives $\operatorname{osc}\log(w/w^*)\le6C(\Lambda(w)-1/3)$ for $\Lambda(w)-1/3\le c$, with absolute $C,c>0$. For an affine plane of order $q$, there are $q+1$ directions with $q$ lines apiece, so the dimension of the normalized optimizer set equals $(q+1)\binom q2$.

For chains of length $L$ attached to a wheel, a compatible upper construction for the conjectured gap of order $1/(L+1)$ remains open at width three and at width four with bounded degree.

\subsection{Cactus links}
In a \emph{cactus}, a connected graph with each edge on at most one simple cycle, cyclic blocks attach only at cut vertices (Figure~\ref{fig:cactuscut}). To count squares across links, make a vertex for each four-cycle in each rank-two link and join two when the squares share a facet of $J$.

\begin{placedfigure}
\imagealt{A triangle shares a vertex with a square. A bridge leaves the opposite corner. Cutting two adjacent square edges or the bridge separates the triangle from the far endpoint.}{%
\begin{tikzpicture}[x=1cm,y=1cm,font=\small,line width=.7pt]
\draw (0,0)--(0,.85)--(1.1,.42)--cycle;
\draw (1.1,.42)--(2.05,1.05)--(3,.42)--(2.05,-.21)--cycle;
\draw (3,.42)--(4.5,.42);
\foreach \p in {(0,0),(0,.85),(1.1,.42),(2.05,1.05),(3,.42),(2.05,-.21),(4.5,.42)}
 \fill \p circle(1.7pt);
\draw[dashed] (2.5,-.32)--(2.5,1.13) (3.78,.01)--(3.78,.84);
\node[below] at (2.5,-.35) {two cycle edges}; \node[right] at (4.5,.42) {bridge cut at the dashed line};
\end{tikzpicture}}
\caption{Two possible cuts on the block path through one cactus link. Each dashed line separately separates the triangle from the rightmost vertex.}\label{fig:cactuscut}
\end{placedfigure}

\begin{proposition}\label{thm:cyclicgap}
Suppose every rank-two link of the finite pure locally connected complex $J$ is a cactus and $\dim J>0$. Let $s$ be the largest square-component order, zero if none. Support at $\lambda>0$ is equivalent to shellability for $\lambda\le(36s\lfloor\sqrt s\rfloor)^{-1}$ when $s\ge1$, and for $\lambda<(\sqrt{33}-3)/12$ when $s=0$. When all rank-two links are trees or simple nonsquare cycles the range is $\lambda<\gamma=\cos(2\pi/5)$. The six-vertex projective plane has threshold $\gamma$, and its extreme weight ratio tends to one along every minimizing sequence.
\end{proposition}
\begin{proof}
It suffices that all bottom-link edge prefixes be connected (Section~\ref{sec:orders}). Order facets by decreasing log mass plus offsets of oscillation $W$. In a disconnected prefix mark an edge in each of two components, of masses $\ge m$ where $m$ is the smaller. Contract prefix components. In the resulting cactus the block path between the marks is cut by one bridge or two edges of a cycle; lifting back gives a cut of total mass $c\le2e^Wm$.

If a marked endpoint lies off the cut endpoints, put it alone in a cell, its remaining side in a second cell and the opposite side in a third. The mass $a$ between the first two cells and the mass $b$ internal to the third are both $\ge m$. On cell-constant functions, deleting loops on the split side preserves energy and can only decrease the minimum degree variance, so the original second root is at least $T(a/(a+c),2b/(2b+c))$. For $W=0$ this is $\ge T(1/3,1/2)=(\sqrt{33}-3)/12$; for $W\le\log2$ it is $\ge T(1/5,1/3)>1/18$. If no endpoint can be split off, the two marked edges and the cut edges form a square with the marked diagonal leading. This proves the square-free claim.

In each component of at most $s$ squares use vertex offsets $T_v\log h$ with independent uniform $T_v\in\{0,\ldots,r\}$, $r=\lfloor\sqrt s\rfloor$, $h=2^{1/(2sr)}$, summed on each facet. Moving across a square exchanges at most two vertices, so the component oscillation is $\le2sr\log h=\log2$. Distinct components share no facet; center the offsets at each midrange and use zero elsewhere.

Label the diagonal products $ac\ge bd$ before perturbation. The ratio is invariant, so only $a,c$ can be opposite leaders unless $ac=bd$; in the tie case opposite leaders force all four perturbed masses equal. Either event gives $\max(b,d)\le2\min(a,c)$. Constant extension across cactus attachments bounds the square's second root by $\lambda$. Its explicit value gives
\[
 1-bd/(ac)\le\lambda\sqrt{(a+b)(b+c)(c+d)(d+a)}/(ac)\le9\lambda .
\]
Thus $ac/bd<h$ because $(1-9\lambda)^{sr}\ge1-9sr\lambda\ge3/4>1/\sqrt2$. The square estimate in the proof of Theorem~\ref{thm:orders} now applies: both independent vertex-label differences must fall in intervals of length $\log_h(ac/bd)<1$, with probability $\le(r+1)^{-2}$ including ties. Since $s<(r+1)^2$, each component admits offsets with no opposite leaders. The cut estimate then rules out a disconnected prefix.

For trees use $W=0$: a single cut edge gives $c\le m$ and $T(1/2,2/3)>\gamma$. In a nonsquare cycle choose a heaviest edge of each marked prefix component. Their normalized entries $u,w\ge1/2$ since neighboring edges weigh no more. Their endpoints have at most one connecting edge, with $v=0$ if absent and $v\le1/2$ otherwise by the same comparison. The principal biadjacency $B=(\begin{smallmatrix}u&v\\0&w\end{smallmatrix})$ has $|B^{-1}|\le(\begin{smallmatrix}2&2\\0&2\end{smallmatrix})$ entrywise, hence $\sigma_{\min}(B)\ge1/(1+\sqrt5)=\gamma$. Interlacing proves the assertion below $\gamma$.

The six-vertex projective plane also occurs in the covering estimates of \cite{ZhangGaps}. For the cactus threshold we need both its optimum and rigidity for every minimizing sequence. Realize the projective plane as the antipodal quotient of the regular icosahedron. Lift each triangle mass to its two lifts. The unit position vectors $h(v)$ at opposite vertices have opposite signs, and $h(u)\cdot h(v)=c=1/\sqrt5$ on edges, by the coordinates given by cyclic permutations of $(0,\pm1,\pm(1+\sqrt5)/2)$ after normalization. Suppose the link costs are at most $t<1/2$. Let $P$ denote the lifted skeleton walk. Draw an oriented triangle $(v,u,z)$ by mass and uniform order; the ordered pairs have the stationary walk distribution. For a scalar function $f$, applying the link inequality at $v$ to $f(u)$, of conditional mean $Pf(v)$, and averaging gives
\[
 \langle f,Pf\rangle\le t\langle f,f\rangle+(1-t)\langle Pf,Pf\rangle.
\]
Since the lifted graph is connected, an odd eigenfunction cannot have eigenvalue one. If its eigenvalue is $x$ then $(1-x)((1-t)x-t)\le0$, so $x\le t/(1-t)$. Applying this upper bound to each coordinate of $h$ gives $c\le t/(1-t)$. Thus $t\ge c/(1+c)=\gamma$. Unit weights attain $\gamma$: the vertex links are regular pentagons and the skeleton is $K_6$.

Normalize the triangle masses and take a convergent subsequence of any minimizing sequence. On the positive-degree vertices of the limit, $cD-A$ is positive semidefinite on odd functions: for each odd test the inequalities $[t/(1-t)]D-A\succeq0$ on that subspace pass to the limit in the matrix entries. All weights are deck invariant and extension by zero preserves oddness. The sum of the coordinate quadratic forms on $h$ is zero, by the constant edge product, hence $Ph=ch$ on the positive part. The weighted local spectral inequalities pass to each positive limiting link: in the unnormalized degree inner product use the nonnegative variance deficit and the weighted mean on the surviving slots. Their sum for the coordinates of $h$ is zero because $\gamma+(1-\gamma)c^2=c$. Thus $h(u)-ch(v)$ is a link $\gamma$-eigenfield at every surviving vertex $v$. If $vuz$ were the only positive face on $vu$, the equation at slot $u$ would give $h(z)-ch(v)=\gamma(h(u)-ch(v))$. Both sides before multiplication by $\gamma$ have the same nonzero norm $\sqrt{1-c^2}$. Every positive triangle therefore has positive neighbors across all three edges. Dual connectivity makes all triangle weights positive. The two third vertices on each icosahedral edge are interchanged by reflection in its radial plane. Projecting the link equation onto the normal to that plane gives equality of the two triangle masses. All normalized limiting weights are consequently uniform. Compactness now gives convergence to uniform weights along the whole sequence and convergence of the extreme weight ratio to one.

\end{proof}

\section*{Further questions}\phantomsection\addcontentsline{toc}{section}{Further questions}

\paragraph{Support at one prescribed bound}

Section~\ref{subsec:decision} decides support even at the infimum. Which combinatorial criterion characterizes support at a prescribed $0<t<1$ for arbitrary complexes?

\paragraph{Forbidden cycles and separators}
Can weights breaking rotational symmetry improve the heptagon bound of Corollary~\ref{cor:forbiddencycles}? What is the limit of the nonincreasing sequence $\beta(J_{C_n})$ of Theorem~\ref{thm:longcycles}? For treewidth-three forbidden graphs admitting neither clique separation nor substitution, what replaces the reductions in Section~\ref{sec:forbidden}?

\paragraph{Two missing faces on a rook board}
For four rooks on the five-by-five board at limiting bound $1/4$, Section~\ref{subsec:extensions} uses a relative shelling when each ridge contains at most one missing two-rook face. Does the homology surjection onto $\mathbb Z/3$ persist when two missing faces share a ridge and their link constraints involve the same facet mass?

\end{document}